%% file: FQ-draft-with-Bredon-vanishing.tex
\documentclass[12pt]{amsart}

\input{FQ-macro-file}
\allowdisplaybreaks % Allow align environments to split over page breaks

\author{Gregory Arone}
\address{Department of Mathematics, Stockholm University, 
SE-106 91 Stockholm, Sweden}
\email{gregory.arone@math.su.se}

\author{Eva Belmont}
\address{Department of Mathematics, Applied Mathematics, and Statistics, Case
Western Reserve University, Cleveland OH, USA}
\email{ebelmont@case.edu}

\author{Kathryn Lesh}
\address{Department of Mathematics, Union College, Schenectady NY, USA}
\email{leshk@union.edu}

\title{On the subquotients of the stable rank filtration}

\begin{document}

\begin{abstract}
In previous work the first and third authors introduced a simplicial model for the (modified) stable rank 
filtration of an augmented $\Gamma$-space. In this paper we analyze the simplicial subquotients of the filtration in three important cases: the rank filtration of $\Sigma H\integers$, of $bu$, and of $\Sigma bu$. %We express the subquotients in terms of the complexes of partitions and of direct sum decompositions, respectively. 
The first two cases are simplicial refinements of previously known equivalences of spectra.
The third case is new; its simplicial subquotients are described in terms  of a ``local twist'' of the complex of direct-sum decompositions by the adjoint representations of the isotropy groups. We prove a vanishing result for the skeletal filtration of the subquotients of $\Sigma bu$. This result is used in~\cite{AL_Whitehead} to prove the ``$bu$ analogue of the Whitehead conjecture''.%~\cite{AL_Whitehead}.
\end{abstract}
\maketitle
\tableofcontents
\section{Introduction}
Let $\Fcal\colon \Topstar\to \Topstar$ be a pointed homotopy functor that commutes with filtered homotopy colimits and geometric realizations. We call such a functor a \emph{$\Gamma$-space}. A $\Gamma$-space is determined, up to equivalence, by its restriction to the category $\Finstar$ of pointed finite sets. Segal introduced $\Gamma$-spaces in~\cite{Segal-Categories} to model infinite loop spaces.
%($\Gamma^{\op}$ denotes a skeletal subcategory of $\Finstar$ in~\cite{Segal-Categories}, which is where the name $\Gamma$-space comes from)

%The concept of a $\Gamma$-space was introduced by Segal in \cite{Segal-Categories} to model infinite loop spaces. There are several essentially equivalent ways to define $\Gamma$-spaces. We adopt the point of view that a $\Gamma$-space is a pointed homotopy functor $\Fcal\colon \Topstar\to \Topstar$, from the category of pointed spaces to itself, that commutes with filtered homotopy colimits and geometric realizations. Such a functor is determined, up to equivalence, by its restriction to the category $\Finstar$ of pointed finite sets ($\Finstar$ was denoted $\Gamma^{\op}$ in~\cite{Segal-Categories}, which is where the name comes from).

Given a $\Gamma$-space $\Fcal$, the \defining{linearization} of~$\Fcal$, denoted by $\linearization{\Fcal}$, is the spectrum-valued functor 
\[
\linearization{\Fcal}(X)=\big(\Fcal(X), \Fcal(S^1\wedge X), \ldots, \Fcal(S^n\wedge X),\ldots\big).
\]
The functor $\linearization{\Fcal}$ is linear. This means, in particular, that $\linearization{\Fcal}(X)\simeq\linearization{\Fcal}(S^0)\wedge X$. The spectrum $\linearization{\Fcal}(S^0)$ is called the \defining{stabilization} of $\Fcal$. 

Recall that $\Fcal$ is {\it special} if the natural map $\Fcal(X \vee Y)\to \Fcal(X)\times \Fcal(Y)$ is an equivalence. 
If $\Fcal$ is a special $\Gamma$-space, then its stabilization is ``almost'' an $\Omega$-spectrum, in the sense that the canonical map $\Fcal(S^n)\to \Omega \Fcal(S^{n+1})$ is an equivalence for $n>0$, and the map $\Fcal(S^0)\to\Omega \Fcal(S^1)$ can be interpreted as group completion. 

A basic example of a (special) $\Gamma$-space is the infinite symmetric product functor $\Sp^\infty$, given by
\[
\Sp^\infty(X)=\underset{n\to \infty}{\colim} \, (X^n)_{\Sigma_n}.
\] 
The stabilization of $\Sp^\infty$ is the Eilenberg--Mac Lane spectrum $H\integers$.

%Another key example is a $\Gamma$-space $\Funitary$, whose stabilization is the connective $K$-theory spectrum~$bu$. We review the construction of $\Funitary$ in Section~\ref{section: Funitary}.

% Segal also showed in \cite{Segal-Categories} how to take a 
% small symmetric monoidal category and associate to it a special $\Gamma$-space, and therefore a connective spectrum. 
% Many important $K$-theory spectra can be constructed from categories in this way. For us 
% a key example is the (topological) category of finite-dimensional complex vector spaces, for which the stabilization of the associated $\Gamma$-space $\Funitary$ is the connective $K$-theory spectrum~$bu$. 
% (See Section~\ref{section: Funitary}.)

%\[
%\stabilization{\Fcal}(X)= \{\Fcal(X), %\Fcal(S^1\wedge X), \ldots, \Fcal(S^k\wedge X), %\ldots \}.
%\]
Let $\Fcal$ be a $\Gamma$-space equipped with a natural 
transformation $\epsilon\colon\Fcal\to \Sp^\infty$. We call $\epsilon$ an 
\defining{augmentation} of~$\Fcal$. The $\Gamma$-space $\Sp^\infty$ has a filtration by $\Gamma$-subspaces 
\[
\Sp^1\subseteq \ldots \subseteq \Sp^m\subseteq \Sp^{m+1}\subseteq \ldots \Sp^\infty.
\]
An augmentation $\epsilon$ of $\Fcal$
induces a filtration of $\Fcal$ by the $\Gamma$-subspaces $\filter{m}{\Fcal}:=\epsilon^{-1}(\Sp^m)$. Each $\filter{m}{\Fcal}$ is itself a $\Gamma$-space (but almost never a special $\Gamma$-space) and can be linearized. In this way one obtains a filtration of the functor~$\linearization{\Fcal}$:
\begin{equation}\label{eq: rank}
\linearization{\filter{1}{\Fcal}}\to \cdots \to\linearization{\filter{m}{\Fcal}} \to \cdots \to\linearization{\Fcal}.
\end{equation}
We call this filtration the \defining{stable rank filtration} of~$\linearization{\Fcal}$. One may also evaluate the sequence of functors~\eqref{eq: rank} at a pointed space $X$, and we call the resulting sequence of spectra the stable rank filtration of $\linearization{\Fcal}(X)$.

% We will call the fitration of $\Fcal$ by $\filter{m}{\Fcal}$ the unstable rank filtration of $\Fcal$, and the filtration of $\stabilization{\Fcal}$ by $\stabilization{\filter{m}{\Fcal}}$ filtration, so we will habitually say rank filtration to mean the stable rank filtration.

The stable rank filtration is the main subject of~\cite{Arone-Lesh-Fundamenta}, where the authors studied in detail the filtration of two $\Gamma$-spaces in particular: $\Sp^\infty$ and $\Funitary$. Here $\Funitary$ is a special $\Gamma$-space whose stabilization is the connective $K$-theory spectrum~$bu$. We will review the construction of $\Funitary$ in Section~\ref{section: Funitary}. 

The stable rank filtration of $\Sp^\infty$ induces the filtration of the Eilenberg--MacLane spectrum $H\mathbb Z$ by the symmetric powers of the sphere spectrum. The stable rank filtration of $\Funitary$ induces a filtration of $bu$ that turns out to be a topological version of the stable rank filtration constructed by Rognes for algebraic $K$-theory~\cite{Rognes-Topology}.

Next, let us describe the subquotients of the stable rank filtration of $\Sp^\infty$ and $\Funitary$. The description involves two finite complexes, that we will denote by~$\Partitions{m}$ and~$\Decompositions{m}$. 
%the complexes of partitions and of direct sum decompositions. We will denote the complex of partitions of~$\{1, \ldots, m\}$ by $\Partitions{m}$ and the complex of decompositions of $\complexes^m$ by~$\Decompositions{m}$. 
These complexes are defined in Sections~\ref{sec:discrete} and~\ref{section: unitary}. For now let us just say that $\Partitions{m}$ is a pointed space with an action of $\Sigma_m$, constructed from the poset of partitions of the set $\{1, \ldots, m\}$. Likewise, $\Decompositions{m}$ is a pointed space with an action of $\U(m)$, constructed from the poset of direct-sum decompositions of $\complexes^m$. 

Let us denote the $m^{th}$ subquotient of the stable rank filtration by $\filmod{m}{m-1}\linearization{\Fcal}$ and let $\hobased G$ denote taking based homotopy orbits under the action of a group~$G$. There are equivalences, proved in~\cite[Theorem 1.12]{Arone-Dwyer} and~\cite[displayed formula 2.24]{Arone-Lesh-Fundamenta} respectively:
\begin{eqnarray}
\filmod{m}{m-1}{\linearization{\Sp^\infty}(S^1)} & \simeq & \Sigma^{\infty} \left(\Partitions{m} \wedge S^m\right)_{\hobased\Sigma_m}\label{eq: symmetric subquotient}
\\
\filmod{m}{m-1}{\linearization{\Funitary}(S^1)} & \simeq & \Sigma^\infty \left(\Sigma\Decompositions{m} \right)_{\hobased \U(m)}. \label{eq: unitary subquotient}
\end{eqnarray}
% \begin{remark}\label{remark: shift}
% Suppose that $X$ is a pointed space and $\Fcal$ is a $\Gamma$-space. Define the \defining{shift of $\Fcal$ by~$X$} to be the $\Gamma$-space $\Fcal_X$ that is defined by the formula $F_X(Z)=F(X\wedge Z)$. 
% %
% \KathrynNote{Should we indicate that $X$ has the trivial filtration?}
% \GregNote{At this point we have not really talked about $\Fcal$ as a functor on filtered spaces, so I would say there is no need to bring up filtration on $X$ now}
% %
% It is easy to see that shift commutes with stabilization, and with the rank filtration. This means, in particular, that for all $m$ there is a natural equivalence
% \[
% \stabilization{(\filter{m}{F_X})}\simeq \stabilization{(\filter{m}{F})}\wedge X.
% \]
% Taking $X=S^1$ we learn, in particular, that the rank filtration commutes with suspension.
% \end{remark}

Our goal in this paper is to give a simplicial refinement of the equivalences~\eqref{eq: symmetric subquotient} and~\eqref{eq: unitary subquotient}. The results of this paper 
are needed in a program by the first and third authors to prove most of the conjectures made in~\cite{Arone-Lesh-Crelle}.

Let us explain what we mean by simplicial refinement of~\eqref{eq: symmetric subquotient} and~\eqref{eq: unitary subquotient}. In the paper~\cite{AL-bar} a simplicial model of the stable rank filtration was constructed as follows. An augmented special $\Gamma$-space $\Fcal$ has an augmentation-preserving action of an $E_\infty$-operad. Fix an $E_\infty$ operad $\Ocal$ acting on~$\Fcal$. Let~$\Ccal$ denote the monad associated with $\Ocal$, as defined in~\cite{May-Geometry}. By construction, there is a left action of $\Ccal$ on $\Fcal$. In other words, $\Fcal$ is a left module over $\Ccal$. Similarly, the suspension spectrum functor $\Sigma^\infty$ is a right module over $\Ccal$. Thus, one may form the two-sided bar construction
 $\Barr(\Sigma^\infty, \Ccal, \Fcal) = \Sigma^\infty \Ccal^\bullet \Fcal$,
which is a simplicial $\Gamma$-spectrum:
% It is a simplicial $\Gamma$-spectrum, which in simplicial degree $k$ is given by~$\Sigma^\infty\Ccal^k\Fcal$:
 \[
 \Sigma^\infty\Fcal  \,\substack{\longleftarrow \\[-0.9em] \longrightarrow \\[-0.9em] \longleftarrow}   \, \Sigma^\infty\Ccal\Fcal \, \substack{\longleftarrow \\[-0.9em] \longrightarrow \\[-0.9em] \longleftarrow \\[-0.9em] \longrightarrow \\[-0.9em] \longleftarrow}  \, \Sigma^\infty\Ccal^2\Fcal \, \cdots  \, \Sigma^\infty\Ccal^{k}\Fcal \cdots.
 \]

%In general, when we have a simplicial object $[k]\mapsto Z(k)$, we write $Z(\bullet)$ to denote the simplicial object, and $|Z(\bullet)|$ for its realization. In particular, $\Sigma^\infty\Ccal^\bullet \Fcal$ is another notation for $\Barr(\Sigma^\infty,\Ccal,\Fcal)$.

There is a natural equivalence $|\Barr(\Sigma^\infty, \Ccal, \Fcal)|\simeq \linearization{\Fcal}$~\cite[Theorem 5.3]{AL-bar}, and we study a simplicial filtration on $\Barr(\Sigma^\infty, \Ccal, \Fcal)$ whose realization gives the stable rank filtration.

Here is how we define the simplicial filtration. The augmentation $\epsilon\colon \Fcal\to \Sp^\infty$ extends to an augmentation $\epsilon_k\colon \Ccal^k\Fcal \to \Sp^\infty$ for each $k$. Such an augmentation induces a filtration of the $\Gamma$-space $\Ccal^k\Fcal$ by $\Gamma$-subspaces $\filter{m}{\Ccal^k\Fcal}\definedas\epsilon_k^{-1}(\Sp^m)$. This filtration extends to a simplicial filtration of the simplicial $\Gamma$-spectrum $\Sigma^\infty\Ccal^\bullet \Fcal$ by simplicial $\Gamma$-subspectra $\Sigma^\infty\filter{m}{(\Ccal^\bullet \Fcal)}$ (\cite[Proposition 4.1]{AL-bar}). More explicitly, $\Sigma^\infty\filter{m}{(\Ccal^\bullet \Fcal)}$ is the following simplicial $\Gamma$-spectrum:
 \[
 \begin{array}{ccccccc}
 \Sigma^\infty\filter{m}{\Fcal} & \substack{\longleftarrow \\[-0.9em] \longrightarrow \\[-0.9em] \longleftarrow} &   \Sigma^\infty\filter{m}{(\Ccal\Fcal)} & \substack{\longleftarrow \\[-0.9em] \longrightarrow \\[-0.9em] \longleftarrow \\[-0.9em] \longrightarrow \\[-0.9em] \longleftarrow} & \Sigma^\infty\filter{m}{(\Ccal^2\Fcal)} & \cdots  & \Sigma^\infty\filter{m}{(\Ccal^{k}\Fcal)} \cdots 
 \end{array}
 \]
 % \begin{remark}
 % Even though $\Sigma^\infty\filter{m}{(\Ccal^\bullet \Fcal)}$ is a suspension spectrum in each simplicial degree, not every face map is the suspension spectrum functor applied to an unstable map (in fact, precisely one face map is not, in each degree).
 % \end{remark}

The main result of~\cite{AL-bar} says that the sequence of functors obtained by taking geometric realizations
 \[
 \cdots \to |\Sigma^\infty \filter{m}{ (\Ccal^\bullet \Fcal)}|\to |\Sigma^\infty \filter{m+1}{(\Ccal^\bullet \Fcal)}|\to \cdots
 \]
  is equivalent to the filtration of $\linearization{\Fcal}$ given in~\eqref{eq: rank}.
\begin{remark}\label{remark: simplicial shift}
The results of~\cite{AL-bar} imply that the functor $|\Sigma^\infty \filter{m}(\Ccal^\bullet \Fcal)|$ is equivalent to $\linearization{\filter{m}{\Fcal}}$. In particular, $|\Sigma^\infty \filter{m}(\Ccal^\bullet \Fcal)|$ is linear. This means that there is a natural equivalence
\[
|\Sigma^\infty \filter{m}{\Ccal^\bullet \Fcal(X)}|\simeq |\Sigma^\infty \filter{m}{ \Ccal^\bullet \Fcal(S^0)}| \wedge X.
\]
However, this equivalence is {\em not} induced by a levelwise simplicial equivalence. For a fixed $k$, the functor $\Sigma^\infty \filter{m}{ (\Ccal^k \Fcal)}$ is not linear (except when $m=1$) and thus there is no equivalence between $\Sigma^\infty \filter{m}{ (\Ccal^k \Fcal(X))}$ and $\Sigma^\infty \filter{m}{ \Ccal^k \Fcal(S^0)}\wedge X$.
\end{remark}
We denote the $m^{th}$ subquotient of the rank filtration in its simplicial form by $\Sigma^\infty\filmod{m}{m-1}(\Ccal^\bullet \Fcal)$. 
As we said above, the purpose of this paper is to give an explicit {\em simplicial} description of the subquotients of the rank filtration for two functors of particular interest. More precisely, we will describe the simplicial subquotients of the rank filtration of $\linearization{\Sp^\infty(S^1)}$,  $\linearization{\Funitary(S^0)}$ and of $\linearization{\Funitary(S^1)}$.
We do this by first proving a general statement (Proposition~\ref{proposition: pass to quotients}) about the associated graded of monadic bar constructions, which (in Corollary~\ref{cor:strategy}) reduces our three statements to combinatorial exercises involving the commutative operad.
 
The statement of our main results invokes a particular simplicial model of the complexes of partitions $\Partitions{m}$, and the complex of direct-sum decompositions $\Decompositions{m}$. These spaces are defined as geometric realizations of certain pointed simplicial spaces (see Definition~\ref{def:SigmaP_m} and~\ref{def:decompositions}). We will not always distinguish notationally between a simplicial space and its geometric realization. But our first main result, Theorem~\ref{theorem:main} below, refers to a specific simplicial structure of $\Partitions{m}$ and~$\Decompositions{m}$.
 
Furthermore, to state our main result for the rank filtration of~$\linearization{\Funitary(S^1)}$ we need to describe a certain local twist of~$\Decompositions{m}$. The space $\Decompositions{m}$ is a simplicial 
object in the category whose objects are disjoint unions of $\U(m)$-orbits together with a disjoint basepoint, and morphisms are pointed $\U(m)$-equivariant maps. There is a functor from this category to the category of $\U(m)$-spaces which sends a homogeneous space $H\,\backslash\! \U(m)$ to the space~$S^{\ad_H} \wedge_H \U(m)_+$. Applying this functor to each $\U(m)$-orbit occurring in the simplicial model for $\Decompositions{m}$ we obtain a new pointed simplicial $\U(m)$-space, which we denote~$\TwistedDec{m}$. Details are given in Section~\ref{sec:FU(S1)-main}.
 
Now we can state our first main result. \normalmarginpar
\begin{theorem}\label{theorem:main}
For all $m\ge 1$ there are levelwise simplicial equivalences
 \begin{eqnarray} \label{eq: classic S^1}
 \Sigma^\infty \filmod{m}{m-1}{ (\Ccal^\bullet \Sp^\infty(S^1))}
 &\simeq &\Sigma^\infty (\Partitions{m}\wedge S^m)_{\hobased\Sigma_m} \\[5pt] \label{eq: unitary S^0}
  \Sigma^\infty \filmod{m}{m-1}{ (\Ccal^\bullet \Funitary(S^0))}
 &\simeq &\Sigma^\infty (\Decompositions{m})_{\hobased \U(m)} \\[5pt]
 \label{eq: unitary S^1}
   \Sigma^\infty \filmod{m}{m-1}{ (\Ccal^\bullet \Funitary(S^1))}
 &\simeq &\Sigma^\infty (\TwistedDec{m})_{\hobased \U(m)}.
 \end{eqnarray}
\end{theorem}
\begin{remark}
The previously known equivalences~\eqref{eq: symmetric subquotient} and~\eqref{eq: unitary subquotient} tell us that, respectively~\eqref{eq: classic S^1} and~\eqref{eq: unitary S^0} become true upon passing to geometric realization. So the new content of~\eqref{eq: classic S^1} and~\eqref{eq: unitary S^0} is that there is a {\it levelwise simplicial equivalence} for specific simplicial models of these spectra. On the other hand, the model given in~\eqref{eq: unitary S^1} is new. To our knowledge, our local twisting construction itself is new. 
\end{remark}
\begin{remark}
By comparing the right hand sides of~\eqref{eq: unitary S^0} and~\eqref{eq: unitary S^1}, and applying Remark~\ref{remark: simplicial shift}, we conclude that there is an equivalence of geometric realizations
\begin{equation}\label{eq: twist}
\Sigma^\infty |(\TwistedDec{m})_{\hobased \U(m)}|\simeq S^1\wedge \Sigma^\infty |(\Decompositions{m})_{\hobased \U(m)}|.
\end{equation}
But this is certainly not induced by a levelwise equivalence of simplicial spectra. In fact, the equivalence~\eqref{eq: twist} is not obvious from the definition. To prove equivalence~\eqref{eq: twist} directly is a doable, but not entirely trivial exercise.
\end{remark}
\subsubsection*{The skeletal filtration of the subquotients}
Our main application of Theorem~\ref{theorem:main} is a vanishing result for the homotopical spectral sequences arising from the skeletal filtrations of the simplicial spectrum $ \Sigma^\infty \filmod{m}{m-1}{ (\Ccal^\bullet \Sp^\infty(S^1))}$ and the simplicial spectrum $   \Sigma^\infty \filmod{m}{m-1}{ (\Ccal^\bullet \Funitary(S^1))}$. This result plays a key role in~\cite{AL_Whitehead}.

To be more specific, Theorem~\ref{theorem:main} enables us to interpret the skeletal spectral sequences for $\filmod{m}{m-1}{\linearization{\Sp^\infty}(S^1)}$ and $\filmod{m}{m-1}{\linearization{\Funitary}(S^1)}$ in terms of Bredon homology of $\Partitions{m}$ and $\Decompositions{m}$ respectively. A vanishing result for the Bredon homology of $\Partitions{m}$ is  proved in~\cite{ADL2}. Together with equivalence~\eqref{eq: classic S^1}, the result of~\cite{ADL2} implies the desired result about the skeletal spectral sequence of $\Sigma^\infty \filmod{m}{m-1}{ (\Ccal^\bullet \Sp^\infty(S^1))}$. The details of this are discussed in~\cite{AL_Whitehead}.

To obtain the desired vanishing of the spectral sequence for $\Sigma^\infty \filmod{m}{m-1}{ (\Ccal^\bullet \Funitary(S^1))}$ we need a vanishing result for the Bredon homology of $\Decompositions{m}$. In fact, a vanishing result for the Bredon homology of $\Decompositions{m}$ is proved in~\cite{ADL3}. However, the result of~\cite{ADL3} applies to Bredon homology of $\Decompositions{m}$ with coefficients in a {\it coMackey} functor. But it turns out that for our application we need a vanishing result for Bredon homology with coefficients in the {\it  covariant part of a Mackey functor.} For a finite group, there is no real difference between Mackey and coMackey functors. But in our case the acting group is $\U(m)$, and there does not seem to be a formal way to deduce the vanishing result for homology in a Mackey functor from vanishing for homology in a coMackey functor. We prove the required Bredon vanishing result in Section~\ref{sec:vanishing}. Our proof closely mimics the one in~\cite{ADL3}, except for a key new ingredient: a possibly novel transfer between the local twists of spaces. The twisted transfer is constructed in Appendix~\ref{sec:transfer-appendix}. 

\subsection*{Organization of the paper}
The first half of the paper (Sections~\ref{sec:circ-prod}--\ref{sec:grmonad} along with Appendix~\ref{sec:appendix}) proves a general statement (Proposition~\ref{proposition: pass to quotients})
relating the associated graded of the operadic bar construction $\Barr(\Sigma^\infty, \Ccal, Z)$ on a filtered space $Z$ to a bar construction $\Barr(\Sigma^\infty, \grmonad{}, \Qcal Z)$ on the associated graded space $\Qcal Z$. This is a special case of a more general framework, given in Appendix~\ref{sec:appendix}, for producing maps between monadic bar constructions. In Section~\ref{sec:circ-prod} we introduce various generalizations of the composition product of symmetric sequences which make sense in filtered and graded settings with group actions. In Section~\ref{sec:Q} we study the associated graded functor and define the associated graded monad $\grmonad$. In Section~\ref{sec:grmonad} we show that our setup satisfies the hypotheses required by Proposition~\ref{prop:category-theory} to prove the bar construction comparison statement. After assuming a few more hypotheses we also prove a stronger comparison statement (Corollary~\ref{cor:strategy}) which gives a blueprint for proving the three parts of Theorem~\ref{theorem:main}.

The second half of the paper is devoted to applying this theory.
The three equivalences \eqref{eq: classic S^1}, \eqref{eq: unitary S^0}, and \eqref{eq: unitary S^1} are proved in Sections~\ref{sec:discrete}, \ref{section: unitary}, and \ref{sec:FU(S1)-main}, respectively. Section~\ref{section: Funitary} gives details about the construction of $\Funitary$. Section~\ref{sec:FU(S1)}, which is preparation for Section~\ref{sec:FU(S1)-main}, calculates the associated graded of $\Funitary\left(S^1\right)$. Section~\ref{sec:FU(S1)-main} describes the local adjoint twist functor $\twist$ and uses it for the last part of Theorem~\ref{theorem:main}.

Finally in Section~\ref{sec:vanishing} we prove the vanishing result for the skeletal filtration of $\Sigma^\infty \filmod{m}{m-1}{ (\Ccal^\bullet \Funitary(S^1))}$. The proof in Section~\ref{sec:vanishing} follows closely the proof in~\cite{ADL3}, except that it assumes the existence of a twisted transfer. The twisted transfer is constructed in Appendix~\ref{sec:transfer-appendix}.

\subsection*{Notation and terminology}
Spaces are assumed to be compactly generated weakly Hausdorff.

Suppose $U$ and $V$ are complex inner product spaces. We let $\LinIsom(U, V)$ denote the space of complex linear maps from $U$ to $V$ that preserve the inner product.

The inner product spaces that we will consider are the standard finite dimensional ones $\complexes^m$, and the infinite dimensional one $\complexes^\infty\definedas\bigcup_{m=0}^\infty \complexes^m$. By definition, $\complexes^\infty$ is the space of infinite sequences of complex numbers, with finitely many non-zero terms.

Let us recall that for finite $m$ the space $\LinIsom(\complexes^m, \complexes^m)$ is homeomorphic to $\U(m)$, but $\LinIsom(\complexes^\infty, \complexes^\infty)$ is contractible, and is not equivalent to $U\definedas\bigcup_{m=0}^\infty \U(m)$.

Let $\complexes^{n\infty}$ denote $(\complexes^\infty)^{\oplus n}$. The sequence $\{\LinIsom((\complexes^{n\infty}), \complexes^\infty)\}_{n=0}^\infty$ forms an operad. It is known as {\it the linear isometries operad}, and will be denoted by $\LinIsomOper$.

\subsection*{Acknowledgements}
The second author was supported by NSF grants DMS-2204357 and DMS-2427220.

\subsection*{AI disclosure} The twisted transfer was constructed with the aid of Claude Opus 5.5 (Anthropic). The mathematical contribution of AI is concentrated in Appendix~\ref{sec:transfer-appendix}. In the rest of the paper AI was used for proofreading and minor editing. The authors accept full responsibility for the content of the paper.

%%%%%%%%%%%%%%%%%%%%%%%%%%%%%%%%%%%%%%%%%%%%%%%
%%% NEW SECTION
%%%%%%%%%%%%%%%%%%%%%%%%%%%%%%%%%%%%%%%%%%%%%%%

\section{Filtered spaces and $\Gbold$-sequences} \label{sec:circ-prod}

\begin{definition}
\label{definition: filtered space}
A \defining{filtered space} is a space $Z$ with a filtration
\[
Z(0)\subseteq Z(1) \subseteq \ldots \subseteq Z
\]
of CW complexes with cellular inclusions such that $Z = \bigcup_{m\geq 0} Z(m)$.
Let $\Topfilt$ denote the category of filtered spaces.
\end{definition}
\begin{remark}
Let $\naturals_{\le}$ denote the poset of non-negative integers, with the usual order.
Filtered spaces are cofibrant objects in 
$\Fun(\naturals_{\leq}, \Top)$ with the projective model structure.
\end{remark}

\begin{examples}
\label{examples}
In each case, the inclusions $Z(m)\subseteq Z(m+1)$ are cellular inclusions, hence cofibrations.
\begin{itemize}
    \item $Z=\Sp^\infty S^1$, filtered as $Z(m) = \Sp^m S^1$. This has associated
	graded
	$$ Z(m)/Z(m-1) \simeq \begin{cases} S^1 & m=1\\\ast & m>1 \end{cases} $$
	(see Lemma~\ref{lemma:Sp-S1}).
    \item $Z=\Funitary\left(S^0\right) \cong \bigsqcup_{m\geq 0}\BU(m)$ with
	filtration $Z(m) \cong \bigsqcup_{i=0}^m \BU(i)$. This has
	associated graded $Z(m)/Z(m-1)\cong \BU(m)_+$ for $m\geq 1$.
    \item $Z=\Funitary\left(S^1\right)\cong \U$ (see Theorem~\ref{thm:harris}), with filtration given by the codimension of the fixed subspace. The filtration quotients are given in Proposition~\ref{proposition: subquotients for U}. 
% (note the filtration is different from that by the $\U(m)$)
\end{itemize}
\end{examples}

This paper studies the associated graded functor from filtered
spaces to graded spaces. In Sections~\ref{section: unitary}--\ref{sec:FU(S1)-main}, we also consider graded spaces with an action of the unitary group,
and so we consider the more general notion of $\Gbold$-sequences.

\begin{definition} \label{def:G}
Let $(G_n)_{n\geq 0}$ be one of the following sequences of groups: $(\Sigma_n)_{n\geq 0}$, $(\U(n))_{n\geq
0}$, or the constant sequence on the trivial group.
Define the category $\Gbold$ as follows. In all
cases, $\ob(\Gbold)= \naturals$ is the set of non-negative integers. Define the
morphisms of $\Gbold$ by
$$ \Gbold(n,m)=
\begin{cases} 
G_n & n=m
\\\emptyset & n\neq m.
\end{cases} $$
In the case $G_n = \Sigma_n$, we write
$$\Finiso \definedas \textbf{G}. $$
\end{definition}
In this case, $\Gbold$ is the skeletal category of finite sets and bijections.
In the case $G_n = e$, $\Gbold$ is the discrete category on the object set
$\naturals$. In the case when $G_n=\U(n)$, $\Gbold$ is a topological category of finite-dimensional unitary spaces and isomorphisms.

Next we define another indexing category.

\begin{definition} \label{def:G-leq} 
Let $\Fininj$ denote the skeletal category of finite sets and injections.
\end{definition}

There are several important examples of functors out of these categories.
First, given a pointed space~$Z$,
%{More generally, this construction can be applied to a pointed object in a symmetric monoidal category}
one can define a functor $Z^{\whatever}\colon \Fininj \to \Topstar$, where
$n$ goes to $Z^n$ and morphisms go to inclusions at the
basepoint of~$Z$.
Second, while it is customary to view operads that are trivial in arity $0$ as symmetric sequences, it can be beneficial to view operads with non-trivial arity zero as \emph{contravariant} functors out of $\Fininj$.
This perspective is taken in~\cite{Fresse17, May-Zhang-Zou-operads}, and we will also adopt it in Section~\ref{sec:grmonad}.

\begin{definition}
For $\Gbold$ as in Definition \ref{def:G},
a $\Gbold$-sequence is a functor $\Gbold^{op}\to \Top_*$.
A $\Fininj$-sequence is a functor $\Fininj^{op}\to \Top$.
\end{definition}
We choose this pointedness convention because the $\Gbold$-sequences of
interest will be targets of the associated graded functor.
Concretely, a $\Gbold$-sequence is a sequence of pointed spaces
$X(0),X(1),X(2),\dots$ along with a (right) $G_n$-action on $X(n)$ for every
$n$.
%(The $(-)^{op}$ evidently does not matter but we state the definition this
%way for compatibility with standard definitions.)

\begin{example}\hfill
\begin{itemize} 
\item If $G_n = e$, a $\Gbold$-sequence is a \emph{pointed graded space}, a sequence
of pointed spaces $X(0), X(1), X(2), \ldots$ with no additional structure.
A map of pointed graded spaces $X\rightarrow Y$ is a sequence of pointed maps
$X(m)\rightarrow Y(m)$.
Let $\Topgr$ denote the category of pointed graded spaces.
\item If $G_n = \Sigma_n$, a $\Gbold$-sequence is a \emph{symmetric sequence}, a
sequence of pointed spaces $X(0),X(1),X(2),\dots$ along with a right action of
$\Sigma_n$ on $X(n)$.
\item If $G_n = \U(n)$, a $\Gbold$-sequence will be called a
\emph{unitary sequence}. It is a sequence of pointed spaces $X(0),X(1),X(2),\dots$
along with a right action of $\U(n)$ on $X(n)$.
\end{itemize}
\end{example}

Let $\Gcal$ be one of $\Gbold^{op}$ (for $\Gbold$ as in
Definition~\ref{def:G}), $\naturals_{\leq}$, $\naturals_{\leq}^{op}$, $\Fininj$, or
$\Fininj^{op}$.
In all cases, there is a natural symmetric monoidal structure on $\Gcal$ which extends addition of the
objects. Let $\Top_*$ denote the symmetric monoidal category $(\Top_*, \sm,
S^0)$ and let $\Top$ denote $(\Top, \times, \ast)$.
If $\Tcal$ denotes one of these categories,
then $\Fun(\Gcal,\Tcal)$ can be given a symmetric monoidal 
structure via Day convolution.
Given $Y$ in $\Fun(\Gcal,\Tcal)$, let 
$Y^{\boxtimes i}$ denote $i$-fold Day convolution of $Y$ with itself.

In all cases, for $n\in \naturals$, $(Y^{\boxtimes \whatever})(n)$ can
be viewed as a functor from $\Finiso$ to $\Tcal$, where the
$\Sigma_k$-action on $Y^{\boxtimes k}(n)$ permutes the
factors. If $Y$ is unital (i.e., it is equipped with a map from
the unit object in its category), then $(Y^{\boxtimes \whatever})(n)$ can be
given the structure of a functor from $\Fininj$ to $\Tcal$
by sending an inclusion
$[k]\to [k+1]$ to the map $Y^{\boxtimes k}(n) \to Y^{\boxtimes k+1}(n)$ that inserts the unit in the appropriate place.

\begin{definition}[Kelly product (cf. \cite{May-Zhang-Zou-operads})] \label{def:circ}
Let $\Tcal$ be one of $\Top$ or $\Top_*$.
Given $\Ocal\in \Fun(\Finiso^{op}, \Tcal)$ and an object $Y\in \Fun(\Gbold^{op},
\Tcal)$, define $\Ocal\circ Y\in \Fun(\Gbold^{op}, \Tcal)$ by
$$ (\Ocal \circ Y)(n) = \Ocal(\whatever)\otimes_{\Finiso} (Y^{\boxtimes \whatever})(n). $$
To disambiguate the different cases, we write $\circN$ for $\circ$ in the case $G_n$ is the
trivial group (i.e., $Y$ is a graded sequence), $\circS$ in the case $G_n =
\Sigma_n$ (i.e., $Y$ is a symmetric sequence), and $\circU$ in the case $G_n =
U(n)$ (i.e., $Y$ is a unitary sequence).

Let $\Gcal$ be one of
$\naturals_{\leq}$ or $\Fininj^{op}$. Given
$\Ocal\in \Fun(\Fininj^{op}, \Tcal)$ and unital
$Y\in \Fun(\Gcal, \Tcal)$, define $\Ocal\circar Y\in \Fun(\Gcal, \Tcal)$ by
$$ (\Ocal \circar Y)(n) = \Ocal(\whatever)\otimes_{\Fininj} (Y^{\boxtimes \whatever})(n). $$
To disambiguate, we write $\circarN$ for the composition of $\Fun(\Fininj^{op}, \Tcal)$ with $\Fun(\naturals_{\leq}, \Tcal)$
and $\circL$ for the product of two objects in $\Fun(\Fininj^{op}, \Tcal)$.
\end{definition}
\begin{remark}
The $\circ$ product defines a left tensoring of $\Fun(\Gbold^{op}, \Tcal)$ over
$\Fun(\Finiso^{op}, \Tcal)$. The $\circar$ product defines left tensorings
of $\Fun(\Fininj^{op}, \Tcal)$ and $\Fun(\naturals_{\leq}, \Tcal)$, respectively, over
$\Fun(\Fininj^{op}, \Tcal)$.
\end{remark}

\begin{example}\label{ex:kelly-product}\hfill
\begin{itemize} 
\item If $Z$ and $Z'$ are filtered spaces (viewed as functors
$\naturals_{\leq}\to \Top$), then $Z\boxtimes Z'$ is a filtered space whose
underlying space is $Z \times Z'$ and filtration is given by
\begin{equation}\label{eq:product-filtration} (Z\times Z')(m) = \bigcup_{i+j\leq m} Z(i) \times Z'(j).
\end{equation}
If $\O$ is a $\Fininj$-sequence and $Z$ is a pointed filtered
space, then
\begin{equation}\label{eq:O-times-Z} \O\circarN Z \cong \bigsqcup_{n\geq 0} \Ocal(n)
\times_{\Sigma_n} Z^n\Big/ \sim \end{equation}
with relations $(t, (z_1,\dots, z_i,*,z_{i+1},\dots,z_n)) \sim (d_i(t),
(z_1,\dots,z_n))$ where $d_i:n\to n+1$ is a morphism in $\Fininj$.
\item If $G_n$ is the trivial group, then Day
convolution of pointed graded spaces has the formula
\begin{equation} \label{eq: graded product} 
(X\wedge Y)(m) = \bigvee_{i+j=m}X(i)\wedge Y(j).
\end{equation}
If $\Pcal$ is a symmetric sequence with $\Pcal(0)=*$ and $X$ is a pointed graded
space, then
$$ (\Pcal\circN X)(m) = \bigvee_{n\geq 1}
\Pcal(n)\wedge_{\Sigma_{n}} (X^{\sm n})(m). $$
(The only effect of removing the restriction $\Pcal(0)=*$ is to index the wedge
over $n\geq 0$ instead of $n\geq 1$, but we state it this way because this is
the case we use.)
\item The Day convolution of two $\Gbold$-sequences $X,Y$ is
$$ (X\boxtimes Y)(m) = \bigvee_{i+j=m} (X(i)\sm Y(j))\sm_{G_i \x G_j} {G_m}_+ $$
and $(X\boxtimes X)(m)$ has a $\Sigma_2$-action that sends $(x_1, x_2,
\sigma)$ in the $(i,j)$ summand to $(x_2, x_1, \tau \circ \sigma)$ in the $(j,i)$
summand where $\tau\in \Sigma_m$ is the block permutation swapping $\{ 1,\dots,i
\}$ and $\{ i+1,\dots,m \}$. Given a symmetric sequence $\O$ with $\O(0)=*$, we have
\begin{equation}\label{eq:kelly-explicit} (\Ocal\circ X)(m) = \bigvee_{n\geq 1} \O(n) \sm_{\Sigma_n}
\bigvee_\attop{\alpha=(\alpha_1,\dots,\alpha_n)\\\sum \alpha_i=m} (X(\alpha_1)\sm \dots
\sm X(\alpha_n)) \sm_{G_\alpha} {G_m}_+
\end{equation}
where $G_\alpha \definedas G_{\alpha_1}\x \dots \x G_{\alpha_n}$ and the
action of $\Sigma_n$ on the wedge is the obvious generalization of the
$n=2$ case described above.

In the case $\Gbold=\Finiso$, the Kelly product $\circS$ recovers
the usual composition product of symmetric sequences.
\end{itemize}
\end{example}
We will use these products extensively to succinctly denote the operations
associated to operads and their algebras; see Section~\ref{sec:grmonad}.

\begin{theorem}[\cite{May-Zhang-Zou-operads}] \label{thm:MC}  %\GregNote{ \eva{In general I agree that $\Fun(\mathbf{G}, \Top)$ is left tensored over $\Fun(\Finiso, \Top)$ but here it's like saying $M$ is an $R$-module in the case $M=R$. A reference in MZZ might be Theorems 0.12 and 0.13, though those also say more.}}
Let $\Fun^0(-,-)$ denote the category of unital functors, namely functors
with a map from the Day convolution unit $u$.
Then we have monoidal categories
\begin{align*}
(\Fun^0(\Fininj^{op}, \Top), \circL, \one_\Fininj\definedas (*,*,\emptyset,\dots))
\text{ with } u = (*,\emptyset,\emptyset,\dots),
\\(\Fun^0(\Fininj^{op}, \Top_*), \circL, (S^0,S^0,*,\dots))
\text{ with } u = (S^0,*,*,\dots),
\\(\Fun(\Finiso^{op}, \Top), \circS, (\emptyset, *, \emptyset, \dots))
\text{ with } u = (*,\emptyset,\emptyset,\dots),
\\(\Fun(\Finiso^{op}, \Top_*), \circS, \onetriv_{S^0}\definedas (*, S^0, *, \dots))
\text{ with } u = (S^0,*,*,\dots).
\end{align*}
\end{theorem}

We will need a more general form of associativity which is necessary to view
$\Fininj$-sequences and $\Gbold$-sequences as modules over monoids
in the monoidal categories above.

\begin{proposition} \label{prop:associativity}\hfill
\begin{enumerate} 
\item Let $\Ocal$ and $\Pcal$ be $\Fininj$-sequences with $\Pcal$ unital, and
let $Z\in \Fun(\Gcal, \Top)$ be a unital sequence where $\Gcal = \Fininj^{op}$
or $\naturals_{\leq}$. Then
$$ (\Ocal\circL \Pcal)\circar Z \cong \Ocal\circar (\Pcal\circar Z) $$
where $\circar$ without subscript denotes the Kelly product of $\Fininj$-sequences with unital objects of $\Fun(\Gcal, \Top)$.
\item Let $\Ocal$ and $\Pcal$ be $\Finiso$-sequences, and let $Z$ be a
$\Gbold$-sequence. Then
$$ (\Ocal\circS \Pcal)\circ Z \cong \Ocal\circ (\Pcal\circ Z) $$
where $\circ$ without subscript denotes the Kelly product of $\Finiso$-sequences with $\Gbold$-sequences.
\end{enumerate}
\end{proposition}
%\eva{The only thing in the proof of \cite[Prop. 4.7]{May-Zhang-Zou-operads} that
%isn't just rearranging coends is the claim
%$$ \Finiso(m, k_1+k_2) \otimes_{m\in \Finiso} X^{\boxtimes m}(n) \cong
%X^{\boxtimes k_1+k_2}(n) $$
%where $m, k_1, k_2\in \Finiso$ and $n\in \Gbold$ and $\boxtimes$ is Day
%convolution in $\Gbold$-sequences. I think this just follows from applying
%the ``co-Yoneda lemma'' (\cite[Lemma 1.6]{May-Zhang-Zou-operads})
%$$ G \cong G(c)\otimes_{c\in \Gamma} \Gamma(-,c)\text{ for } G:\Gamma^{op}\to
%\mathcal{C} $$
%to $X^{\boxtimes -}(n): (\Finiso^{op})^{op} \to \Top_*$, where $\boxtimes$ is
%Day convolution in $\Gbold$-sequences.
%}

\begin{proof}
(1) If $\Gcal = \naturals_\leq$, this is given by~\cite[Theorem 6.2]{May-Zhang-Zou-operads}.
If $\Gcal = \Fininj^{op}$, the calculation from~\cite[Theorem
6.2]{May-Zhang-Zou-operads},
\begin{align*}
(\Ocal\otimes_\Fininj \Pcal^{\boxtimes\whatever})\otimes_\Fininj Z^{\boxtimes\whatever}
 & \cong \Ocal\otimes_\Fininj (\Pcal^{\boxtimes\whatever}\otimes_\Fininj
 Z^{\boxtimes\whatever}) \cong \Ocal \otimes_\Fininj (\Pcal\otimes_\Fininj
 Z^{\boxtimes\whatever})^{\boxtimes\whatever},
\end{align*}
follows by using~\cite[Proposition 4.7]{May-Zhang-Zou-operads} in the last
isomorphism.

(2) This works the same as (1); the proof
of~\cite[Proposition 4.7]{May-Zhang-Zou-operads} goes through in our slightly
generalized setting.
\end{proof}

%%%%%%%%%%%%%%%%%%%%%%%%%%%%%%%%%%%%%%%%%%%%%

\section{Monoidality of the associated graded functor}\label{sec:Q}
Given an operad $\Ocal$, there is an associated monad $\monad{\Ocal}$ on
filtered spaces. The goal of this section is to consider how the associated
graded functor interacts with $\monad{\Ocal}$ and similar constructions. More generally, we define a
monad $\grmonadG_{\Ocal}$ on $\mathbf{G}$-sequences
(Definition~\ref{definition: Cgr}, Proposition~\ref{prop:grmonad-is-monad}).
In the next section, we specialize to the case of the trivial group (so
$\grmonadG_{\Ocal}=:\grmonad_{\Ocal}$ is a monad on graded spaces) and show that the associated
graded takes the monadic bar construction on $\monad{\Ocal}$ to the monadic bar
construction on $\grmonad_{\Ocal}$
(Proposition~\ref{proposition: pass to quotients}). Most of the work of this
section goes into proving that the associated graded is monoidal with respect to
the Kelly product (Corollary~\ref{cor:Q-monoidal}).

Since we want associated graded to be a functor from filtered spaces to
\emph{pointed} graded spaces, it is not clear how to define the zeroth
associated graded. In Definition~\ref{def:Q}, we give two versions of the
associated graded functor: $\Qplus$ adds a disjoint basepoint in grading zero,
and $\Qcal$ sets $(\Qcal Z)(0) = *$. We prove monoidality for the former, but the
latter is the one we want in order to define $\grmonad_{\Ocal}$.
\begin{definition}[Associated graded]\label{def:Q}
Define $\Qplus: \Topfilt \to \Topgr$ by
$$ (\Qplus Z)(m)\definedas\begin{cases} Z(m)/Z(m-1) & m\geq 1\\Z(0)_+ & m=0. \end{cases}$$
Define $\Qcal: \Topfilt \to \Topgr$ by
$$ (\Qcal Z)(m)\definedas\begin{cases} Z(m)/Z(m-1) & m\geq 1\\\ast & m=0. \end{cases}$$
We will also use the notation $\Qcal_m Z \definedas (\Qcal Z)(m)$.
\end{definition}
One can interpret $(\Qplus Z)(0)$ as $Z(0)/Z(-1)$ if one takes
the convention that $Z(-1)=\emptyset$.
Next, we show that $\Qplus$ and its variants satisfy a number of versions of
monoidality
(Lemma~\ref{lem: Q-monoidal-basic}, Lemma~\ref{lem: Q-monoidal-coend}, and
Proposition~\ref{prop: Q-monoidal-circ}).

\begin{lemma}\label{lem: Q-monoidal-basic}
The functor $\Qplus:\Topfilt\to \Topgr$ is strong symmetric monoidal; that is,
there is a natural isomorphism
%\GregNote{I found a closely related statement in~\cite[Theorem 3.8]{Walton-Yadav}. Their result does not quite cover the case that we need, exactly because our associated graded functor changes the ground category from $\Top$ to $\Top_*$. But the basic idea is probably the same. \eva{This assumes the categories are abelian and talks about cokernels. There's also Gwilliam-Pavlov ``Enhancing the filtered derived category'', Thm. 1.13 which works with $\infty$-categories. I expect there to be a statement about model categories that replaces cokernel with homotopy cokernel (which equals the quotient since the maps here are cofibrations). This is probably derivable from the $\infty$-category version but I don't know enough about $\infty$-categories... I think the basepoint issue isn't a big issue: adding a disjoint basepoint levelwise is a monoidal inclusion from $(\Topfilt, \times, *) \to (\Topfilt_*, \sm, S^0)$ and the associated graded of $X_+\in \Topfilt_*$ equals the associated graded of $X\in \Topfilt$.}}
$$\Qplus(X\times Y) \cong (\Qplus X) \sm (\Qplus Y)$$
for filtered spaces $X,Y$ that is associative, unital, and commutative.
Here the filtration on $X\times Y$ is given as a Day convolution, or explicitly in~\eqref{eq:product-filtration}.
\end{lemma}

To prove Lemma~\ref{lem: Q-monoidal-basic} we will use the following elementary lemma, which we state without proof.

\begin{lemma}\label{lemma: elementary}
Suppose $B$ is a topological space, and $A, B_1, \ldots, B_k$ are closed subsets of~$B$, satisfying $B=\bigcup_{i=1}^k B_i$ and $B_i\cap B_j\subseteq A$ whenever $1\le i< j\le k$. Then the  inclusions $B_i \to B$ induce a homeomorphism
\[
\bigvee_{i=1}^k B_i/(B_i\cap A)\xrightarrow{\cong} B/A.
\]
\end{lemma}

\begin{proof}[Proof of Lemma~\ref{lem: Q-monoidal-basic}]
Observe that $(X\times Y)(m)$ can be written as a union of the spaces
$X(i) \times Y(j)$, indexed over ordered pairs $(i,j)$ where $i+j = m$ and $i,j\geq 0$.
Apply Lemma~\ref{lemma: elementary}
to the inclusion of $(X\times Y)(m-1)$
into $(X\times Y)(m)$ with this union decomposition to get
\begin{align*}
(X\times Y)(m) & / (X\times Y)(m-1)
\\ & \cong \bigvee_{i+j = m} (X(i)\times
Y(j))\big/ \big((X(i)\times Y(j))\cap (X\times Y)(m-1)\big)
\\ & \cong \bigvee_{i+j = m} (X(i)\times
Y(j))\big/ \big( (X(i-1) \times Y(j))\cup (X(i) \times Y(j-1)) \big)
\\ & \cong \bigvee_{i+j = m} (\Qplus X)(i) \sm (\Qplus Y)(j).
\end{align*}
(Note that the hypotheses of Lemma~\ref{lemma: elementary}
are satisfied because cofibrations are closed inclusions.)
This is also true for $m=0$ with the convention that $X(-1) = \emptyset$,
since in that case
$(\Qplus X)(0) = X(0)_+ = X(0)/X(-1)$.
The associative, unital, and commutative properties are clear from the above
isomorphisms.
\end{proof}

\begin{lemma} \label{lem:Q-adjoint}
$\Qplus:\Topfilt\to \Topgr$ extends to a functor $\Fun(\naturals_{\leq},
\Top)\to \Topgr$. This extension has a right adjoint, and thus commutes with colimits (computed levelwise).
\end{lemma}
%\EvaNote{See \url{https://math.stackexchange.com/q/3306977/}\greg{See also https://mathoverflow.net/questions/263/what-is-the-universal-property-of-associated-graded !, especially Nicolas Schmidt's answer}}
\begin{proof}
The extension $\Fun(\naturals_\leq, \Top)\to \Topgr$ takes a diagram $(Z(0)\too{i_0}
Z(1)\too{i_1} \dots)$ to the graded space whose $m^{th}$ space is
$Z(m)/i_{m-1}(Z(m-1))$. The right adjoint functor $\Topgr\to
\Fun(\naturals_\leq,\Top)$ sends a pointed graded space $X$ to the diagram
$(X(0)\too{0}X(1)\too{0}\dots)$ where $0:X(i)\to X(i+1)$ is the constant basepoint function. Thus $\Qplus$ commutes with colimits. Note that colimits in
$\Fun(\naturals_\leq, \Top)$ are computed levelwise.
\end{proof}

It is useful to unify the settings of
sequences of spaces (e.g., operads) and filtered spaces by considering
sequences of filtered spaces, though in practice the examples will be
one of the two motivating types. We extend the definition of the
two associated graded functors, first defined in Definition~\ref{def:Q} for filtered
spaces, to this setting.

\begin{definition}\label{def:Q-extended}
Let $\Gcal$ be one of the categories $\Fininj$, $\Fininj^{op}$, $\Finiso$, or $\Finiso^{op}$.
\begin{enumerate} 
\item Define $\Qplus: \Fun(\Gcal, \Topfilt)\to \Fun(\Gcal, \Topgr)$ to be
composition with $\Qplus:\Topfilt\to \Topgr$; that is, $(\Qplus \Scal)(n)=\Qplus(\Scal(n))$.
\item Define $\Qplus:\Fun(\Gcal, \Top)\to \Fun(\Gcal, \Top_*)$ as a special case
of (1) where a space $Z$ is given the filtration $Z(m) \definedas Z$ for all $m\ge 0$.
That is, for $\Ocal\in \Fun(\Gcal, \Top)$ we have
$(\Qplus \Ocal)(n) = \Ocal(n)_+$ for all $n$.
\item Define $\Qcal: \Fun(\Gcal, \Topfilt)\to \Fun(\Gcal, \Topgr)$ by
$$ (\Qcal \Scal)(n) = \begin{cases} \Qplus (\Scal(n)) &  n> 0 \\ \Qcal(\Scal(0)) & n = 0. \end{cases} $$
%The modified structure maps in $\Qcal\Scal$ come from the canonical maps into
%and out of the basepoint.
\item Define $\Qcal: \Fun(\Gcal, \Top)\to \Fun(\Gcal, \Top_*)$ as a special
case of (3) where a space is given the trivial filtration. That is, for
$\Ocal\in \Fun(\Gcal, \Top)$, we have
$$ (\Qcal \Ocal)(n) = \begin{cases} \Ocal(n)_+ &  n> 0 \\ * & n = 0. \end{cases} $$
\end{enumerate}
\end{definition}

\begin{lemma}\label{lem: Q-monoidal-coend}\hfill
\begin{enumerate} 
\item Let $\Scal\in \Fun(\Fininj^{op}, \Topfilt)$ and $\Scal'\in \Fun(\Fininj,
\Topfilt)$. Then there is a natural isomorphism
$$ \Qplus(\Scal \otimes_\Fininj \Scal') \cong \Qplus(\Scal)\otimes_\Fininj
\Qplus(\Scal'). $$
\item Let $\Scal\in \Fun(\Finiso^{op}, \Topfilt)$ and $\Scal'\in \Fun(\Finiso,
\Topfilt)$.
Then there is a natural isomorphism
$$ \Qplus(\Scal \otimes_\Finiso \Scal') \cong \Qplus(\Scal)\otimes_\Finiso
\Qplus(\Scal'). $$
\end{enumerate}
\end{lemma}
\begin{proof}
This follows from the pointwise formula for coends, Lemma~\ref{lem: Q-monoidal-basic}, and Lemma~\ref{lem:Q-adjoint}.
\end{proof}

\begin{proposition}\label{prop: Q-monoidal-circ}
Let $\O$ and $\Pcal$ be in $\Fun(\Fininj^{op}, \Top)$, which we also view as
functors in $\Fun(\Finiso^{op}, \Top)$ via forgetting structure maps, and let $Z$ be a filtered
space. We have a natural isomorphism
\begin{align*}
\Qplus(\Ocal \circS \Pcal)  & \cong \Qplus \Ocal\circS \Qplus(\Pcal)
%\\\Qplus(\Ocal \circN Z)  & \cong \Qplus \Ocal\circN \Qplus(Z)
\end{align*}
and if in addition $\Pcal$ is unital and $Z$ is pointed we have
\begin{align*}
\Qplus(\Ocal \circL \Pcal)  & \cong \Qplus \Ocal\circL \Qplus(\Pcal)
\\\Qplus(\Ocal \circarN Z)  & \cong \Qplus \Ocal\circarN \Qplus(Z).
\end{align*}
Moreover, this respects the associativity isomorphisms of
Proposition~\ref{prop:associativity}: for example, there are commutative
diagrams
$$ \xymatrix{
\Qplus((\Ocal \circL \Ocal') \circL \Pcal)\ar[d] &
(\Qplus \Ocal\circL \Qplus(\Ocal'))\circL \Qplus(\Pcal)\ar[l]\ar[d]
\\\Qplus(\Ocal \circL (\Ocal' \circL \Pcal)) &
\Qplus \Ocal\circL (\Qplus(\Ocal')\circL \Qplus(\Pcal))\ar[l].
}
$$
The first and second isomorphisms above also 
respect the unitality isomorphisms in the monoidal structures from
Theorem~\ref{thm:MC}: the diagrams
$$ \xymatrix{
\Qplus(\one_\Fininj)\circL \Qplus \Ocal\ar[r]\ar[rd] & \Qplus(\one_\Fininj \circL \Ocal)\ar[d]
\\ & \Qplus \Ocal
}\hspace{30pt}
\xymatrix{
\Qplus(\Ocal\circL \one_\Fininj)\ar[d] & \Qplus \Ocal\circL \Qplus(\one_\Fininj)\ar[ld]\ar[l]
\\\Qplus \Ocal & 
} $$
commute where $\one_\Fininj = (*,*,\emptyset, \dots)$ is the Kelly product unit, and the analogous diagrams for $\circS$ commute.
\end{proposition}
\begin{proof}
For the second isomorphism, we fix $n$ and show that $\Qplus(\Ocal\circL
\Pcal)(n) \cong (\Qplus \Ocal\circL \Qplus \Pcal)(n)$.
Use Lemma~\ref{lem: Q-monoidal-coend}
with $\Scal = \Ocal$ and $\Scal' = \Pcal^{\boxtimes\whatever}(n)$ to get
$$ \Qplus(\Ocal \circL \Pcal)(n) = \Qplus((\Ocal\circL
\Pcal)(n))\cong \Qplus \Ocal\otimes_\Fininj
\Qplus(\Pcal^{\boxtimes\whatever}(n)). $$
Using the fact (see~\cite[Theorem 3.4]{May-Zhang-Zou-operads}) that Day convolution
in $\Fininj$-sequences agrees with Day convolution in $\Finiso$-sequences, we have
$$ \Qplus(\Pcal^{\boxtimes m}(n)) \cong \Qplus \Big(\djunions_{\alpha_1+\dots+\alpha_m =
n}(\Pcal(\alpha_1)\times \dots \times
\Pcal(\alpha_m))\times_{\Sigma_{\alpha_1}\times \dots \times
\Sigma_{\alpha_m}}\Sigma_n\Big). $$
This agrees with $\Qplus(\Pcal)^{\boxtimes m}(n)$ since $\Qplus$ commutes with
colimits (Lemma~\ref{lem:Q-adjoint}) and takes products to smash products (Lemma~\ref{lem: Q-monoidal-basic}). The first isomorphism is similar to the second isomorphism.

For the third isomorphism, use Lemma~\ref{lem: Q-monoidal-coend}
with $\Scal = \Ocal$ and $\Scal' = Z^\whatever$, and use
Lemma~\ref{lem: Q-monoidal-basic} to show that $\Qplus(Z^\whatever) \cong
\Qplus(Z)^{\sm \whatever}$. 

For the compatibility with associativity, one checks that all of the isomorphisms involved in
the proof of Proposition~\ref{prop:associativity} commute with $\Qplus$; this is
because the isomorphisms involved in the horizontal maps are, on the level of
spaces, all quotients of the identity, and since the maps are well-defined, the
diagram commutes. Unitality is similarly simple.
\end{proof}

\begin{corollary}\label{cor:Q-monoidal}
The functors
$\Qplus:\Fun(\Fininj^{op}, \Top)\to \Fun(\Fininj^{op}, \Top_*)$ and
$\Qplus:\Fun(\Finiso^{op}, \Top) \to \Fun(\Finiso^{op}, \Top_*)$
are strong monoidal with respect to the structures in
Theorem~\ref{thm:MC}.
\end{corollary}

Next we consider monoids in the monoidal categories above.
Operads are precisely monoids in the category of symmetric sequences with
respect to the Kelly product $\circS$. It also is well-known (\cite{Fresse17, May-Zhang-Zou-operads}) that based operads
(i.e., operads $\O$ where $\O(0)$ is a pointed space) can also be viewed as monoids in the
category of unital $\Fininj$-sequences (i.e., those with a map from the
$\Fininj$-sequence which is $*$ at level 0 and empty in higher levels) with
respect to the Kelly product $\circL$.
Explicitly, the $\Fininj$-sequence structure map $d_i:\Ocal(n+1)\to \Ocal(n)$ comes from the operad structure map:
$$ \Ocal(n+1) \x \{ \Id \} \x \dots \x \underbracket[1pt]{\ast}_i \x \dots \x \{ \Id \} \to \Ocal(n+1) \x \Ocal(1) \x \dots \x \underbracket[1pt]{\Ocal(0)}_i \x \dots \x
\Ocal(1)\to \Ocal(n). $$
Given a based operad $\Ocal$ in spaces, we have an associated monad on pointed spaces 
that we denote~$\monad{\Ocal}$, or just $\monad{}$ if the operad $\Ocal$ is
clear from context~\cite{May-Geometry}. 
We can also view this as a monad on
filtered spaces, which can be expressed in the language of the (generalized)
Kelly product
(Definition~\ref{def:circ}, with explicit formula in~\eqref{eq:O-times-Z}):
$$ \monad{}Z = \Ocal\circarN Z. $$
The monad structure on $\monad{}$ can also be expressed in terms of the
Kelly product: the unit and multiplication are
%\begin{equation}\label{eq:mu-monad} \mu_Z: \monad{}^2 Z = \Ocal \otimes_\Fininj (\Ocal \otimes_\Fininj
%Z^{\whatever})^{\whatever} \cong (\Ocal \odot \Ocal)\otimes_\Fininj Z^{\whatever} \to \Ocal\otimes_\Fininj Z^{\whatever} = \monad{}Z
%\end{equation}
\begin{align}\label{eq:mu-monad}
\eta_Z & : Z \cong \one_\Fininj \circarN Z \to \O \circarN Z = \monad{}Z
\\\notag\mu_Z & : \monad{}^2 Z  = \Ocal \circarN
(\Ocal \circarN Z) \cong (\Ocal \circL \Ocal)\circarN Z \to
\Ocal\circarN Z = \monad{}Z
\end{align}
where $\one_\Fininj = (\ast,\ast,\emptyset,\emptyset,\dots)$ is the unit in
$\Fininj$-sequences with respect to $\circL$ and
associativity comes from Proposition \ref{prop:associativity}.
The fact that $\monad{}$ satisfies the monad axioms is equivalent to the
fact that $\Ocal$ is a monoid in the category of pointed $\Fininj$ sequences.
Concretely, the monoid multiplication $\O\circL \O\to \O$ in arity $m$ is a map of the
form
$$ \bigsqcup_n \O(n) \x_{\Sigma_n} \bigsqcup_\attop{(\alpha_1,\dots,\alpha_n)\\\sum
\alpha_i=m} \O(\alpha_1)\x \dots \x \O(\alpha_n) \x_{\prod \Sigma_{\alpha_i}} \Sigma_m\Big/\!\sim \ \to \O(m) $$
which, on each summand, is given by the operad structure maps.

The final goal of this
section is to show that there is also a natural monad $\grmonadG$ on
$\Gbold$-sequences and in the case of graded
spaces it is compatible with the associated graded functor $\Qplus$
from filtered spaces to graded spaces.

\begin{lemma}\label{lem:Q0}
If $\O$ is a monoid in unital $\Fininj$-sequences, then $\Qplus\Ocal$ is a monoid in $\Finiso$-sequences and $\Qcal \Ocal \subseteq \Qplus\Ocal$ is a submonoid.
\end{lemma}
\begin{proof}
View $\O$ as a monoid in $\Fun(\Finiso^{op}, \Top)$
(compare \cite[Thm. 0.12 and 0.13]{May-Zhang-Zou-operads}).
Since $\Qplus$ is a strong monoidal functor (Corollary~\ref{cor:Q-monoidal}), we have that $\Qplus \Ocal$ is a
monoid in $\Finiso$-sequences. 

There is a natural transformation $\Qcal\Rightarrow \Qplus$ of functors
$\Fun(\Finiso^{op}, \Top)\to \Fun(\Finiso^{op}, \Top_*)$ that is the identity on
$n^{th}$ spaces for $n > 0$ and inclusion of the basepoint on the zeroth space,
and so we view $\Qcal \Ocal \subseteq \Qplus \Ocal$.
The unit map $\onetriv_{S^0}=(*,S^0,*,\dots) \to \Qplus \Ocal = (\O(0)_+,\O(1)_+,\dots)$ factors through $\Qcal \Ocal$, and it is also clear that the multiplication map
\begin{align*}
&(\Qplus \Ocal \circS \Qplus \Ocal)(m)
\\&= \bigvee_{n\geq
0}\Qplus \Ocal(n)\sm_{\Sigma_n} \bigvee_\attop{(\alpha_1,\dots,\alpha_n)\\\sum
\alpha_i=m, \alpha_i\geq 0} \big(\Qplus \Ocal(\alpha_1)\sm \dots \sm
\Qplus \Ocal(\alpha_n)\big)\sm_{\Sigma_{\alpha_1}\x \dots \x
\Sigma_{\alpha_n}}{\Sigma_m}_+
\\ & \to \Qplus \Ocal(m)
\end{align*}
restricts to $(\Qcal \Ocal\circS \Qcal \Ocal)(m) \to \Qcal \Ocal(m)$.
Thus the monoidal structure for $\Qplus \Ocal$ in $(\Fun(\Finiso^{op}, \Topgr), \circS, \onetriv_{S^0})$
restricts to a monoidal structure for $\Qcal \Ocal$.
\end{proof}

\begin{definition} \label{definition: Cgr}
Given an operad $\O$,
define the endofunctor $\grmonadG$ on $\Gbold$-sequences by
$$ \grmonadG_\Ocal(X) \definedas \Qcal \O \circ_\Gbold X. $$
When the operad is unambiguous, write $\grmonadG \definedas \grmonadG_\Ocal$.
In the case $G_n = e$, write $\grmonad \definedas \grmonadG$.
\end{definition}

Recall (Definition~\ref{def:Q-extended}) that $(\Qcal \O)(n) = \O(n)_+$ for $n>0$ and
$(\Qcal \O)(0)=\ast$.
In particular, if $G_n = e$, we have
\begin{equation}\label{eq:Cgr-explicit} (\grmonad X)(m) =  \bigvee_{n\geq 1}
\Ocal(n)_{+}\wedge_{\Sigma_{n}} (X^{\sm n})(m). \end{equation}

The following invariance property of $\grmonadG_{\Ocal}$ will be needed later.
In what follows we say that a $\Gbold$-sequence $X$ is {\it weakly cofibrant} if for each $m$, $X(m)$ is a pointed $G_m$-CW complex, or a retract of one. By contrast, we say that $X$ is cofibrant if each $X(m)$ is a free $G_m$-CW complex or a retract of one.

\begin{lemma}\label{lem:invariance}
Let $f\colon\Ocal\to \Ocal'$ be map of operads that is a levelwise equivalence. Suppose $\Gbold=(\Sigma_n)$ or $(\U(n))$, and let $X$ be a weakly cofibrant
$\Gbold$-sequence with $X(0)=*$. 
Then $f$ induces an equivalence
\[
\grmonadG_{\Ocal}(X)\xrightarrow{\simeq}\grmonadG_{\Ocal'}(X).
\]
\end{lemma}
\begin{proof}
It is not difficult to check that if $\Gbold=(\Sigma_n)$ or $(\U(n))$, and $X$ is a weakly cofibrant $\Gbold$-sequence, then the $\Finiso$-sequence of $\Gbold$-sequences $n\mapsto X^{\boxtimes n}$ is cofibrant (note that this is false if $\Gbold$ is the trivial sequence, because in this case the action of $\Sigma_n$ on $X^{\boxtimes n}$ is not free). Note also that by definition of $\Qcal$, $\Qcal \Ocal(m)$ is a well-pointed $\Sigma_m$-space for each $m$. It follows that the functor \[
\Ocal\mapsto\grmonadG_{\Ocal}(X)=\Qcal \Ocal(\whatever)\otimes_{\Finiso}X^{\boxtimes\whatever}\]
takes weak equivalences between weakly cofibrant operads to weak equivalences of $\Gbold$-sequences.
\end{proof}
\begin{remark}
  The previous lemma will be applied in the proof of Corollary~\ref{cor:strategy} to the map $E\to \Comm$, where $E$ is an $E_\infty$ operad and $\Comm$ is the commutative operad.  
Observe that $\Ocal$ and $\Ocal'$ are not required to be cofibrant as
$\Finiso$-sequences, and $f$ is not required to be a $\Finiso$-equivalence.
\end{remark}
\begin{proposition}\label{prop:grmonad-is-monad}
$\grmonadG$ is a monad on $\Gbold$-sequences.
\end{proposition}
\begin{proof}
The unit and multiplication are defined analogously to \eqref{eq:mu-monad}.
More precisely, the unit is $\onetriv_{S^0} \circS \whatever$ where
$\onetriv_{S^0} = (*,S^0,*,\dots)$ is the unit with respect to the Kelly product
in $\Finiso$-sequences.
The monad axioms follow from the monoidality of $\Qcal \O$ (Lemma~\ref{lem:Q0}),
as is the case for $\monad{}{}$.
\end{proof}

%%%%%%%%%%%%%%%%%%%%%%%%%%%%%%%%%%%%%%%%%%%%%%%
%%% NEW SECTION
%%%%%%%%%%%%%%%%%%%%%%%%%%%%%%%%%%%%%%%%%%%%%%%

\section{The monad $\grmonad$ and its monadic bar construction}\label{sec:grmonad}
In Section~\ref{sec:Q}, we defined the monad $\grmonad$ on graded spaces
associated to an operad $\Ocal$.
This section is devoted to the compatibility of $\grmonad$
with $\monad{}$, the monad on filtered spaces. The goal is the levelwise
equivalence of bar constructions in Theorem~\ref{theorem: quotient of bar},
though most of the section is devoted to proving the intermediate equivalence
\begin{equation}\label{eq:bar-iso-preview} \Qcal \Barr(\Sigma^\infty, \monad{}{}, Z)\too{\simeq} \Barr(\Sigma^\infty,
\grmonad, \Qcal Z) \end{equation}
(Proposition~\ref{proposition: pass to quotients}),
where the right actions of $\Ccal$ and $\grmonad$ on $\Sigma^\infty$ come from the assembly map and
are defined in Definitions~\ref{def:assembly} and \ref{def:assembly-gr}.
At the end of the section, we further refine the equivalence of bar complexes
into the form that will be most useful to us (Corollary~\ref{cor:strategy}),
since our examples all have associated graded that is the orbits of a free
$\mathbf{G}$-sequence (Definition~\ref{def:orbits}).

First we give a sketch of the equivalence \eqref{eq:bar-iso-preview} as a guide
for the rest of the section. The equivalence on the $k^{th}$ level comes from the composition
$$ \Qcal \Sigma^\infty \Ccal^k Z \to \Sigma^\infty \Qcal \Ccal^k Z \to
\Sigma^\infty \grmonad \Qcal \Ccal^{k-1} Z \to \dots \to \Sigma^\infty
(\grmonad)^k \Qcal Z $$
where the first map is constructed in Lemma \ref{lemma:C-Cgr-module} and shown to be an equivalence in
Lemma~\ref{lemma:Rm-quotient-equivalence},
and the subsequent maps come from iterating $\phi^{-1}$ which is defined in
Definition~\ref{def:phi}. We prove \eqref{eq:bar-iso-preview} as a
special case of a quite general statement discussed in the appendix
(Proposition~\ref{prop:category-theory}), which discusses maps between different monadic
bar constructions where the monads (in our case, $\monad{}$ and $\grmonad$) are
connected by a ``monad morphism'' (in our case, $\Qcal$).
The point of that formulation is to
say that certain building blocks (e.g. the diagrams in \eqref{eq:monad-morphism})
assemble to give a map of bar complexes, and so in this section it suffices to
prove the building blocks (Proposition~\ref{prop:pentagon},
Lemma~\ref{lem:Cgr-action}, and Lemma~\ref{lemma:C-Cgr-module}, in addition to
the small checks in the proof of Proposition~\ref{proposition: pass to quotients}).

For convenience, we assume henceforth that $\O(0)=*$,
though the difference between this and the assumption that $\O(0)$ is pointed
amounts to indexing the wedge sums in \eqref{eq:Cgr-explicit} by $n\geq 1$
instead of $n\geq 0$.

\begin{definition}\label{def:phi}
Define a natural transformation $\phi:\monad{}^{gr}\Qcal \Rightarrow
\Qcal \monad{}$ as follows: given a filtered space $Z$, $\phi_Z$
is the restriction of the natural comparison map
$$ \Qplus \O \circN \Qplus Z \to \Qplus \O \circarN \Qplus Z \cong
\Qplus(\O\circarN Z) $$
(where the isomorphism comes from Proposition \ref{prop: Q-monoidal-circ}) to a
map
$$\Qcal \O \circN \Qcal Z \to \Qcal(\O\circarN Z) $$
via the inclusion $\Qcal Z \subseteq \Qplus Z$.
\end{definition}

Concretely, on grading $m$, $\phi_Z$ is a map
\begin{align*}
\bigvee_{n\geq 1} \O(n)_+ & \sm_{\Sigma_n}
\bigvee_\attop{(\alpha_1,\dots,\alpha_n), \alpha_i> 0\\\sum \alpha_i=m} (\Qcal Z)_{\alpha_1}\sm
\dots \sm (\Qcal Z)_{\alpha_n}
\\ & \too{\phi} \Qcal_m\Big( \bigcup_{n\geq 0}\O(n)\x
\bigcup_\attop{(\alpha_1,\dots,\alpha_n)\\\sum \alpha_i\leq m} Z_{\alpha_1}\x
\dots \x Z_{\alpha_n}\Big/ \sim \Big)
\end{align*}
where $\sim$ denotes the relations involved in the definition of the coend (see
\eqref{eq:O-times-Z}).
The inclusion $\Qcal \O \circN \Qcal Z \subseteq \Qcal \O \circN
\Qplus Z$ sends the wedge sum $\bigvee (\Qcal Z)(\alpha_1) \sm \dots \sm
(\Qcal Z)(\alpha_n)$ to a similar wedge sum indexed over
$(\alpha_1,\dots,\alpha_n)$ with $\alpha_i\geq 0$, where $(\Qcal Z)(0) = *$
is replaced by $(\Qplus Z)(0) = Z(0)_+$.
A non-basepoint element on the left hand side of $\phi$ has the form $(t, z_1,\dots,z_n)$ for $t\in
\O(n)$ and each $z_i$ a non-basepoint element in $(\Qcal Z)(\alpha_i)$, i.e. an
element of $Z(\alpha_i)\backslash Z(\alpha_i-1)$. This element
is sent to an element of the same name on the right hand side.
While this description does not make it easy to see that the map is continuous,
it provides a direct proof of 
Proposition~\ref{prop:pentagon}, which is one of the
main ingredients in the comparison of bar complexes in
Proposition~\ref{proposition: pass to quotients}.

\begin{lemma}\label{lem:phi-iso}
If $Z(0) = *$, the map $\phi_Z: \grmonad{}\Qcal \Rightarrow \Qcal \monad{}$ from Definition~\ref{def:phi} is a homeomorphism.
\end{lemma}
\begin{proof}
First observe that for any $X\in \Fun(\Finiso, \Top_*)$, we have
$$ (\Fininj \otimes_{\Finiso} X)(m) \cong \bigvee_{U\subset\{1, \ldots, m\}} X(|U|) .$$

From here, an easy calculation shows that there is a homeomorphism
\begin{equation}\label{eq:RplusI} \Fininj \otimes_{\Finiso} (\Qcal Z)^{\sm
\whatever} \cong (\Qcal Z \vee S^0)^{\sm \whatever}.\end{equation}
Indeed, both sides are homeomorphic in arity $n$ to the expression
\[
\bigvee_\attop{(\alpha_1,\dots,\alpha_n), \alpha_i\ge 0} (\Qplus Z)_{\alpha_1}\sm
\dots \sm (\Qplus Z)_{\alpha_n}
\]
Since $Z(0)= *$, we have $\Qcal Z \vee S^0 = \Qplus Z$.
Then $\phi$ is the restriction to $\Qcal \Ocal \circN \Qcal Z$ of
the following chain of homeomorphisms.
\begin{align*}
\Qplus \Ocal \circN\Qcal Z = \Qplus \Ocal \otimes_{\Finiso} (\Qcal
Z)^{\sm \whatever} & \cong \Qplus \Ocal \otimes_{\Fininj} (\Fininj
\otimes_\Finiso (\Qcal Z)^{\sm \whatever})
\\ & \cong \Qplus \Ocal\otimes_{\Fininj} ((\Qplus Z)^{\sm \whatever})
\\ & \cong \Qplus (\Ocal \otimes_\Fininj Z^{\whatever}) =
\Qplus(\Ocal\circarN Z)
\end{align*}
The first homeomorphism follows from ``coend calculus'' (e.g. the techniques in
\cite{Loregian-book}), the second line is \eqref{eq:RplusI}, and the third
line follows from monoidality of $\Qplus$
(Lemmas~\ref{lem: Q-monoidal-basic} and \ref{lem: Q-monoidal-coend}).
\end{proof}

\begin{remark}
The assumption that $Z(0)=*$ propagates through the bar construction: if $Z(0)=*$
and $\Ocal(0)=*$ (which we assume in this section), then $(\monad{} Z)(0) = *$.
As all of our examples satisfy $Z(0)=*$,
this assumption is harmless in the sense that one could replace $\Topfilt$
in this section by the subcategory consisting of filtered spaces that are
trivial in filtration zero.
\end{remark}

\begin{proposition} \label{prop:pentagon}
For any filtered space $Z$ there is a commutative diagram
$$ \xymatrix{
 & \monad{}^{gr}\Qcal\monad{} Z\ar[r]^-{\phi_{\monad{} Z}} & \Qcal\monad{}\monad{} Z\ar[dd]^{\Qcal\mu}
\\\monad{}^{gr}\monad{}^{gr}\Qcal Z\ar[ru]^-{\monad{}^{gr}\phi}\ar[rd]_-{\mu_{gr}}
\\ & \monad{}^{gr} \Qcal Z\ar[r]^-{\phi_Z} & \Qcal\monad{} Z.
}$$
\end{proposition}
In the notation of $\Finiso$-sequences, this is
$$ \xymatrix{
 & \Qcal\O \circN \Qcal(\O\circarN Z)\ar[r] &
 \atop{\Qcal(\O\circarN (\O\circarN Z))\\\cong \Qcal((\Ocal\circL
 \Ocal)\circarN Z)} \ar[dd]
\\\atop{\Qcal\O\circN (\Qcal\O\circN \Qcal Z)\\\cong(\Qcal\O\circS \Qcal\O)\circN \Qcal Z}\ar[ru]\ar[rd]
\\ & \Qcal\O\circN \Qcal Z\ar[r]^-\phi & \Qcal(\O\circarN Z).
}$$
\begin{proof}
For ease of notation write $\Qcal Z^{(i_1,\dots,i_n)}\definedas (\Qcal Z)(i_1)\sm \dots \sm (\Qcal Z)(i_n)$.
The multiplication $(\Qcal \O \circS\Qcal \O) \circN
\Qcal Z\to \Qcal\O \circN\Qcal Z$ can be written explicitly as
\begin{align*}
\bigvee_{n\geq 1}\O(n)_+\,\sm
&\!\!\bigvee_\attop{(\alpha_1,\dots,\alpha_n)\\\alpha_i> 0}
\Big(\O(\alpha_1)_+ \sm
\!\!\!\bigvee_{(\beta^1_1,\dots,\beta^1_{\alpha_1})}\!\!\!\Qcal Z^{(\beta^1_1,\dots,
\beta^1_{\alpha_1})}\sm \dots \sm \O(\alpha_n)_+\sm
\!\!\!\bigvee_{(\beta^n_1,\dots,\beta^n_{\alpha_n})}\!\!\!\Qcal Z^{(\beta^n_{1},\dots,
\beta^n_{\alpha_n})}\Big)
\\ &\cong \bigvee_\attop{(\alpha_1,\dots,\alpha_n)\\\alpha_i>0} \!\!\! \O(n)_+ \sm
\O(\alpha_1)_+\sm \dots \sm \O(\alpha_n)_+ \sm
\bigvee_{(\beta_1^1,\dots,\beta_{\alpha_n}^n)} \Qcal Z^{(\beta_1^1, \dots,
\beta^n_{\alpha_n})}
\\&\to\ \bigvee_{k} \O(k)_+ \sm
\bigvee_\attop{(\beta_1,\dots,\beta_k)\\\beta_i> 0}\Qcal Z^{(\beta_1,\dots,\beta_k)}
\end{align*}
where the last map comes from the operad structure map $\O(n)\x \O(\alpha_1)\x\dots \x
\O(\alpha_n)\to \O(\sum \alpha_i)$. We have established above that $\phi$ does
not change the coordinate representation of non-basepoint elements. On the other hand, the
top right way around the diagram first does $\phi$ twice (which does not change
coordinates) and then the vertical multiplication map comes from the
multiplication $\O\circL \O\to \O$ which also comes from the operad
structure map.
\end{proof}

Next we discuss the right actions of $\monad{}$ and $\grmonad$ on $\Sigma^\infty$ which are used to construct the bar
constructions in~\eqref{eq:bar-iso-preview}; this corresponds to the structures
in Definition~\ref{def:right-module} in the general version.
For an ordinary space $Z$, the assembly map $\monad{}{}(S^i\sm \monad{}{}Z) \to
\monad{}{}(S^i\sm Z)$ is defined as follows. By the free-forgetful adjunction,
it suffices to define a map $S^i\sm \monad{}{}Z\to \monad{}{}(S^i\sm Z)$, and
this is defined by applying the tensor-Hom adjunction to the composition
$$ S^i \to \map_*(Z, S^i\sm Z)\too{\Ccal(\whatever)} \map_*(\monad{}(Z), \monad{}(S^i\sm Z)). $$
Concretely, $S^i\sm \monad{}{}Z \to \monad{}{}(S^i\sm Z)$ is the map
\begin{equation}\label{eq:assembly} S^i\wedge \big(\djunions_n \Ocal(n)\times
Z^n \big)\big/\sim\ \to
\djunions_n \Ocal(n)\times (S^i\wedge Z)^n\big/\sim\end{equation}
defined by taking the diagonal on $S^i$.

Since $\Sigma^\infty$ is applied levelwise to a filtered object, one must be
careful when defining the filtered version of the assembly map. If $Z$ is a
filtered space, the construction above results in a map $S^i\sm (\Ccal Z)(m) \to
(\Ccal(S^i\sm Z))(m)$, whereas below we will define the spaces in
$(\Sigma^\infty Z)(m)$ to be $\Ccal(S^i\sm Z(m))$.
\begin{definition}\label{def:assembly}
Define the suspension spectrum functor from pointed filtered spaces to
filtered spectra levelwise as
$$ (\Sigma^\infty Z)(m) \definedas \Sigma^\infty Z(m) =\{\Ccal(S^i \sm Z(m)) \}_{i\geq 0}. $$
Define $\Sigma^\infty$ on graded spaces similarly.
The right action of the monad $\Ccal$ on $\Sigma^\infty$
(Definition~\ref{def:right-module}) is
a natural transformation $\Sigma^\infty \Ccal \Rightarrow \Sigma^\infty$ defined
on suspension degree $i$ and filtration $m$ by the following sequence
$$ \Ccal(S^i\sm (\Ccal Z)(m)) \to \Ccal(\Ccal(S^i\sm Z)(m))\to \Ccal(\Ccal(S^i\sm Z(m))) \to \Ccal(S^i\sm Z(m)) $$
where the first map is the filtered assembly map, the second map is induced by the natural transformation $\Ccal(S^i\wedge Z)(m)\to \Ccal(S^i\wedge Z(m))$, and the third map uses the monad structure on $\Ccal$.
\end{definition}
Instead of adapting the definition of the assembly map to define the graded
version of this construction, we give a concrete formula and show
in Lemma~\ref{lemma:C-Cgr-module} that it is compatible with the definition
above.
\begin{definition}\label{def:assembly-gr}
Define a natural transformation $\rho^{\gr} : \Sigma^\infty \grmonad
\Rightarrow \Sigma^\infty$ as follows. Given a graded space $X$ and a space $K$, first define
\begin{align*}
K \sm (\grmonad X)(m) & = K\sm \bigvee_{n\geq 1} \O(n)_+\sm_{\Sigma_n}
\bigvee_\attop{(\alpha_1,\dots,\alpha_n)\\\sum \alpha_i=m,\,\alpha_i\geq 0}X(\alpha_1)\sm \dots \sm
X(\alpha_n)
\\ & \too{\text{proj}} K\sm \O(1)_+ \sm X(m)
\\ & \longrightarrow \Ccal(K\sm X(m))
\end{align*}
where the second map is obtained from the unit $K\sm X(m)\to
\Ccal(K\sm X(m))$ along with the action of $\O$ on the free $\O$-algebra
$\Ccal(K\sm X)$. Now extend this to a map 
\begin{equation}\label{eq:rho-gr-K} \Ccal(K\sm (\grmonad X)(m))\to \Ccal(K\sm X(m))\end{equation}
using the free $\Ccal$-algebra adjunction; applying naturality
in $K$ to the family $\{ S^i \}$ with its suspension maps,
this defines $(\rho^{\gr}_X)(m): \{ \Ccal(S^i\sm (\grmonad X)(m)) \}_i \to \{
\Ccal(S^i\sm X(m)) \}_i$.
\end{definition}

\begin{lemma}\label{lem:Cgr-action}
The natural transformation $\rho^{\gr}$ in Definition~\ref{def:assembly-gr}
makes $\Sigma^\infty$ into a right $\grmonad$-module in the sense of
Definition~\ref{def:right-module}.
\end{lemma}
\begin{proof}
The required diagrams can be checked directly using the definition.
\end{proof}

The next two lemmas concern the compatibility of the leftmost parts of the bar
constructions in Proposition~\ref{proposition: pass to quotients}; this
corresponds to \eqref{eq:nu-diagram} in the general version.
Lemma~\ref{lemma:C-Cgr-module} defines the maps that assemble into a natural transformation $\Qcal \Sigma^\infty \Rightarrow \Sigma^\infty \Qcal$, which defines the map of bar
constructions on simplicial level zero.

\begin{lemma} \label{lemma:C-Cgr-module}
For each space $K$ and $Z\in \Topfilt$ satisfying $Z(0)=*$, there are maps
$$\nu^K_Z: {\Ccal(K\sm Z(m))\over \Ccal(K\sm Z(m-1))} \to \Ccal(K\sm Z(m)/Z(m-1)) $$
for $m\geq 1$
that come from the quotient $\Ccal(K\sm Z(m)) \to \Ccal(K\sm Z(m)/Z(m-1))$;
these assemble into natural transformations $\nu^K$ between functors $\Topfilt\to \Topgr$,
and $\nu^K$ is natural in $K$. Moreover, there is a commutative diagram
$$ \xymatrix{
\displaystyle {\monad{}(K\wedge (\monad{}Z)(m))\over \monad{}(K\wedge (\monad{}Z)(m-1))}
\ar[d]_-{Q\rho}\ar[r]^-{\nu^K}
 & \monad{}(K\wedge (\Qcal\Ccal Z)(m))\ar[d]
 & \monad{}(K\wedge (\grmonad\Qcal Z)(m))
 \ar[l]_-{\phi}^-{\cong}\ar[ld]^{\rho^{\gr}}
\\ \displaystyle {\monad{}(K\wedge Z(m))\over \monad{}(K\wedge Z(m-1))}
\ar[r]^-{\nu^K}
 & \monad{}(K\wedge(\Qcal Z)(m))
}$$
where the vertical maps are quotients of the filtered assembly map
(Definition~\ref{def:assembly}) and the diagonal map is~\eqref{eq:rho-gr-K}.
\end{lemma}
\begin{proof}
As the maps $\nu^K$ come from quotients of the identity, commutativity of the square is
guaranteed as long as the maps are well-defined. To show that $\nu^K$ is well-defined,
it suffices to show the quotient map $\Ccal(K\sm Z(m))\to \Ccal(K\sm Z(m)/Z(m-1))$
sends $\Ccal(K\sm Z(m-1))$ to the basepoint; this follows from the fact that
$K\sm Z(m-1)$ goes to the basepoint in $\Ccal(K\sm Z(m)/Z(m-1))$.
To show the right vertical map is well-defined, observe that
the assembly map $\Ccal(K\sm (\Ccal Z)(m)) \to \Ccal(K\sm Z(m))$
sends $K\sm (\Ccal Z)(m-1)$ to
$\Ccal(K\sm Z(m-1))\subseteq \Ccal(K\sm Z(m))$.

For the statement about the diagonal map, one must check that, for $n > 1$, the summands
$$ K\sm \O(n)_+\sm_{\Sigma_n} \bigvee_\attop{(\alpha_1,\dots,\alpha_n)\\\sum
\alpha_i=m,\,\alpha_i\geq 1}(\Qcal Z)(\alpha_1)\sm \dots \sm (\Qcal Z)(\alpha_n) $$
get sent to the basepoint in $\Ccal(K\sm (\Qcal Z)(m))$. If $n > 1$ then 
$\alpha_i < m$ for all $i$, and following~\eqref{eq:assembly} we see that the
assembly map takes $(\Qcal Z)(\alpha_1) \sm \dots \sm
(\Qcal Z)(\alpha_n)$ to the basepoint in $(K \sm (\Qcal Z)(m))^n$.
For the $n=1$ summand $K\sm \O(1)_+ \sm (\Qcal Z)(m)$, the assembly map acts as the
unit map on $K\sm (\Qcal Z)(m)\to \Ccal(K\sm (\Qcal Z)(m))$, and $\O(1)$ acts on the
$\Ccal$-algebra.
\end{proof}

Next we turn this into a statement about spectra.

\begin{lemma} \label{lemma:Rm-quotient-equivalence}
For each filtered space $Z$, the maps $\nu^{S^i}$ from
Lemma~\ref{lemma:C-Cgr-module} assemble to form a levelwise equivalence of graded spectra
$$ \nu_Z: \Qcal \Sigma^\infty Z \to \Sigma^\infty \Qcal Z $$
where $\Sigma^\infty(-)= \{\Ccal(S^i\sm -)\}_i$ is our chosen model for the
suspension spectrum.
\end{lemma}
Lemma~\ref{lemma:C-Cgr-module} only defines $\nu_K$ in grading $m\geq 1$, but
the $m=0$ case is trivial because all spaces involved are a point.

\begin{proof}
Since $Z(m-1)\to Z(m)$ is a cofibration and $\monad{}$ takes
cofiber sequences of connected CW complexes to fiber sequences \cite[Theorem 1.7]{woolfson}, 
for each $i> 0$ we have a fiber sequence which we write as a pullback square.
$$
\xymatrix{
\monad{}\left(S^i\wedge Z(m-1)\right)
     \ar[r]^-{f_1}
	 \ar[d]
&
\monad{}\left(S^i\wedge Z(m)\right)
     \ar[d]^-{f_2}
\\
\ast
     \ar[r]^-{f_3}
&
\monad{}\left(S^i\wedge Z(m)/Z(m-1)\right)
} $$
Since $\monad{}$ preserves cofibrations~\cite[Definition~A.7]{May-Geometry}, $f_1$ is a cofibration and the homotopy
pushout agrees with the strict pushout, and the canonical map out of the pushout
$$ \frac {\monad{}\left(S^i\wedge Z(m)\right)} {\monad{}\left(S^i\wedge
Z(m-1)\right)} \to \monad{}\left(S^i\wedge Z(m)/Z(m-1)\right) $$
is the map $\nu^{S^i}$ from Lemma~\ref{lemma:C-Cgr-module}.
The maps $f_2$ and $f_3$ are both $(i-1)$-connected since $\Ccal$ is a $\Gamma$-space and $\Gamma$-spaces preserve
connectedness (\cite[Proposition 5.20]{Lydakis-Gamma}), so
by the dual Blakers--Massey theorem (see e.g. \cite[Theorem 2.4]{Goodwillie-Calculus-II}),
$\nu^{S^i}$ is $(2i-1)$-connected. That is, the induced map on homotopy groups is an
isomorphism in stems $< i-1$, and so the induced map on spectra is an
equivalence.
\end{proof}

\begin{proposition}\label{proposition: pass to quotients}
Let $Z$ be a $\monad{}{}$-algebra with $Z(0) = *$.
Then $\Qcal Z$ is a $\grmonad{}$-algebra, and $\nu:\Qcal \Sigma^\infty
\Rightarrow \Sigma^\infty \Qcal$ followed by
iterating $\phi^{-1}: \Qcal\monad{}{} \Rightarrow \grmonad \Qcal$ induces a levelwise equivalence of simplicial spectra
$$ \Barr(\Qcal \Sigma^\infty, \monad{}{},  Z)\to \Barr(\Sigma^\infty, \grmonad, \Qcal Z). $$
Here the monad $\Ccal^{gr}$ acts on the functor $\Sigma^\infty(-) = \Ccal(S^i\sm -)$ on the right by projection to the $\Ocal(1)$ factor of $\Ccal^{gr}$.
\end{proposition}

\begin{proof}
We will apply Proposition~\ref{prop:category-theory} with $T = \monad{}$, $\Tbar = \grmonad$, $Q = \Qcal$, $\nu = \nu$, $\lambda = \rho$, and $\bar{\lambda} = \rho^{\gr}$.
Most of the compatibility assumptions have already been shown:
$\phi$ is an isomorphism by Lemma~\ref{lem:phi-iso},
the second diagram in \eqref{eq:monad-morphism} is Proposition~\ref{prop:pentagon},
and \eqref{eq:nu-diagram} comes from the diagram in Lemma~\ref{lemma:C-Cgr-module}.
The fact that $\Sigma^\infty$ is a right $\monad{}$-module (Definition~\ref{def:right-module})
is implicit in the definition of the bar construction $\Barr(\Sigma^\infty,
\monad{}, \whatever)$, which is well-known, and the structure of $\Sigma^\infty$ as a right module
over $\grmonad{}$ is Lemma~\ref{lem:Cgr-action}.

It remains to show the first diagram in~\eqref{eq:monad-morphism}. Consider
$$ \xymatrix{
\Qcal Z\ar[r]^-\cong\ar[rd]_-\cong & \onetriv_{S^0}\circN \Qcal Z\ar[r]\ar[d] & \Qcal \Ocal\circN \Qcal Z\ar[d]^-\phi
\\ & \Qcal(\one_\Fininj\circarN Z)\ar[r] & \Qcal(\Ocal\circarN Z)
}$$
where $\one_\Fininj = (*, *, \emptyset, \dots)$ is the unit for
$\circL$ and $\onetriv_{S^0} = (*,S^0,*,\dots)$ is the unit for $\circS$.
The vertical map comes from applying Lemma~\ref{lem:phi-iso} with $\one_\Fininj$
instead of $\Ocal$, using the fact that $\onetriv_{S^0} = \Qcal \one_\Fininj$,
and thus the square comes from naturality of the $\phi$ construction.
The top composition is the unit of $\grmonad{}$, the bottom composition is
$\Qcal$ composed with the unit of $\monad{}$, and commutativity of the triangle
is straightforward.

Now that the hypotheses have been checked Proposition~\ref{prop:category-theory}
produces a map $\Barr(\Qcal \Sigma^\infty, \monad{}{},  Z)\to
\Barr(\Sigma^\infty, \grmonad, \Qcal Z)$; the map is induced by $\phi^{-1}$ and $\nu$
which is an equivalence by Lemma~\ref{lemma:Rm-quotient-equivalence}.
\end{proof}

The last step remaining after Proposition~\ref{proposition: pass to quotients}
is to show that we can pull $\Sigma^\infty$ out of the bar construction.
The description of the $\grmonad$-right action on $\Sigma^\infty$ in
Definition~\ref{def:assembly-gr} is tantalizingly close to being $\Sigma^\infty$
applied on both sides to the natural transformation $\grmonad\Rightarrow \Id$ that
projects $\grmonad X$ to $\Ocal(1)_+ \sm X$ and collapses $\O(1)$ to a point.
In fact, if $\O(1) = *$, then this would already be true. In the following theorem
we make this precise.

\begin{theorem} \label{theorem: quotient of bar}
Let $\O$ be a unital $E_\infty$-operad and let $Z$ be a filtered $\O$-algebra with
$Z(0)=*$.
Then there is a zigzag of levelwise equivalences of spectra
\[\Qcal{
\Barr\left(\Sigma^{\infty},\monad{}, Z\right)
}
\too{\simeq}
\Barr(\Sigma^\infty, \grmonad, \Qcal Z)
\simeq
\Sigma^{\infty}\Barr\left( \Id,\grmonad, \Qcal Z\right)
\]
where the right action of $\grmonad$ on the identity comes by
projecting to the $\Ocal(1)$ summand of $\grmonad$.
\end{theorem}
\begin{proof}
The first equivalence is Proposition~\ref{proposition: pass to quotients}. For
the second equivalence, first define the $\Finiso$-sequence $\Pcal$ by
$$ \Pcal(n) = \begin{cases} S^0 & n=1\\\Qcal \Ocal & n\neq 1. \end{cases} $$
There is an inclusion of $\Finiso$-sequences
$\iota:\Pcal \to \Qcal \Ocal$ which takes the non-basepoint of $\Pcal(1)$ to the
distinguished identity element of $\Ocal(1)$. We claim that this makes $\Pcal$
into a sub-monoid: since $\Pcal(0)=\Qcal\Ocal(0)=*$, the only nontrivial structure map
$$ \Pcal(n)\sm \Pcal(m_1)\sm \dots \sm \Pcal(m_n)\to \Pcal(m) $$
with target $m = 1$ is $\Pcal(1)\sm \Pcal(1)\to \Pcal(1)$, which is the obvious
multiplication on $S^0$.

Recall $\grmonad = \Qcal\Ocal \circN \whatever$.
Mimicking the $\grmonad$-action on $\Sigma^\infty$
(Definition~\ref{def:assembly-gr}), we have a natural transformation
$\Sigma^\infty(\Pcal\circN \whatever) \Rightarrow \Sigma^\infty$ which comes from applying
the free-forgetful adjunction for $\Ccal$ to
\begin{align*}
K\sm (\Pcal\circN X)(m)  & = K \sm \bigvee_{n\geq 1}\Pcal(n)
\sm_{\Sigma_n} \bigvee_\attop{(\alpha_1,\dots,\alpha_n)\\\sum \alpha_i=m}
X(\alpha_1)\sm \dots \sm X(\alpha_n)
\\ & \too{\text{proj}} K\sm \Pcal(1)\sm X(m) = K\sm X(m) \to \Ccal(K\sm X)(m)
\end{align*}
where the last map is the unit. This is the same as $\Ccal(K\sm \whatever)$
applied to the natural transformation $\Pcal\circN \whatever \Rightarrow
\Id$ given by projection to the $\Pcal(1)$ summand. Thus we have
$$ \Barr(\Sigma^\infty, \Pcal\circN \whatever, \Qcal Z)
= \Sigma^\infty\Barr(\Id, \Pcal\circN \whatever, \Qcal Z). $$
Since the inclusion $\iota: \Pcal \to \Qcal\Ocal$ is a levelwise homotopy
equivalence, this gives equivalences of bar complexes
\begin{align*}
\Barr(\Sigma^\infty, \grmonad, \Qcal Z)\btoo{\simeq}  & \Barr(\Sigma^\infty,
\Pcal\circN \whatever, \Qcal Z)
\\ & = \Sigma^\infty\Barr(\Id,
\Pcal\circN\whatever, \Qcal Z) \too{\simeq} \Sigma^\infty\Barr(\Id,
\grmonad, \Qcal Z).
\end{align*}
\end{proof}

By Theorem \ref{theorem: quotient of bar}, our goal is to understand
$\Barr\left( \Id,\grmonad, \Qcal Z\right)$ for the three
examples of $Z$ in Examples \ref{examples}. In all of these examples, $\Qcal Z$
can be expressed as the $\Gbold$-orbits of some free $\Gbold$-sequence (in the sense of
Definition~\ref{def:orbits}).
In the remainder of this section, we focus on this case and further reduce
to a computation involving the commutative operad (Corollary~\ref{cor:strategy}).

\begin{definition}\label{def:orbits}
For a $\Gbold$-sequence $Y$, let $Y/G$ denote the $\Gbold$-sequence
$(Y/G)(m) = Y(m)/G_m$. If $Y(m)$ is $G_m$-free for all $m$, say that $Y$ is \emph{$\Gbold$-free}.
\end{definition}
Here freeness is taken in the pointed sense: for example, we say that the pointed set
$G_+$ has free $G$-action.

\begin{lemma}\label{lemma:orbits}
Let $\O$ be an operad and let
$\orbG = (-)/G: \Fun(\Gbold^{op}, \Top_*)\to \Topgr$ be
given by taking orbits levelwise.
\begin{enumerate} 
\item There is a natural transformation $\orbG
\grmonadG \Rightarrow \grmonad \orbG$ of functors from
$\Gbold$-sequences to graded spaces which is a levelwise homeomorphism.
\item If $Y$ is a $\grmonadG$-algebra then $Y/G$ is a $\grmonad$-algebra and
there is an induced map on bar complexes
$$ \Barr(\Id, \grmonadG, Y)/G \to \Barr(\Id, \grmonad, Y/G) $$
which is a levelwise homeomorphism.
\item If $Y$ is $\Gbold$-free and $\O$ is $\Finiso$-free then there is a
levelwise equivalence $\Barr(\Id, \grmonadG,
Y)_{\hobased G}\xrightarrow{\simeq}\Barr(\Id, \grmonadG, Y)/G $ where $(-)_{\hobased G}$ denotes based homotopy orbits.
\end{enumerate}
\end{lemma}
\begin{proof}
Using the explicit formula in \eqref{eq:kelly-explicit},
the natural transformation comes from $\O(n)_+\sm_{\Sigma_n}\whatever$ applied
to the $\Sigma_n$-equivariant isomorphism
$$ \Big(\bigvee_\attop{(\alpha_1,\dots,\alpha_n)\\\sum \alpha_i=m}(Y(\alpha_1)\sm \dots \sm
Y(\alpha_n))\sm_{G_\alpha} (G_{m})_+\Big)_{/G_{m}} \too{\cong}
\!\!\!\bigvee_\attop{(\alpha_1,\dots,\alpha_n)\\\sum \alpha_i=m}\hspace{-10pt} (Y(\alpha_1)\sm \dots \sm
Y(\alpha_n))\sm_{G_\alpha} S^0. $$
Part (2) follows the same formalism, given in Appendix~\ref{sec:appendix}, as
was used in Proposition~\ref{proposition: pass to quotients}. All of the
relevant diagrams commute because the natural transformation above is induced by
quotients of the identity. Since the maps are well-defined, the diagrams showing
compatibility with face maps, degeneracies, and the right action on the identity
functor commute.

For (3), it suffices to show that $\Barr(\Id, \grmonadG, Y)$ is
levelwise $\Gbold$-free. We have a homeomorphism
$$ \grmonadG_\O(Y)(m) \cong \bigvee_{n\geq 1} \O(n)_+ \sm_{\Sigma_n}
\Big(\!\!\!\bigvee_\attop{(\alpha_1,\dots,\alpha_n)\\\sum \alpha_i=m}
\hspace{-10pt}(Y(\alpha_1)\sm \dots \sm Y(\alpha_n))
\sm_{G_\alpha}{G_{m}}_+\Big). $$
Since $O(n)$ is $\Sigma_n$-free and $Y(\alpha_i)$ is $G_{\alpha_i}$-free for each $\alpha_i$, standard argument shows that the expression above is $G_m$-free.

%Since $Y$ is free, this is homeomorphic to
%\begin{align*}
%\bigvee_{n\geq 1} (\O(n)/\Sigma_n) \sm
%\Big(\!\!\!\bigvee_\attop{(\alpha_1,\dots,\alpha_n)\\\sum \alpha_i=m}
%\hspace{-10pt}\big(Y(\alpha_1)/G_{\alpha_1}\sm \dots \sm Y(\alpha_n)/G_{\alpha_n}\big)
%\sm {G_{m}}_+\Big)
%\end{align*}
%via a shear isomorphism in $\Sigma_n$, which preserves the right $G_m$-action.
%This last expression is clearly $G_m$-free.
\end{proof}

We put together the results in this section to obtain the following statement, which is the common part of the proofs of
Theorems~\ref{theorem:discrete}, \ref{theorem:unitary}, and \ref{theorem: unitary-S1}. Recall that a $\Gbold$-sequence $X$ is {\it weakly cofibrant} if for each $m$ $X(m)$ is a pointed $G_m$-CW complex, or a retract of one.
\begin{corollary}\label{cor:strategy}
Let $E$ be an $E_\infty$-operad and $Z$ a filtered $E$-algebra with $Z(0)=*$. Suppose that
there is a $\Gbold$-free $\grmonadG_{E}$-algebra $Y$ and a $\grmonadG_{\Comm}$-algebra $Y'$
with $Y'(0)=*$. Assume also that $Y$, $Y'$ are weakly cofibrant as $\Gbold$-sequences. 
We consider $Y'$ as a $\grmonadG_{E}$-algebra via the map of operads $E\to \Comm$. Suppose that there is an equivalence of $\grmonadG_{E}$-algebras, $Y\xrightarrow{\simeq} Y'$ and a zig-zag of equivalences $\Qcal Z \simeq Y/G$ of $\grmonad_{E}$-algebras. Then there is a levelwise homotopy equivalence
$$ \Qcal \Barr(\Sigma^\infty, \monad{E}, Z) \simeq \Sigma^\infty \Barr(\Id, \grmonadG_\Comm, Y')_{\hobased G} $$
where $\grmonadG_\Comm(Y') = \underline{S}^0\circ_{\Gbold} Y'$ for $\underline{S}^0 = (*,S^0,S^0,\dots)$.
\end{corollary}
\begin{proof}
The steps are as follows, explained below.
\begin{align*}
 \Qcal \Barr(\Sigma^\infty, \monad{E}, Z) 
 & \simeq \Sigma^\infty \Barr(\Id, \grmonad_E, Y/G)
\\ & \simeq \Sigma^\infty \Barr(\Id, \grmonadG_E, Y)/G
\\ & \simeq \Sigma^\infty \Barr(\Id, \grmonadG_E, Y)_{\hobased G}
\\ & \simeq \Sigma^\infty \Barr(\Id, \grmonadG_E, Y')_{\hobased G}
\\ & \simeq \Sigma^\infty \Barr(\Id, \grmonadG_{\Comm}, Y')_{\hobased G}.
\end{align*}
The first equivalence follows from Theorem~\ref{theorem: quotient of bar}.
The second and third equivalences come from Lemma
\ref{lemma:orbits}(2) and (3), respectively. For the fourth equivalence we use the easily verified assertion (similar proof to Lemma~\ref{lem:invariance}) that the functor $X\mapsto \Barr(\Id, \grmonadG_E, X)$ preserves weak equivalences between weakly cofibrant $\grmonadG_E$-algebras. We also use here that the homotopy orbits functor is
homotopy-invariant.
For the last line, we use that the $\Sigma_n$-equivariant map $E(n)\to \Comm(n)=*$ induces a
homotopy equivalence $\grmonadG_E(Y')\to \grmonadG_{\Comm}(Y')$ by Lemma~\ref{lem:invariance}. %We also use that the homotopy orbits functor is homotopy-invariant.
\end{proof}

\section{Discrete case}\label{sec:discrete}
\newcommand{\QC}{{\grmonad{}}}
\newcommand{\QCO}{{\grmonad_\Ocal}}
\newcommand{\QCE}{{\grmonad_E}}
\newcommand{\QCU}{{\grmonadU}}
\newcommand{\QCEG}{{\grmonadG_E}}
\newcommand{\QCEU}{{\grmonadU_E}}
\newcommand{\QCOU}{{\grmonadU_\O}}
\newcommand{\QComm}{\grmonad_\Comm}
\newcommand{\QCommU}{\grmonadU_\Comm}
\newcommand{\QCommG}{\grmonadG_\Comm}
\newcommand{\QCommSigma}{\grmonadS_\Comm}
\newcommand{\C}{\monad{}}
\renewcommand{\O}{\Ocal}

The goal of this section is to prove~\eqref{eq: classic S^1} (see
Theorem~\ref{theorem:discrete}), the first part of
the main theorem. We will apply Corollary~\ref{cor:strategy} to reduce to
the combinatorial calculation in Lemma~\ref{lemma:S-bar}. We begin by defining
partition spaces that appear on the right hand side of~\eqref{eq: classic S^1}.

Let $\PartPos_m$ be the poset of partitions (i.e., equivalence relations) of the set $\underline{m}\definedas \{1,\ldots, m\}$. Given two partitions $\lambda_1, \lambda_2$, we say that $\lambda_1\le \lambda_2$ if $\lambda_1$ is a refinement of $\lambda_2$. The poset $\PartPos_m$ has a minimal and a maximal element. We call these elements the discrete and the indiscrete partition respectively, and denote them by $\hat 0$ and $\hat 1$. We refer to all the other partitions as proper and non-trivial. Let $\PropPartPos_m$ be the poset of all the proper, non-trivial partitions of $\underline{m}$.

Let $\Nerve_\bullet\PartPos_m$ denote the simplicial nerve of $\PartPos_m$. Thus $\Nerve_\bullet\PartPos_m$ is a simplicial set, which in simplicial dimension $p$ consists of chains of the form $(\lambda_0, \ldots, \lambda_p)$, where each $\lambda_i$ is a partition of $\underline{m}$ and they satisfy $\lambda_0\le \lambda_1\le\cdots\le \lambda_p$. 
The space $\Partitions{m}$ that appears in the main theorem is a certain double suspension of $\Nerve_\bullet \PropPartPos_m$; the next construction is needed for its definition.

\begin{definition}
%Let $\NerveDiamond_\bullet \PropPartPos_m$ be the simplicial subset of $\Nerve_\bullet \PartPos_m$, which in degree $n$ consists of chains $(\lambda_0, \ldots, \lambda_n)$ which satisfy the property that either $\lambda_0\ne \hat 0$, or $\lambda_n\ne \hat 1$, or both.
Let $\NerveDiamond_\bullet \PropPartPos_m$ be the simplicial subset of $\Nerve_\bullet \PartPos_m$, which in degree $p$ consists of all chains $(\lambda_0, \ldots, \lambda_p)$ except those with both $\lambda_0=\hat{0}$ and $\lambda_p = \hat{1}$.
\end{definition}
It is easy to check that $\NerveDiamond_\bullet\PropPartPos_m$ is indeed a simplicial subset of $\Nerve_\bullet\PartPos_m$. However, $\NerveDiamond_\bullet\PropPartPos_m$ is not the simplicial nerve of a subposet of $\PartPos_m$.
%The superscript $\diamond$ is intended to indicate unreduced suspension. For a topological space $X$, we let $X^\diamond$ denote the unreduced suspension of $X$. The notation for $\NerveDiamond_\bullet\PropPartPos_m$ is motivated by the following elementary lemma.
%\begin{lemma}
%Assume $m>1$. There is a homeomorphism of spaces
% \[
% |\NerveDiamond_\bullet\PropPartPos_m|\cong |\Nerve_\bullet\PropPartPos_m|^\diamond.
% \]
% \end{lemma}
% \begin{remark}
%The case $m=1$ is special, because the discrete and the indiscrete partition of a set with a single element coincide. In this case $|\NerveDiamond_\bullet\PropPartPos_1|=\emptyset$, but $|\Nerve_\bullet\PropPartPos_1|^\diamond=S^0$. 
% \end{remark}
\begin{definition}\label{def:SigmaP_m}
Let $\Partitions{m}$ denote the pointed simplicial set $
\Nerve_\bullet \PartPos_m/\NerveDiamond_\bullet\PropPartPos_m
$.
\end{definition}

\begin{remark}
We use the notation $\Partitions{m}$ because
it is a specific simplicial model for the double suspension of (the realization of) the poset of proper, non-trivial partitions:
for $m>1$, one can show that there
is a homeomorphism
\[
|\Partitions{m}|\cong {\Sigma |\Nerve_\bullet \PropPartPos_m|^\diamond}
\]
where $(\whatever)^\diamond$ denotes unreduced suspension.
For $m=1$, there is a homeomorphism $|\Partitions{m}|\cong S^0$.
\end{remark}

When dealing with the kinds of compositions of partitions that appear in
Lemma~\ref{lemma:S-bar}, it is most convenient to work with an equivalent form
of $\Nerve_\bullet \PartPos_m$, described below.

\begin{lemma}\label{lemma:Ch}
There is an isomorphism of simplicial sets $\Nerve_\bullet \PartPos_m \cong
\Ch(m)_\bullet$, where the latter is defined as follows.
\begin{itemize} 
\item The $p$-simplices of $\Ch(m)_\bullet$ are chains of surjections $\underline{m}\onto
\underline{k_1} \onto \dots \onto\underline{k_{p+1}}$ up to isomorphism, where an isomorphism of chains is a commutative ladder of isomorphisms that restricts to the identity on $\underline{m}$.
\item For $0\leq i\leq p$, the face map $d_i: \Ch(m)_p \to \Ch(m)_{p-1}$ deletes $\underline{k_{i+1}}$ from the chain.
\item For $0\leq i \leq p$, the degeneracy $s_i:\Ch(m)_p\to \Ch(m)_{p+1}$ replaces $\underline{k_{i+1}}$ with $\underline{k_{i+1}}\too{=}\underline{k_{i+1}}$ in the chain. 
\end{itemize}
Moreover, the isomorphism takes
$\NerveDiamond_\bullet\PropPartPos_m \subseteq \Nerve_\bullet \PartPos_m$ to the
simplicial subcomplex $\Ch(m)^{\neq 0,1}_\bullet \subseteq \Ch(m)_\bullet$ whose
$p$-simplices consist of all chains $\underline{m}\onto \underline{k_1}\onto
\dots \onto \underline{k_{p+1}}$ except those where $k_1 = m$ and
$k_{p+1}=1$.
\end{lemma}

\begin{proof}
A surjection $f:\underline{m}\onto \underline{k_1}$ represents an \emph{ordered} partition of $\underline{m}$
with $k_1$ pieces where the $i^{th}$ piece in the decomposition is $f^{-1}(\{ i
\})$. Two surjections $f_1,f_2: \underline{m}\onto \underline{k_1}$ are isomorphic if $f_2 =
\sigma\circ f_1$ for some $\sigma\in \Sigma_{k_1}$, and so we get an isomorphism
$\Ch(m)_0\to \Nerve_0 \PartPos_m$. In simplicial level $p$, a chain
$\underline{m}\onto \underline{k_1}\onto \dots \onto \underline{k_{p+1}}$ corresponds to a chain $\lambda_1
\leq \dots \leq \lambda_{p+1}$ of ordered partitions of $\underline{m}$ where $\lambda_i$ has $k_i$ parts. An
isomorphism of chains permutes the parts in each partition in a way that is
compatible with the chain, and so we get an isomorphism $\Ch(m)_p\to
\Nerve_p\PartPos_m$. In each simplicial set, face maps correspond to
forgetting partitions in the chain, and degeneracies correspond to repeating
partitions in the chain.
\end{proof}

The following lemma is well known~\cite{Ching-bar} but we give an explicit proof so that we can
modify it in Lemma~\ref{lemma:Bar=L-level}.
\begin{lemma}\label{lemma:S-bar}
Let $\underline{S}^0$ denote the symmetric sequence $(*,S^0,S^0,\dots)$ and let
$\onetriv_{S^0}=(*,S^0,*,\dots)$ denote the unit for $\circS$.
For $m\geq 1$, there is a levelwise homeomorphism of (discrete) simplicial spaces
$$ \Barr(\underline{S}^0, \underline{S}^0, \underline{S}^0)(m) \cong
{\Ch(m)_\bullet}_+, $$
where $\Barr(\underline{S}^0, \underline{S}^0, \underline{S}^0)$ is the monoidal
bar construction in the monoidal category
$(\Fun(\Finiso^{op}, \Top_*), \circS, \onetriv_{S^0})$.
Moreover,
there is a commutative square
$$ \xymatrix{
\Barr(\underline{S}^0, \underline{S}^0, \underline{S}^0)(m)\ar@{}[r]|-{\displaystyle\cong}\ar[d] &
{\Ch(m)_\bullet}_+\ar[d]
\\\Barr(\onetriv_{S^0}, \underline{S}^0, \onetriv_{S^0})(m)\ar@{}[r]|-{\displaystyle\cong} & \Ch(m)_\bullet/\Ch(m)^{\neq 0,1}_\bullet
}$$
where the left vertical map is induced by the quotient $\underline{S}^0\to
\onetriv_{S^0}$ and the right vertical map is the quotient by the subcomplex defined in Lemma~\ref{lemma:Ch}.
\end{lemma}
\begin{proof}
For ease of notation, write $X^\cong_+\definedas (X/\cong)_+$ when $X$ is a set of chains.
From \eqref{eq:kelly-explicit} we have
\begin{equation} \label{eq:S0-S0}
\begin{split}
(\underline{S}^0\circS \underline{S}^0)(m) & \cong \bigvee_{n\geq 1}
S^0\sm_{\Sigma_n} \bigvee_\attop{(\alpha_1,\dots,\alpha_n)\\\sum \alpha_i=m}
{(S^0\sm_{\Sigma_\alpha} {\Sigma_m}_+)}
\\ & \cong \bigvee_{n\geq 1}
\Big(\bigvee_\attop{(\alpha_1,\dots,\alpha_n)\\\sum \alpha_i=m}
{(\Sigma_\alpha\backslash \Sigma_m)}_+ \Big)/\Sigma_n \cong \bigvee_{n\geq 1} \{\underline{m}\onto \underline{n}\}_+/\Sigma_n
\end{split}
 \end{equation}
where the third isomorphism comes from viewing a coset
$\sigma\in \Sigma_\alpha\backslash \Sigma_m$ as an ordered decomposition $\underline{m} = A_1
\sqcup \dots \sqcup A_n$ where $A_1 = \{ \sigma(1),\dots,\sigma(\alpha_1) \}$,
and so on; the corresponding surjection sends $i\in \underline{m}$ to the index of the
block it appears in. Then $\{ \underline{m}\onto \underline{n} \}/\Sigma_n$ is the set of 2-term chains up to isomorphism.
We %use the shorthand $X^\cong_+ \definedas (X/\cong\,)_+$ where $X$ is a set of chains and 
proceed inductively as follows:
\begin{align}
\notag (((\underline{S}^0)^{\circ d})\circS \underline{S}^0)(m) &\cong \bigvee_{n\geq 1}
\{\underline{n}\onto \underline{k_1}\onto \dots \onto \underline{k_{d-1}} \}^\cong_+
\sm_{\Sigma_n} \hspace{-5pt}\bigvee_\attop{(\alpha_1,\dots,\alpha_n)\\\sum
\alpha_i=m}\hspace{-10pt} S^0\sm_{\Sigma_\alpha} {\Sigma_m}_+
\\ \label{eq:S0d}  & \cong \bigvee_{n\geq 1}
\{ \underline{n}\onto \underline{k_1}\onto \dots \onto \underline{k_{d-1}} \}^\cong_+\sm_{\Sigma_n}
\{ \underline{m}\onto \underline{n} \}_+
\\\notag  & \cong \bigvee_{n\geq 1}
\{ \underline{m}\onto \underline{n}\onto \underline{k_1}\onto \dots \onto \underline{k_{d-1}} \}^\cong_+.
\end{align}
For the last line, observe that a commutative ladder
$$ \xymatrix{
\underline{m}\ar@{=}[d]\ar@{->>}[r]^{s} & \underline{n}\ar[d]^-{\phi_0}_-\cong\ar@{->>}[r]^-{s_1} &
\underline{k_1}\ar[d]^-{\phi_1}_-\cong\ar@{->>}[r]^-{s_2} & 
\dots \ar@{->>}[r]^-{s_{d-1}} & 
\underline{k_{d-1}}\ar[d]^-{\phi_{d-1}}_-\cong
\\ \underline{m}\ar@{->>}[r]^-{s'} & \underline{n}\ar@{->>}[r]^-{s'_1} &
\underline{k_1}\ar@{->>}[r]^-{s'_2} &  \dots
\ar@{->>}[r]^-{s'_{d-1}} & \underline{k_{d-1}} 
}$$
is the same data as a pair of diagrams as follows.
$$ \xymatrix{
\underline{m}\ar@{=}[d]\ar@{->>}[r]^{s} & \underline{n}\ar[d]^{\phi_0}_-\cong
\\ \underline{m}\ar@{->>}[r]^-{s'} & \underline{n}
} \hspace{30pt}
\xymatrix{
\underline{n}\ar@{=}[d]\ar@{->>}[r]^-{s_1} & \underline{k_1}\ar[d]^-{\phi_1}_-\cong\ar@{->>}[r]^-{s_2} &
\dots \ar@{->>}[r]^-{s_{d-1}} & \underline{k_{d-1}}\ar[d]^-{\phi_{d-1}}_-\cong
\\ \underline{n}\ar@{->>}[r]^-{s'_1\circ \phi_0} & \underline{k_1}\ar@{->>}[r]^-{s'_2} & \dots
\ar@{->>}[r]^-{s'_{d-1}} & \underline{k_{d-1}} 
}$$

Degeneracies come from the unit map $\onetriv_{S^0}\to \underline{S}^0$. The image of the
map $(\underline{S}^0)^{\circ d}\circS \onetriv_{S^0} \to (\underline{S}^0)^{\circ
d}\circS \underline{S}^0$
consists of summands in \eqref{eq:S0d} where
$(\alpha_1,\dots,\alpha_n)=(1,\dots,1)$ and $n=m$. This corresponds to chains
$\underline{m}\too{=} \underline{m}\onto \underline{k_1}\onto \dots$. 
Using induction and the identifications in \eqref{eq:S0d}, one sees that the
degeneracy map
$$ s_i: (\underline{S}^0)^{\circ j+1} \circS \onetriv_{S^0}\circ_{\Finiso}
(\underline{S}^0)^{\circ i+1} \to (\underline{S}^0)^{\circ i+j+3} $$
for $0\leq i,j$ replaces $\underline{k_{i+1}}$ in the chain with
$\underline{k_{i+1}}\too{=}\underline{k_{i+1}}$.

For the face maps,
first observe that the composition $(\underline{S}^0\circS \underline{S}^0)(m)\to
\underline{S}^0(m)$ sends the summand $\{\underline{m}\onto \underline{n}\}$ for every $n\geq 1$ to the non-basepoint in $S^0$. 
In general, consider the following variation of \eqref{eq:S0d}:
\begin{align*}
(((\underline{S}^0)^{\circ d})\circS
(\underline{S}^0 & \circS \underline{S}^0))(m)
\\&\cong \bigvee_{n\geq 1}
\{\underline{n}\onto \dots \onto \underline{k_{d-1}} \}^{\cong}_+
\\ & \hspace{30pt}\sm_{\Sigma_n} \bigvee_\attop{(\alpha_1,\dots,\alpha_n)\\\sum
\alpha_i=m}\hspace{-10pt} \big(\{ \underline{\alpha_1}\onto \underline{\beta_1} \}_+^{\cong}\sm \dots
\sm \{ \underline{\alpha_n}\onto \underline{\beta_n} \}_+^\cong\big)\sm_{\Sigma_\alpha} {\Sigma_m}_+
\\\notag & \cong \bigvee_{n\geq 1}
\{ \underline{n}\onto \dots \onto \underline{k_{d-1}} \}_+^\cong\sm_{\Sigma_n}
\{\underline{m}\onto \underline{m'} \onto \underline{n}\}_+
\end{align*}
where in the last line we take the disjoint union of the partitions $\underline{\alpha_i}\onto
\underline{\beta_i}$ to get a partition $\underline{m}=\underline{\sum \alpha_i}\onto \underline{\sum \beta_i}=m'$.
Then the face map $d_0$ takes $\underline{m}\onto \underline{m'}\onto \underline{n}$ to $\underline{m}\onto
\underline{n}$, which corresponds to omitting $\underline{m'}$ in the composition
$\underline{m}\onto \underline{m'}\onto \underline{n}\onto \dots \onto \underline{k_{d-1}}\in
(\underline{S}^0)^{\circ d+2}(m)$.

For the last statement, the quotient
$$ ((\underline{S}^0)^{\circ d}\circS \underline{S}^0)(m)\to  ((\underline{S}^0)^{\circ d}\circS \onetriv_{S^0})(m) $$
collapses all of the $\alpha$ summands in \eqref{eq:S0d} except the one corresponding to $\alpha = (1,1,\dots,1)$, leaving only the surjection $\underline{m}\onto \underline{m}$ which corresponds to the discrete partition. The quotient $(\underline{S}^0\circS \underline{S}^0)(m)\to (\onetriv_{S^0}\circS \underline{S}^0)(m)$ leaves only the $n=1$ summand in \eqref{eq:S0-S0}, which corresponds to the indiscrete partition. By induction, one can see that the quotient to $\onetriv_{S^0}\circS ((\underline{S}^0)^{\circ d})$ kills all chains except those that end in $\dots\onto \underline{1}$.
\end{proof}

\begin{corollary}\label{corollary:ching-lemma-replacement}
There is a levelwise homeomorphism
$$ \Barr(\Id, \grmonadS_{\Comm}, \onetriv_{S^0})(m) \cong \Partitions{m}. $$
\end{corollary}
\begin{proof}
This restates the last part of Lemma~\ref{lemma:S-bar}, since
$\grmonadS_{\Comm}(\whatever) = \underline{S}^0 \circS \whatever$.
\end{proof}

\begin{lemma}\label{lemma:Sp-S1}
The inclusion $S^1\to \Sp^m(S^1)$ is a homotopy equivalence. In particular,
$\Qcal \Sp^\infty(S^1)$ is equivalent to the graded space $\onetriv_{S^1}\definedas (*,S^1,*,*,\dots)$.
\end{lemma}
\begin{proof}
This is contained in the proof of \cite[Lemma 7.10]{Arone-Dwyer}.
\end{proof}

We finish the section by proving~\eqref{eq: classic S^1}.
\begin{theorem}\label{theorem:discrete}
Let $E$ be an $E_\infty$-operad.
Then there is a simplicial equivalence
$$ \Qcal_m \Barr(\Sigma^\infty, \monad{E}, \Sp^\infty(S^1)) \simeq
\Sigma^\infty (\Partitions{m}\wedge S^m)_{\hobased \Sigma_m} $$
for $m\geq 1$.
\end{theorem}
\begin{proof}
By Lemma~\ref{lemma:Sp-S1}, we can
apply Corollary~\ref{cor:strategy} to $Y=Y' =\onetriv_{S^1}$.
This is a free symmetric
sequence because $\Sigma_1$-equivariance is a vacuous condition, and the
basepoint is $\Sigma_m$-free (in the pointed sense) for all $m$. Combining this with Lemma
\ref{lemma:Sp-S1} we have
$$ \Qcal\Barr(\Sigma^\infty, \monad{E}, \Sp^\infty(S^1)) \simeq
\Sigma^\infty\Barr(\Id, \QCommSigma, \onetriv_{S^1})_{\hobased \Sigma}. $$
Writing $\onetriv_{S^1} \cong \onetriv_{S^0}\circ_{\Finiso} \onetriv_{S^1}$ since
$\onetriv_{S^0}$ is the $\circS$-unit, we have
$$ \grmonadS_\Comm(\onetriv_{S^1})= \underline{S}^0\circS
\onetriv_{S^1} \cong \underline{S}^0\circS (\onetriv_{S^0}\circS
\onetriv_{S^1}) \cong (\underline{S}^0\circS \onetriv_{S^0}) \circS
\onetriv_{S^1}. $$
Moreover, the diagram
$$ \xymatrix{
\grmonadS_\Comm(\onetriv_{S^1})\ar[r]\ar[d]^-\cong & \onetriv_{S^1}\ar[d]^-\cong
\\\grmonadS_\Comm(\onetriv_{S^0})\circS \onetriv_{S^1}\ar[r] & \onetriv_{S^0}\circS \onetriv_{S^1}
}$$
commutes because the target is a point in grading $m \neq 1$ and the horizontal
maps are the identity if $m=1$.
Thus we obtain a levelwise homeomorphism of bar complexes
\begin{align*}
\Barr(\Id, \grmonadS_\Comm,
\onetriv_{S^1})_{\hobased \Sigma}
& \cong \big(\Barr(\Id, \QCommSigma, \onetriv_{S^0})\circS \onetriv_{S^1}\big)_{\hobased \Sigma}
\\ & \cong (\Partitions{\whatever}\circS \onetriv_{S^1})_{\hobased \Sigma}
\end{align*}
where the second line is Corollary~\ref{corollary:ching-lemma-replacement} and
$\Partitions{-}$ is the graded space that is $\Partitions{m}$ in grading $m$.
We have
\begin{align*}
(\Partitions{\whatever}\circS \onetriv_{S^1})(m)  & \cong
\Partitions{m}\sm_{\Sigma_m}\big((S^1)^{\sm m} \sm_{\Sigma_1 \x \dots \x \Sigma_1}
{\Sigma_m}_+\big)
 \cong \Partitions{m}\sm S^m
\end{align*}
since all the $\alpha$ summands in \eqref{eq:kelly-explicit} collapse except
$\alpha = (1,\dots,1)$ with $n=m$.
\end{proof}

\section{Background on $\Funitary$} \label{section: Funitary}
In this section we will review the construction of the $\Gamma$-space $\Funitary$ that represents complex $K$-theory.
Let $\Gamma$ denote the category of finite pointed sets and pointed functions.
First we define $\Funitary$ as a $\Gamma$-space $\Funitary:
\Gamma\to \Topstar$; more details for this construction can be found in \cite[Example 2--6]{AL-bar}. Then we take a left Kan extension to obtain a functor
$\Funitary: \Topstar\to \Topstar$. The goal is to obtain an explicit
formula~\eqref{eq:FU} for this Kan extension, for which we need an explicit description of the
$\Gamma$-space structure. At the end, we describe the action of the linear isometries operad on $\Funitary(X)$.

To shorten the formulas, we introduce the following notation. 
\begin{definition}
Let $m_1, \ldots, m_k$ be non-negative integers. Define
\[
\Gr\left(m_1, \ldots, m_k\right)= \LinIsom(\complexes^{m_1+\cdots+m_k}, \complexes^\infty)/_{\U(m_1)\times\cdots\times \U(m_k)}.
\]
\end{definition}
We think of a point in $\Gr\left(m_1, \ldots, m_k\right)$ as a $k$-tuple $(E_1, \ldots, E_k)$ of pairwise orthogonal subspaces of $\complexes^\infty$, where for each $i$ $E_i$ has dimension $m_i$. 

The spaces $\Gr\left(m_1, \ldots, m_k\right)$ assemble into a $\Gamma$-space as follows. Let $[k]$ denote the pointed set $\{0, 1, \ldots, k\}$, with $0$ being the basepoint.
We define the value of the $\Gamma$-space $\Funitary$ on finite pointed sets by the following formula:
\[
\Funitary([k])=\coprod_{\{(m_1, \ldots, m_k)\mid m_i\ge 0\}}\Gr\left(m_1, \ldots, m_k \right)
\]
where $\Gr(0, \ldots, 0) = *$ is the basepoint.
The rank filtration of $\Funitary$ is the filtration by the sum $m_1+\cdots+m_k$.

To show $\Funitary$ is a functor $\Gamma\to \Topstar$, we also have to say what it does on morphisms.
Let $\alpha\colon [k]\to [\ell]$ be a pointed function. Given a $k$-tuple $(m_1, \ldots, m_k)$ define $\alpha_*(m_1, \ldots, m_k)$ to be the $\ell$-tuple $(n_1, \ldots, n_\ell)$, where $n_j=\sum_{i\in \alpha^{-1}(j)} m_i$ for $j=1, \ldots, \ell$. In this situation, there is a natural map 
\begin{equation}\label{eq: merge}
\Gr(m_1, \ldots, m_k)\to \Gr(n_1, \ldots, n_\ell)
\end{equation}
which merges the subspaces $\complexes^{m_i}$ whose indices $i$ are sent by $\alpha$ to the same $j\in\{1, \ldots, \ell\}$, and drops the subspaces $\complexes^{m_i}$ for all $i$ that are sent by $\alpha$ to the basepoint. More details can be found in~\cite[Section 4]{Arone-Barnea-Schlank}.

Now, given a pointed map $\alpha\colon [k]\to [\ell]$ we can associate with it a map $\Funitary(\alpha)\colon\Funitary([k])\to \Funitary([\ell])$, i.e., a map 
\[
\Funitary(\alpha)\colon\coprod_{\{(m_1, \ldots, m_k)\mid m_i\ge 0\}}\Gr\left(m_1, \ldots, m_k \right) \to \coprod_{\{(n_1, \ldots, n_\ell)\mid n_j\ge 0\}}\Gr\left(n_1, \ldots, n_\ell \right).
\]
The map $\Funitary(\alpha)$ sends the summand corresponding to a $k$-tuple $(m_1, \ldots, m_k)$ to the summand corresponding to the $\ell$-tuple $\alpha_*(m_1, \ldots, m_k)$ by the map of~\eqref{eq: merge}.

Note that 
\begin{equation}\label{eq:QFUS0} \Funitary([1])\cong \coprod_{n\ge 0} \BU(n). \end{equation}
Furthermore, $\Funitary$ is a special $\Gamma$-space, whose stabilization is the connective topological $K$-theory spectrum $bu$. See also~\cite{Segal-Categories} for more background and details.

We have defined $\Funitary$ as a functor from $\Gamma$ to $\Topstar$. Next we extend it to be a functor from $\Topstar$ to $\Topstar$ by means of a topologically enriched, but strict (i.e., not derived) left Kan extension. This means that if $X$ is a pointed space, we define $\Funitary(X)$ by the following formula:
\[
\Funitary(X)=\operatorname{coeq}\left(\coprod_{[k]\in \Gamma} \Funitary([k]) \times X^k \leftleftarrows \coprod_{[k_0]\to [k_1]} \Funitary([k_0])\times X^{k_1}\right).
\]
In more concrete terms, we can describe $\Funitary(X)$ as a quotient space
\begin{equation} \label{eq:FU}
\Funitary\left(X\right)
=
\coprod_{k=0}^\infty
    \left(
    \Big(
    \coprod_{\{(m_1, \ldots, m_k)\mid m_i> 0\}}
    \Gr(m_1, \ldots, m_k)
    \Big)
    \times_{\Sigma_k} X^{k}\right)\Big/ \approx.
\end{equation}
We think of a point in $\Funitary\left(X\right)$ as an unordered collection $\{(E_1, x_1), \ldots , (E_k, x_k)\}$, where $k\ge 0$, $E_1, \ldots, E_k$ are pairwise-orthogonal non-zero finite-dimensional subspaces of $\complexes^\infty$, and $x_1, \ldots, x_k$ are elements of $X$. The subscript $\approx$ indicates that we quotient the union by the equivalence relation generated by the following identification.
\begin{enumerate}
    \item If some of the $x_i$ are the same, say $x_1=x_2=x$, then 
    \[\{(E_1, x), (E_2, x), (E_3, x_3), \ldots, (E_k, x_k)\} \sim \{(E_1\oplus E_2, x), (E_3, x_3), \dots, (E_k, x_k)\}\] 
    \item If $x_i=*$ for some $i$, then the pair $(E_i, *)$ can be dropped from the collection. 
\end{enumerate}
Note that the $k=0$ term of $\Funitary\left(X\right)$ has a single point, which is the basepoint.

\begin{remark}\label{remark: realization}
    Since the functor $\Funitary$ is defined as an enriched Kan extension from $\Gamma$ to $\Topstar$, it is a pointed continuous functor, and it commutes with geometric realization. This means that if $X_\bullet$ is a pointed simplicial set, there is a natural homeomorphism $|\Funitary(X_\bullet)|\xrightarrow{\cong} \Funitary(|X_\bullet|)$.
\end{remark}

We have defined $\Funitary$ as the {\it strict} enriched Kan extension from a functor $\Gamma\to \Topstar$ to a functor $\Topstar\to \Topstar$, but it is an important fact that $\Funitary$ is also equivalent to the {\it derived} enriched left Kan extension, at least when evaluated on CW complexes. Let $L\Funitary$ be (some model of) the derived enriched left Kan extension of $\Funitary$ from $\Gamma$ to $\Topstar$. There is a natural transformation $L\Funitary\to \Funitary$. Remark~\ref{remark: realization} implies that this map is an equivalence when evaluated on spaces that are homeomorphic to the geometric realization of a simplicial set. This is sufficient for our purposes, because the only spaces at which we will want to evaluate $\Funitary$ are $S^0$ and $S^1$. But in fact a slightly more general result is true. The map $L\Funitary(X)\to \Funitary(X)$ is an equivalence whenever $X$ is a pointed CW complex. This is a special case of~\cite[Lemma 5.6]{Arone-Barnea-Schlank}.
%\begin{lemma}\label{lemma: invariance of Funitary}
%If $X$ is a pointed CW-complex then the natural map $L\Funitary(X)\to\Funitary(X)$ is an equivalence.
%\end{lemma}
%\begin{proof}
%   This follows from the fact that both $\Funitary$ and $\map_*(-, X)$ are cofibrant, as functors from $\Gamma$ and $\Gamma^{\mathrm{op}}$ respectively to $\Topstar$, in a suitable version of the Reedy model structure. For more details, see~\cite[Section 5]{Arone-Barnea-Schlank}. In particular Lemma 5.6 in [loc. cit] includes the present lemma as a special case.
%\end{proof}

It follows, in particular, that if $X\to Y$ is a weak equivalence of pointed CW complexes then the induced map $\Funitary(X)\to \Funitary(Y)$ is a weak equivalence.

Finally, we give an explicit description of the action of the linear isometries operad $\LinIsomOper$ on $\Funitary(X)$; see \cite{AL-bar} for more details. 
For $g\in \LinIsomOper(n)= \LinIsom(\complexes^{n\infty}, \complexes^\infty)$, write $g = (g_1,\dots,g_n)$ where $g_i:\complexes^\infty\to \complexes^\infty$ is the restriction to the $i^{th}$ copy of $\complexes^\infty$ in $\complexes^{n\infty}$.
The structure map
$$ \LinIsom(\complexes^{n\infty}, \complexes^\infty) \times
\Funitary(X)^n \to \Funitary(X) $$
sends
\begin{align*}
(g, (E_1^1\oplus \dots\oplus E_{m_1}^1, (x^1_i)_{i=1}^{m_1}), & \dots, (E_1^n\oplus
\dots \oplus E_{m_n}^n, (x^n_i)_{i=1}^{m_n}))
\\ & \mapsto (g_1(E_1^1)\oplus \dots \oplus g_n(E^n_{m_n}), (x^1_1,\dots,x^n_{m_n}))
\end{align*}
for $g:\complexes^{n\infty}\to
\complexes^\infty$, subspaces $E_i^j\subseteq \complexes^\infty$, and $x^j_i\in
X$. This respects the rank filtration and gives rise to an action of $\monad{\LinIsomOper}$ on $\Funitary\left(X\right)$.

\section{The $\Funitary\left(S^0\right)$ case}\label{section: unitary}
In this section we apply Corollary~\ref{cor:strategy} to prove Theorem \ref{theorem:unitary}, which establishes
the second part of Theorem \ref{theorem:main} (equation~\eqref{eq: unitary S^0}) regarding the filtered space $\Funitary(S^0)$. Recall from Section~\ref{section: Funitary} that $\Funitary(S^0)$ is a filtered space with
$$ \Funitary(S^0)(m) \cong \coprod_{k=0}^m \LinIsom(\complexes^k, \complexes^\infty)/\U(k) \cong \coprod_{k=0}^m \BU(k) $$
and so 
\begin{equation}\label{eq:quot-FUS0} \Qcal_m \Funitary(S^0) \cong \BU(m)_+ \end{equation}
for $m\geq 1$.
Moreover, $\Funitary(S^0)$ has an action of the linear isometries operad $\LinIsomOper$ which comes from function composition
$$ \LinIsom(\complexes^{n\infty}, \complexes^\infty) \times \LinIsom(\complexes^{m_1}, \complexes^\infty)\times \dots \times \LinIsom(\complexes^{m_n}, \complexes^\infty)\to \LinIsom(\complexes^{m_1+\dots+m_n}, \complexes^\infty). $$

We start by defining the notation in the right hand side of~\eqref{eq: unitary S^0}.

%\begin{definition}
%Let $\DecPos_m$ be the poset of direct-sum decompositions of~$\complexes^m$:
%an element $\Theta$ of $\DecPos_m$ is a set of pairwise orthogonal non-zero subspaces of $\complexes^m$, whose direct sum is~$\complexes^m$. 
%\end{definition}
%%
%
%The elements of $\Theta$ are called components of~$\Theta$. Given two direct-sum decompositions $\Theta_1, \Theta_2$, we say that $\Theta_1$ is a refinement of $\Theta_2$ if each component of $\Theta_1$ is a subspace of some component of $\Theta_2$. In this case we also write~$\Theta_1\le \Theta_2$. The poset $\DecPos_m$ is a topological poset; its set of elements has a natural topology on it, which also determines a topology on its relation. The poset $\DecPos_m$ also has an action of $U(m)$. The simplicial nerve $\Nerve_\bullet\DecPos_m$ is a simplicial space with an action of $U(m)$. It turns out that in each simplicial dimension $\Nerve_\bullet\DecPos_m$ is topologized as a disjoint union of $U(m)$-orbits (see~\cite{Banff2} for more details). 

%Consider the quotient simplicial space $\Nerve_\bullet \DecPos_m/\Nerve_\bullet\PropDecPos_m$. This is a pointed simplicial space, which in degree $n$ consists, aside from the basepoint, of chains of direct-sum decompositions that are fo the from $\lambda_0\le \lambda_1\le\cdots\le \lambda_n=\hat 1$. This simplicial space is our preferred model for the space of direct-sum decompositions.

\begin{definition}
Let $\DecPosOrd_m$ denote the category of ordered decompositions of
$\complexes^m$. This is an internal category to topological spaces, whose object space is the set of
ordered tuples $(V_1,\dots,V_n)$ of mutually orthogonal non-zero vector subspaces $V_i\subseteq \complexes^m$
whose sum is $\complexes^m$, topologized as a sum of $\U(m)$-orbits. This is a
preorder where morphisms represent coarsenings; i.e., there is a morphism $(V_1,\dots,V_n)\to (W_1,\dots,W_k)$ if each $V_i$ is a subspace of some $W_j$.
\end{definition}

Notice that two objects of $\DecPosOrd_m$, say $(V_1, \ldots, V_n)$ and $(W_1, \ldots, W_k)$, are isomorphic if and only if $n=k$ and the two sequences differ by a permutation.

In general, given a category $\Ical$, there does not exist a way to associate a
naturally defined ``category of isomorphism classes,'' since compositions of
morphisms ``up to isomorphism on objects'' may not be well-defined. However, if
$\Ical$ is a preorder (in particular, there is at most one morphism between any
two objects) then we may define the category/poset $\Ical^\cong$ whose objects are
isomorphism classes of objects in $\Ical$ and $\Hom_{\Ical^\cong}([i]_\cong,[i']_\cong)=\Hom_{\Ical}(i,i')$. In
particular, we will apply this to $\Ical = \DecPosOrd_m$.

\begin{definition} \label{def:decpos}
Define the poset of (unordered) orthogonal decompositions as the poset of isomorphism classes of $\DecPosOrd_m$:
$$ \DecPos_m \definedas (\DecPosOrd_m)^\cong. $$
\end{definition}
Once again $\DecPos_m$ is an internal category to topological spaces. The space of objects of $\DecPos_m$ is topologized as a quotient space of the space of objects $\DecPosOrd_m$. The poset $\DecPos_m$ has a natural action of $\U(m)$. The simplicial nerve $\Nerve_\bullet\DecPos_m$ is homeomorphic in each degree to a disjoint union of $\U(m)$-orbits (see~\cite{Banff2} for more details).

The poset $\DecPos_m$ has a maximal element, but (for $m\geq 2$) no minimum element. We will denote the maximal element of $\DecPos_m$ by $\hat 1$, trusting that there will be no confusion with the maximal element of $\PartPos_m$. We call non-maximal elements of $\DecPos_m$ proper decompositions, and let $\PropDecPos_m$ denote the poset of all proper decompositions of $\complexes^m$. 

\begin{definition} \label{def:decompositions}
Let $\Decompositions{m}$ denote the simplicial space $\Nerve_\bullet \DecPos_m/\Nerve_\bullet\PropDecPos_m$.
\end{definition}
Thus $\Decompositions{m}$ is a pointed simplicial space, which in degree $n$ consists of chains of decompositions that have the form $\lambda_0\to \dots \to \lambda_n=\hat 1$ together with a disjoint basepoint.
The notation is justified by the following elementary lemma, which we state
without proof.
\begin{lemma}\label{lemma:suspension}
For all $m\ge 1$ there is a homeomorphism
\[
|\Decompositions{m}|\cong |\PropDecPos_m|^\diamond.
\]
\end{lemma}

Next we give an alternate form of $\Nerve_\bullet\DecPos_m$ that connects to the
calculation in Lemma~\ref{lemma:Bar=L-level}.

\begin{lemma}\label{lem:unitary-Ch}
There is a levelwise homeomorphism of simplicial spaces $\Nerve_\bullet \DecPos_m \cong \Ch_U(m)_\bullet$, where the latter is defined as follows.
\begin{itemize} 
\item $\Ch_U(m)_p$ consists of isomorphism classes of pairs $(\underline{V},f)$ where $\underline{V}=(V_1,\dots,V_n)$ is an ordered decomposition of $\complexes^m$ and $f$ is a chain of surjections $\underline{n}\too{f_1} \underline{k_1}\too{f_2} \dots \too{f_p} \underline{k_p}$.
Two pairs $(\underline{V},f)$ and $(\underline{V}',f')$ are isomorphic if there
exists $\phi\in \Sigma_n$ such that $\underline{V}' =
(V_{\phi(1)},\dots,V_{\phi(n)})$ and there exists a commutative diagram
$$ \xymatrix{
\underline{n}\ar@{->>}[r]^-{f_1}\ar[d]_-{\phi^{-1}} & \underline{k_1}\ar@{->>}[r]^-{f_2}\ar[d]_-\cong & \dots\ar@{->>}[r]^-{f_p} & \underline{k_p}\ar[d]_-\cong
\\\underline{n}\ar@{->>}[r]^-{f'_1} & \underline{k_1}\ar@{->>}[r]^-{f'_2} & \dots \ar@{->>}[r]^-{f'_p} & \underline{k_p}.
}$$
As with $\DecPos_m$, $\Ch_U(m)_p$ is topologized as a $\U(m)$-space.
\item For $1\leq i\leq p$, the face map $d_i:\Ch_U(m)_p\to \Ch_U(m)_{p-1}$ deletes $\underline{k_i}$ from the chain. The face map $d_0$ takes $(\underline{V},f)$ as above to $(\underline{W}, g)$ where $\underline{W} = (\bigoplus_{i\in f_1^{-1}(1)}V_i, \dots, \bigoplus_{i\in f_1^{-1}(k_1)}V_i)$ and $g$ is $\underline{k_1}\too{f_2} \dots \too{f_p} \underline{k_p}$.
\item For $0\leq i\leq p$, the degeneracy $s_i:\Ch_U(m)_p\to \Ch_U(m)_{p+1}$ replaces $\underline{k_i}$ with $\underline{k_i}\too{=}\underline{k_i}$ in the chain, taking the convention that $k_0 \definedas n$.
\end{itemize}
Moreover, the isomorphism takes $\Nerve_\bullet\PropDecPos_m\subseteq \Nerve_\bullet\DecPos_m$ to the simplicial subspace $\Ch_U(m)^{\neq 1}_\bullet$ whose $p$-simplices consist of all $(\underline{V},f)$ except those where $k_p = 1$ (again taking $k_0 = n$).
\end{lemma}
\begin{proof}
A $p$-simplex in $\Nerve_\bullet\DecPos_m$ is an unordered decomposition $\underline{V}$, with $n$ components, along with $p$ coarsenings, but the coarsenings can be expressed solely in terms of partitions of $\underline{n}$. Coarsenings of partitions are expressed using surjections as in Lemma~\ref{lemma:Ch}.
The face maps and degeneracies are similar to Lemma~\ref{lemma:Ch}, though the indexing differs since 
$\underline{V}$ here is playing the role of the first surjection $\underline{m}\onto \underline{k_1}$ in the earlier lemma.
\end{proof}

The next lemma is the main computational input needed in applying
Corollary~\ref{cor:strategy}.
\begin{lemma}\label{lemma:Bar=L-level}
Let $\underline{S}^0$ be the $\Finiso$-sequence $(*,S^0,S^0,\dots)$, and let $\underline{S}^0_U$ be the same sequence but viewed as a unitary sequence, with the trivial action of unitary groups.
For $m\geq 1$, there is a levelwise homeomorphism of simplicial spaces
$$ \Barr(\underline{S}^0, \underline{S}^0, \underline{S}^0_U)(m) \cong {\Ch_U(m)_\bullet}_+ $$
where $\underline{S}^0$ in the bar construction denotes the monad $\underline{S}^0 \circ_\Ubold \whatever$ (see~\eqref{eq:kelly-explicit}) on unitary sequences. Moreover, there is a commutative square
$$ \xymatrix{
\Barr(\underline{S}^0, \underline{S}^0, \underline{S}^0_U)(m)\ar@{}[r]|-{\displaystyle\cong}\ar[d] &
{\Ch_U(m)_\bullet}_+\ar[d]
\\\Barr(\onetriv_{S^0}, \underline{S}^0, \underline{S}^0_U)(m)\ar@{}[r]|-{\displaystyle\cong} & \Ch_U(m)_\bullet/\Ch_U(m)^{\neq 1}_\bullet
}$$
where the left vertical map is induced by the quotient $\underline{S}^0\to \onetriv_{S^0}\definedas(*,S^0,*,*,\dots)$ and the right vertical map is the quotient by the subcomplex defined in Lemma~\ref{lem:unitary-Ch}.
\end{lemma}
\begin{proof}
By associativity (Proposition~\ref{prop:associativity}), the levels of $\Barr(\underline{S}^0,\underline{S}^0,\underline{S}^0_U)(m)$ can be expressed as $(\underline{S}^0\circ_{\Finiso} \dots \circ_{\Finiso}\underline{S}^0)\circ_\Ubold \underline{S}^0_U$.

Given an ordered partition $\alpha = (\alpha_1,\dots,\alpha_n)$ of $m$, let $D(\alpha)$
denote the space of ordered orthogonal decompositions $V_1\oplus \dots \oplus
V_n$ of $\complexes^m$ of type $\alpha$; i.e., $\dim(V_i) = \alpha_i$. Let $\U(\alpha) = \U(\alpha_1)\x \dots \x \U(\alpha_n)$.
From Lemma \ref{lemma:S-bar}, we have
\begin{align*}
\notag ((\underline{S}^0)^{\circS p+1} \circ_\Ubold \underline{S}^0_U)(m)
&\cong \bigvee_{n\geq 1}\{ \underline{n}\onto\underline{k_1}\onto \dots \onto \underline{k_p}\}^\cong_+\sm_{\Sigma_n} 
\bigvee_\attop{(\alpha_1,\dots,\alpha_n)\\ \sum \alpha_i=m} S^0 \sm_{\U(\alpha)} \U(m)_+
\\ &\cong \bigvee_{n\geq 1}\{ \underline{n}\onto\underline{k_1}\onto \dots \onto \underline{k_p}\}^\cong_+ \sm_{\Sigma_n}
\bigvee_\attop{(\alpha_1,\dots,\alpha_n)\\ \sum \alpha_i=m} D(\alpha)_+.
\end{align*}
A non-basepoint element is precisely an element of $\Ch_U(m)_p$. The face maps $d_i$ for $1\leq i\leq p$ and degeneracies $s_i$ for $1\leq i\leq p$ come directly from Lemma~\ref{lemma:S-bar}.
The degeneracy $s_0$ comes from
$$ (\underline{S}^0)^{\circ p+1}\circS \onetriv_{S^0}\circ_\Ubold \underline{S}^0_U \to (\underline{S}^0)^{\circ p+2}\circ_\Ubold \underline{S}^0_U $$
which by the discussion in Lemma~\ref{lemma:S-bar} replaces $\underline{n}\onto \underline{k_1}\onto \dots$ with $\underline{n}\too{=} \underline{n}\onto \underline{k_1}\onto \dots$.

It remains to describe the face map $d_0$.
Let $$\tilde{D}_m = \coprod_{n\geq 1}\Big(\coprod_\attop{(\alpha_1,\dots,\alpha_n)\\\sum \alpha_i=m} D(\alpha)\Big)/\Sigma_n$$ be the space of all unordered decompositions of $\complexes^m$.
Then $(\underline{S}^0\circ_\Ubold \underline{S}^0_U)(m) = (\tilde{D}_m)_+$ and the multiplication $(\underline{S}^0\circ_\Ubold \underline{S}^0_U)(m)\to \underline{S}^0_U(m)=S^0$ sends non-basepoint elements to the non-basepoint in $S^0$. Then $d_0$ can be written as follows.
\begin{align*}
(((\underline{S}^0)^{\circ p})\circ_\Ubold
(\underline{S}^0 & \circ_\Ubold\underline{S}^0_U))(m)
\\&\cong \bigvee_{k_1\geq 1}
\{\underline{k_1}\onto \dots \onto \underline{k_p} \}^{\cong}_+
\\ & \hspace{30pt}\sm_{\Sigma_{k_1}} \bigvee_\attop{(\alpha_1,\dots,\alpha_{k_1})\\\sum
\alpha_i=m}\hspace{-10pt} \big( 
(\tilde{D}_{\alpha_1})_+ \sm \dots \sm (\tilde{D}_{\alpha_{k_1}})_+
\big)\sm_{\U(\alpha)} {\U(m)}_+
\\\notag & \too{d_0} \bigvee_{{k_1}\geq 1}
\{ \underline{k_1}\onto \dots \onto \underline{k_p} \}_+^\cong\sm_{\Sigma_{k_1}}
\bigvee_\attop{(\alpha_1,\dots,\alpha_{k_1})\\\sum \alpha_i=m} S^0\sm_{\U(\alpha)}\U(m)_+
\end{align*}
An element in $\tilde{D}_{\alpha_1}\x \dots \x \tilde{D}_{\alpha_{k_1}}\times_{U(\alpha)} U(m)$ is a decomposition of $\complexes^{\sum \alpha_i}=\complexes^m$ of type $\alpha$, along with a decomposition of each summand, and the multiplication map to $S^0\sm_{\U(\alpha)}\U(m)_+ \cong D(\alpha)_+$ forgets the finer decomposition.
This recovers the description of $d_0$ in $\Ch_U(m)_\bullet$.

The statement about $\Barr(\onetriv_{S^0}, \underline{S}^0, \underline{S}^0_U)$ is similar to the version in Lemma~\ref{lemma:S-bar}.
\end{proof}

\begin{corollary} \label{cor:unitary}
There is a levelwise homeomorphism of simplicial spaces
$$ \Barr(\onetriv_{S^0},\underline{S}^0,\underline{S}^0_U)(m) \cong
\Decompositions{m}. $$
\end{corollary}
\begin{proof}
This follows immediately from Lemma~\ref{lemma:Bar=L-level}.
\end{proof}

Finally, we prove~\eqref{eq: unitary S^0}.
\begin{theorem}\label{theorem:unitary}
Let $\LinIsomOper$ denote the linear isometries operad. Then there is a levelwise equivalence of simplicial spaces
$$ \Qcal_m \Barr(\Sigma^\infty, \monad{\LinIsomOper}, \Funitary(S^0)) \simeq \Sigma^\infty (\Decompositions{m})_{\hobased \U(m)}$$
for $m\geq 1$.
\end{theorem}
\begin{proof}
{Let $\EU_+$ denote the $\Ubold$-sequence whose $m^{th}$ space is
$\LinIsom(\complexes^m, \complexes^\infty)_+$ for $m \geq 1$ and $\EU_+(0)=*$. }Then $\EU_+$ is a $\grmonadU_\LinIsomOper$-algebra and its $\Ubold$-orbit sequence is precisely $\Qcal \Funitary(S^0)$ by \eqref{eq:quot-FUS0}.
There is a $\grmonadU_\LinIsomOper$-algebra morphism $\EU_+\to \underline{S}^0_U$ which is an equivalence after taking spaces levelwise. 
Thus we can apply Corollary~\ref{cor:strategy} with $Y = \EU_+$ and $Y' = \underline{S}^0_U$ to get
$$ \Qcal \Barr(\Sigma^\infty, \monad{\LinIsomOper}, \Funitary(S^0)) \simeq \Sigma^\infty \Barr(\onetriv_{S^0}, \underline{S}^0, \underline{S}^0_U)_{\hobased \U}. $$
Corollary~\ref{cor:unitary} finishes the proof.
\end{proof}

\section{The subquotients of $\Funitary\left(S^1\right)$ I: geometric model} \label{sec:FU(S1)}
In this section we show that the space $\Funitary\left(S^1\right)$ is homeomorphic to the infinite unitary group $\U$, and that the rank filtration $\filter{m}{\Funitary\left(S^1\right)}$ corresponds, under this homeomorphism, to the filtration of $\U$ by the codimension of the fixed point space. We will also describe the subquotients of this filtration. %We also define a certain twist $\TwistedDec{m}$ of $\Decompositions{m}$ and show how to describe the subquotient $\Sigma^\infty\filmod{m}{m-1}{(\Ccal^\bullet \Funitary(S^1))}$ in terms of~$\TwistedDec{m}$.

Let us identify $S^1$ with the unit complex numbers, with $1$ serving as the basepoint. We saw in Section~\ref{section: Funitary} that
the space $\Funitary\left(S^1\right)$ is defined by the following formula:
\[
\Funitary\left(S^1\right)
=
\coprod_{k=0}^\infty
    \Big(
    \big(
    \coprod_{\{(m_1, \ldots, m_k)\mid m_i> 0\}}
    \Gr(m_1, \ldots, m_k)
    \big)
    \times_{\Sigma_k} \big(S^1\big)^{k}\Big)\Big/\approx.
\]
As we discussed in Section~\ref{section: Funitary}, we think of a point in $\Funitary\left(S^1\right)$ as an unordered collection $\{(E_1, z_1), \ldots , (E_k, z_k)\}$, where $k\ge 0$, $E_1, \ldots, E_k$ are pairwise-orthogonal non-zero finite-dimensional subspaces of $\complexes^\infty$, and $z_1, \ldots, z_k$ are unit complex numbers. The $k=0$ summand has a single point, which is the basepoint. If some of the $z_i$'s are the same, then the corresponding subspaces $E_i$ get merged into their direct sum, and if $z_i=1$ then $(E_i, z_i)$ can be dropped.

The following theorem is well-known.
\begin{theorem} \label{thm:harris}
There is a homeomorphism
\begin{equation}\label{eq: homeomorphism}
\Funitary\left(S^1\right)\xrightarrow{\cong} \U.
\end{equation}
\end{theorem}
\begin{proof}
The map~\eqref{eq: homeomorphism} sends a tuple $\{(E_1, z_1), \ldots , (E_k, z_k)\}$ to the unique unitary transformation of $\complexes^\infty$ that has eigenvalue $z_i$ on the space $E_i$ for all $i=1, \ldots, k$, and eigenvalue $1$ on the orthogonal complement of $E_1\oplus \cdots \oplus E_k$. By the spectral theorem for unitary matrices, the eigenspaces of a unitary matrix form a direct sum decomposition by pairwise orthogonal spaces, and all the eigenvalues of a unitary matrix are unit complex numbers. It follows that the 
map~\eqref{eq: homeomorphism} that we just defined is surjective. It is clear from the definition that it is injective. Standard arguments show that it is bicontinuous. 
\end{proof}
\begin{remark}
The existence of the homeomorphism~\eqref{eq: homeomorphism} is one of the main results of Bruno Harris~\cite{Harris}. See the Theorem on page 451 of that paper. The difference between Harris's version of the homeomorphism and our version stems from the fact that Harris works with a simplicial model of the circle rather than a topological circle. What Harris calls $X_\bullet$ is isomorphic to the simplicial space obtained by applying our $\Gamma$-space $\Funitary$ levelwise to the standard simplicial circle. Since $\Funitary$ clearly commutes with geometric realization, there is a homeomorphism between $|X_\bullet|$ and $\Funitary(S^1)$.
\end{remark}

The space $\Funitary(S^1)$ admits a filtration by subspaces $\filter{m}{\Funitary(S^1)}$. The space $\filter{m}{\Funitary(S^1)}$ consists of elements which admit a representative $\{(E_1, z_1), \ldots , (E_k, z_k)\}$ for which the sum of the dimensions of $E_i$ is at most $m$. Since there is a homeomorphism 
$
\Funitary(S^1)\xrightarrow{\cong} \U,
$
we obtain a corresponding filtration of~$\U$. 
\begin{definition}
Let $\filter{m}{\U}$ be the image of $\filter{m}{\Funitary(S^1)}$ in $\U$.
\end{definition}
It follows immediately from the definitions that $\filter{m}{\U}$ consists of unitary transformations for which the fixed subspace of $\complexes^\infty$ (a.k.a. the eigenspace of $1$) has codimension at most $m$.

Next we recall a well-known description of the subquotients of the filtration of $\U$. Let $\ad_m$ be the adjoint representation of $\U(m)$. It can be described explicitly as the vector space of $m\times m$ complex matrices satisfying $A+A^*=0$, on which $\U(m)$ acts by conjugation. Let $S^{\ad_m}$ be the one-point compactification of $\ad_m$. The following proposition is well-known. We learned it from the paper of H. Miller~\cite{Miller-splitting}, who credits it to Frankel~\cite{Frankel}. A particularly clean description of the homeomorphism is given in Schwede's paper~\cite{Schwede-Stiefel}.

\begin{proposition}\label{proposition: subquotients for U}
For $m\geq 1$ there is a homeomorphism
\[
\LinIsom(\complexes^m, \complexes^\infty)_+\wedge_{\U(m)}S^{\ad_m} \xrightarrow{\cong}\filmod{m}{m-1}\U.
\]
\end{proposition}

\begin{proof}
Following~\cite{Schwede-Stiefel}, we will construct the homeomorphism in two steps. For the first step, consider the map
\[
\mathfrak{c}\colon \ad_m \to \U(m)
\]
defined by 
\[\mathfrak{c}(A)=\left(A-1\right)\left(A+1\right)^{-1}.
\]
This map is known in some places as ``the Cayley transform''. It is well-known that $\mathfrak{c}$ induces a homeomorphism, $\ad_m\xrightarrow{\cong}  \U(m)\setminus\filter{m-1} \U(m)$~\cite[Proposition B.8]{Schwede-Stiefel}\footnote{For reasons of convenience, the formula for $\mathfrak{c}$ in~[loc. cit.] has $A/2$ instead of $A$, but this does not affect it being a homeomorphism.}. Note that $\mathfrak{c}$ is equivariant with respect to the action of $\U(m)$ by conjugation. Because $\mathfrak{c}$ is a homeomorphism, it induces a homeomorphism of one-point compactifications. The one-point compactification of the vector space $\ad_m$ is the sphere $S^{\ad_m}$. The one-point compactification of $\U(m)\setminus\filter{m-1} \U(m)$ is $\U(m)/\filter{m-1} \U(m)$. This follows from the elementary fact that if $X$ is a compact Hausdorff space and $A\subseteq X$ is a closed subset then $X/A$ is the one-point compactification of $X\setminus A$. It follows that $\mathfrak{c}$ induces an $\U(m)$-equivariant homeomorphism of one-point compactifications, which we will also denote by $\mathfrak{c}$,
\[
\mathfrak{c} \colon S^{\ad_m}\xrightarrow{\cong} \U(m)/\filter{m-1} \U(m).
\]
This map induces, in turn, a homeomorphism
\[
\LinIsom(\complexes^m, 
\complexes^\infty)_+\wedge_{\U(m)} S^{\ad_m} \xrightarrow{\cong} \LinIsom(\complexes^m, \complexes^\infty)_+  \wedge_{\U(m)} (\U(m)/\filter{m-1} \U(m))
\]
where $\U(m)$ acts on $\U(m)/\filter{m-1} \U(m)$ by conjugation.

For the second stage, consider the map
\[
\LinIsom(\complexes^m, \complexes^\infty) \times_{\U(m)} \U(m) \to \filter{m}\U.
\]
Here, once again, the action of $\U(m)$ on itself in the domain is by conjugation. The map sends $(\psi, f)$ to the conjugation of $f$ by $\psi$. By~\cite[Proposition B.11]{Schwede-Stiefel}, this map induces a homeomorphism
\[
\LinIsom(\complexes^m, \complexes^\infty)_+ \wedge_{\U(m)} (\U(m)/\filter{m-1} \U(m)) \xrightarrow{\cong} \filmod{m}{m-1}{\U}.
\]
Combining the last two homeomorphisms we obtain the desired result.
\end{proof}

Proposition~\ref{proposition: subquotients for U} defines a sequence of maps, one for each $m$, which we reinterpret as a map of graded spaces after defining the notation below.
In this paper we index graded spaces and $\mathbf{G}$-sequences starting at zero for formal reasons, but we may simply take the zeroth space to be a point.

\begin{definition}\label{def:EU-Sad}
Let $\EU_+$ denote the unitary sequence whose $m^{th}$ space for $m > 0$ is $\LinIsom(\complexes^m, \complexes^\infty)_+$ with action of $\U(m)$ by precomposition, and $*$ for $m=0$. Let $S^{\ad}$ denote the unitary sequence whose $m^{th}$ space is $S^{\ad_m}$ for $m > 0$ and $*$ for $m=0$; the unitary action comes from the conjugation action of $\U(m)$ on $\ad_m$.
Let $\EU_+ \sm S^{\ad}$ denote the levelwise smash product; this is a unitary sequence with the diagonal unitary action.
Let $\EU_+ \wedge_{\U} S^{\ad}$ denote the graded space given by
\[
(\EU_+ \wedge_{\U} S^{\ad})(m) = \LinIsom(\complexes^m, \complexes^\infty)_+ \wedge_{\U(m)} S^{\ad_m} \]
for $m>0$ and $*$ for $m=0$.
\end{definition}
Then Proposition~\ref{proposition: subquotients for U} and Theorem~\ref{thm:harris} give an isomorphism of graded spaces
\begin{equation}\label{eq: sequence isomorphism}
\EU_+ \wedge_{\U} S^{\ad} \xrightarrow{\cong} \quotientspace{}{\U} \xleftarrow{\cong} \quotientspace{}{\Funitary\left(S^1\right)}.
\end{equation}

So far, \eqref{eq: sequence isomorphism} gives an identification of
$\Qcal \Funitary\left(S^1\right)$ as a graded space. Next, we need to identify it as a $\grmonad_\LinIsomOper$-algebra, where $\LinIsomOper$ is the linear isometries operad.
%Moreover, in order to apply Corollary~\ref{cor:strategy}, we will describe a unitary sequence $\EU_+\wedge S^{\ad}$ which is a $\grmonadU_\LinIsomOper$-algebra, such that $(\EU_+\wedge S^{\ad})/U = \EU_+\sm_{\U}S^{\ad} \cong \Qcal \Funitary\left(S^1\right)$ as algebras over $\grmonad_\LinIsomOper$.
The action of $\monad{\LinIsomOper}$ on $\Funitary\left(S^1\right)$ is described in Section~\ref{section: Funitary};
this gives rise to an action of $\grmonad_{\LinIsomOper}$ on $\Qcal \Funitary\left(S^1\right)$.
%Next we will define an action on the left hand side of \eqref{eq: sequence isomorphism}.

There is an action of $\grmonadU_{\LinIsomOper}$ on $S^{\ad}$ which factors through the commutative operad (i.e., the structure map comes from block sum $S^{\ad_{m_1}} \sm \dots \sm S^{\ad_{m_n}}\to S^{\ad_m}$). There is also an action of $\grmonadU_{\LinIsomOper}$ on $\EU_+$ by function composition.
Note that $(\EU_+\sm S^{\ad})/\U = \EU_+\sm_{\U}S^{\ad}$ as graded spaces, and this also defines an action of $\grmonad_{\LinIsomOper}$ on $\EU_+\sm_{\U}S^{\ad}$.

\begin{proposition}\label{proposition: subquotients action}
The homeomorphism
$$ (\EU_+\sm S^{\ad})/\U \cong \EU_+\sm_{\U} S^{\ad}\too{\cong} 
\quotientspace{}{\Funitary\left(S^1\right)}  $$
in~\eqref{eq: sequence isomorphism} respects the action of~$\grmonad_\LinIsomOper$ as defined above.
\end{proposition}
\begin{proof}
Observe that both the homeomorphism
$\filmod{m}{m-1}\Funitary\left(S^1\right) \to \filmod{m}{m-1}\U$ from Theorem~\ref{thm:harris} and
$\LinIsom(\complexes^m, \complexes^\infty)_+  \wedge_{\U(m)} (\U(m)/\filter{m-1} \U(m))\to \filmod{m}{m-1}\U$ from the proof of Proposition~\ref{proposition: subquotients for U} are defined in terms of choosing a subspace along with a unitary transformation on that subspace (which is diagonal for the first case).
More precisely, the
inverse of the composition~\eqref{eq: sequence isomorphism} factors through a homeomorphism
\begin{equation}\label{eq:no-cayley}
\begin{gathered}
(\Qcal \Funitary\left(S^1\right))(m)
= \left(
    \bigsqcup_\attop{\alpha=(\alpha_1, \ldots, \alpha_n)\\ \sum \alpha_i = m}
    \LinIsom(\complexes^{\alpha_1+\cdots+\alpha_n}, \complexes^\infty)/_{\U(\alpha)}
    \times_{\Sigma_n} \big(S^1\big)^{n}
    \right)_\approx
	\\ 
\to \LinIsom(\complexes^m, \complexes^\infty)_+  \wedge_{\U(m)} (\U(m)/\filter{m-1} \U(m))
\end{gathered}
\end{equation}
which sends $(E_1\oplus \dots \oplus E_n, z_1, \dots, z_n)$ to the pair $(\psi, A)$ where $\psi:\complexes^m \to \complexes^\infty$ chooses an orthonormal basis for $E_1\oplus \dots \oplus E_n$ and the matrix $A$ is diagonal on the $z_i$'s.
Applying the inverse of the Cayley transform to $\U(m)/\filter{m-1} \U(m)$ produces the inverse of~\eqref{eq: sequence isomorphism}. Now one can observe that the actions of $\grmonad_{\LinIsomOper}$ defined on both sides agree.
\end{proof}

\section{The subquotients of $\Funitary(S^1)$ II: the simplicial structure} \label{sec:FU(S1)-main}
The goal of this section is to prove the third part of
Theorem~\ref{theorem:main} (equation~\eqref{eq: unitary S^1}), pertaining to the filtered space $\Funitary(S^1)$. The result is presented in this section as Theorem \ref{theorem: unitary-S1}. The proof is similar to the case of $\Funitary(S^0)$ (Theorem~\ref{theorem:unitary}); the main new input
is a certain new construction, which we call {\it local twist} by the adjoint representation. The answer we obtain for $\Funitary(S^1)$ can be described as local twist of the answer we obtained for $\Funitary(S^0)$ in Section~\ref{section: unitary}. 

The local twist functor is defined in Appendix~\ref{sec:transfer-appendix}. Here we will just describe its main properties. Let $\Topstar^{\U(m)}$ be the category of pointed spaces (and by spaces we always mean CGWH spaces), with a right action of $\U(m)$. %Recall that $\ad_m\definedas\ad_{U(m)}$ is the adjoint representation of $U(m)$.
\begin{lemma} \label{lemma: local twist}
There exists a topologically enriched pointed functor 
\[
\twist\colon \Topstar^{\U(m)}\to \Topstar^{\U(m)},\] 
with the following properties:
\begin{enumerate}
    \item For a closed subgroup $H\subset \U(m)$, $\tau(H\backslash \U(m)_+)\cong S^{\ad_H}\wedge_H \U(m)_+$.
    \item \label{morphism} For a morphism $\alpha\colon K\backslash \U(m)\to L\backslash \U(m)$ in $\OrbCat{\U(m)}$, $\twist(\alpha_+)$ is given by the following formula
\begin{align}  \nonumber
\twist(\alpha_+) \colon S^{\ad_K}\wedge_K \U(m)_+ & \to S^{\ad_L}\wedge_L \U(m)_+
\\ \nonumber
\label{eq: Theta}
\left[x\sm g\right] & \mapsto [x * g_\alpha^{-1}\sm g_\alpha g]
\end{align}
where $g_\alpha\in \U(m)$ is any element that satisfies $\alpha(Ke)=Lg_\alpha$. This implies that the self map of $\U(m)$ $u\mapsto g_\alpha ug_{\alpha}^{-1}$ sends $K$ into $L$. The derivative of this map at the identity induces a map $\whatever * g_\alpha^{-1}\colon S^{\ad_K}\to S^{\ad_L}$. The expression $x*g_\alpha^{-1}$ denotes the image of $x$ under this map.
    \item \label{colimits} $\tau$ commutes with Bousfield--Kan homotopy colimits.
\end{enumerate}
\end{lemma}
\begin{proof}
    The functor $\twist$ is a special case (see Notation~\ref{rem:special case}) of the construction $\twist^C$ in Definition~\ref{def:parametrized momsp}. There, the functor $\twist$ is defined for an arbitrary compact Lie group $G$, and the group $G$ is suppressed from the notation.
We note
 that the construction described in Definition~\ref{def:parametrized momsp} is a little different from the construction described in this lemma. Lemma~\ref{lem:restriction to orbits} shows that the two definitions of $\twist(H\backslash \U(m)_+)$ are homeomorphic. An explicit homeomorphism is given in the proof of Lemma~\ref{lem:restriction to orbits}. From this explicit homeomorphism it follows that the descriptions of the map $\twist(\alpha_+)\colon \twist(K\backslash\U(m)_+)\to \twist(L\backslash \U(m)_+)$ given in Appendix~\ref{sec:transfer-appendix} (more precisely, in Remark~\ref{rem:functorial}) and in part~\eqref{morphism} of this lemma agree.   
    
    Finally, Lemma~\ref{lemma: twist preserves hocolim} says that $\twist$ commutes with Bousfield--Kan homotopy colimits. This proves part~\eqref{colimits}. Note that Proposition~\ref{prop:tau_ad} says that $\twist$ is equivalent to the derived topologically enriched left Kan extension of its restriction to $\OrbCat{\U(m)}_*$.
\end{proof}
%We begin by introducing the construction of the local twist of a $G$-space by the adjoint representation (Definition~\ref{def: local twist}), proving that it is functorial, and computing it on orbits (Lemma~\ref{lemma: twist}). We then show that it is equivalent to a homotopy colimit preserving functor defined by a left Kan extension (Proposition~\ref{prop:tau_ad}). Finally, we prove 
Recall that the space $\Decompositions{m}$ is equipped with a preferred structure of a pointed simplicial space with an action of $\U(m)$ (Definition~\ref{def:decompositions}). The main result of this section says that the $m$-th subquotient of the stable rank filtration of $\Funitary(S^1)$ is levelwise simplicially equivalent to $\Sigma^\infty(\twist(\Decompositions{m}))_{\hobased \U(m)}$ (Theorem~\ref{theorem: unitary-S1}).

% required in this case is
% given in Lemma~\ref{lemma: L-ad}. The idea is that the simplicial
% objects relevant to the $\Funitary(S^1)$ case can be described as a functorial
% twist by the adjoint representation of the objects relevant to the
% $\Funitary(S^0)$ case. Lemma~\ref{lemma: twist} introduces this
% twist and proves that it is well-defined and functorial.

The simplicial structure on $\Decompositions{m}$ is homeomorphic in each simplicial degree to a wedge sum of spaces of the form $H\backslash \U(m)_+$ (Definition~\ref{def:decompositions}). We call such a space a ``semi-discrete'' simplicial $\U(m)$-space. 
It is clear that the geometric realization of a semi-discrete simplicial $\U(m)$-space has the structure of a $\U(m)$-CW complex.
%\begin{remark}
%    We conjecture that the converse is true as well. More precisely, that for a general compact Lie group, every $G$-CW complex has a semi-discrete simplicial $G$-structure. Even more, we are tempted to conjecture that there is an equivalence of homotopy theories of $G$-CW complexes and of semi-discrete $G$-simplicial spaces.
%\end{remark}    
\begin{remark}\label{rem: point set level}
Semi-discrete simplicial spaces are convenient for calculating homological, or homotopy colimit-preserving functors. 
In particular, suppose $X$ is (the geometric realization of) a pointed semi-discrete $\U(m)$-simplicial space. Then we can obtain $\twist(X)$, by replacing each copy of $H\backslash \U(m)_+$ with $\twist(H\backslash \U(m)_+)$, which is homeomorphic to $S^{\ad_H}\wedge_H \U(m)_+$, and then extending the face and degeneracy maps using functoriality of $\twist$. It follows from Lemma~\ref{lemma:generalized momsp commute colimits} and Proposition~\ref{prop: commutes with colimits} that $\twist$ commutes with geometric realizations in the same way as one proves that it commutes with Bousfield--Kan homotopy colimits. 
\end{remark}

Analogous to Lemma~\ref{lemma:Bar=L-level}, the next lemma is the main input needed for
Theorem~\ref{theorem: unitary-S1}.
\begin{lemma}\label{lemma: L-ad}
Let $\Comm$ denote the commutative operad and let
$S^{\ad}$ be the unitary sequence from Definition~\ref{def:EU-Sad}.
For each $m$ there is a homeomorphism of $\U(m)$-spaces
\[
\Barr(\Id, \grmonadU_\Comm, S^{\ad})(m)\cong \TwistedDec{m}.
\]
\end{lemma}
%\begin{remark}
%    In the statement of the lemma, we use a point-set level model for $\TwistedDec{m}$, as per Remark~\ref{rem: point set level}. Therefore it makes sense to claim a \emph{homeomorphism} of the two sides.
%\end{remark}
\begin{proof}
Recall that $\grmonadU_\Comm(\whatever) =
\underline{S}^0\circ_{\Ubold}\whatever$ where $\underline{S}^0$ is the
$\Finiso$-sequence $(*, S^0,S^0,\dots)$. Write $\underline{S}^0_U$ for the same sequence viewed as a unitary sequence. 
In the proof of Lemma~\ref{lemma:Bar=L-level} we have
\begin{equation*} ((\underline{S}^0)^{\circ_{\Finiso} p+1} \circ_{\Ubold} \underline{S}^0_U)(m)
\cong \bigvee_{n\geq 1}\{ \underline{n}\onto\underline{k_1}\onto \dots \onto
\underline{k_p}\}^\cong_+\sm_{\Sigma_n} 
\bigvee_\attop{(\alpha_1,\dots,\alpha_n)\\ \sum \alpha_i=m} S^0\sm_{\U(\alpha)} \U(m)_+.
\end{equation*}
Replacing the unitary sequence $\underline{S}^0_U$ with $S^{\ad}$ we have
\begin{multline*}
    ((\underline{S}^0)^{\circ_{\Finiso} p+1} \circ_{\Ubold} S^{\ad})(m)
%\cong \\ \cong \bigvee_{n\geq 1}\left(\bigvee_{[k_1]\onto \dots \onto [k_n]}
%\bigvee_\attop{\alpha = (\alpha_1,\dots,\alpha_{k_1})\\\sum \alpha_i=m} S^{\ad_{\alpha_1}}\sm\ldots\sm S^{\ad_{\alpha_{k_1}}} \sm_{\U(\alpha)} \U(m)_+\right)_{\approx} \cong
\\ \cong \bigvee_{n\geq 1}\{ \underline{n}\onto\underline{k_1}\onto \dots \onto
\underline{k_p}\}^\cong_+\sm_{\Sigma_n} 
\bigvee_\attop{(\alpha_1,\dots,\alpha_n)\\ \sum \alpha_i=m} S^{\ad_{\alpha_1}}\sm
\dots \sm S^{\ad_{\alpha_n}}\sm_{\U(\alpha)} \U(m)_+.
\end{multline*}
We will show this is equivalent to $\twist\left(((\underline{S}^0)^{\circ p+1} \circ_{\Ubold}
\underline{S}^0_U)(m)\right)$.
Note that if $\alpha=(\alpha_1, \ldots, \alpha_n)$ then $\ad_{\alpha_1}\oplus\cdots \oplus \ad_{\alpha_n}$ is canonically isomorphic to the adjoint representation of $\U(\alpha)$.
Thus we have homeomorphisms
\begin{align*}
\bigvee_\attop{(\alpha_1,\dots,\alpha_n)\\\sum \alpha_i=m} S^{\ad_{\alpha_1}}\sm \dots \sm S^{\ad_{\alpha_n}}\sm_{\U(\alpha)} \U(m)_+
& \cong 
\bigvee_\attop{(\alpha_1,\dots,\alpha_n)\\\sum \alpha_i=m} \twist\left(S^0 \sm_{\U(\alpha)} \U(m)_+\right)%^{\tau_{\ad}}
\\ & \cong 
\tau\Big(\bigvee_\attop{(\alpha_1,\dots,\alpha_n)\\\sum \alpha_i=m} S^0 \sm_{\U(\alpha)} \U(m)_+\Big)%^{\tau_{\ad}}
\end{align*}
since the adjoint twist commutes with wedge sums (Lemma~\ref{lemma:generalized momsp commute colimits}).
It is clear that these isomorphisms are $\Sigma_n$-equivariant, where the $\Sigma_n$-action on the left hand side is described explicitly in Example~\ref{ex:kelly-product} and the action on the right hand side is given in Lemma~\ref{lemma: local twist}(2). %It follows from (a very special case of) the formula in Lemma~\ref{lemma: local twist}(2) that these actions agree. 
Thus, we obtain a $\Sigma_n$-equivariant homeomorphism
\begin{multline*}
\{ \underline{n}\onto\underline{k_1}\onto \dots \onto
\underline{k_p}\}^\cong_+\wedge 
\bigvee_\attop{(\alpha_1,\dots,\alpha_n)\\
\sum \alpha_i=m} S^{\ad_{\alpha_1}}\sm
\dots \sm S^{\ad_{\alpha_n}}\sm_{\U(\alpha)} \U(m)_+
\\ \cong \twist\left(
\{ \underline{n}\onto\underline{k_1}\onto \dots \onto
\underline{k_p}\}^\cong_+\wedge 
\Big(\bigvee_\attop{(\alpha_1,\dots,\alpha_n)\\\sum \alpha_i=m} S^0 \sm_{\U(\alpha)} \U(m)_+\Big)\right).
\end{multline*}
It follows from Lemma~\ref{lemma: twist commutes with orbits} that the last homeomorphism induces a homeomorphism
\begin{multline*}
\bigvee_{n\geq 1}\{ \underline{n}\onto\underline{k_1}\onto \dots \onto
\underline{k_p}\}^\cong_+\wedge_{\Sigma_n} 
\bigvee_\attop{(\alpha_1,\dots,\alpha_n)\\
\sum \alpha_i=m} S^{\ad_{\alpha_1}}\sm
\dots \sm S^{\ad_{\alpha_n}}\sm_{\U(\alpha)} \U(m)_+ 
\\ \cong \twist\left(
\bigvee_{n\geq 1}\{ \underline{n}\onto\underline{k_1}\onto \dots \onto
\underline{k_p}\}^\cong_+\wedge_{\Sigma_n} 
\Big(\bigvee_\attop{(\alpha_1,\dots,\alpha_n)\\\sum \alpha_i=m} S^0 \sm_{\U(\alpha)} \U(m)_+\Big)\right)
\end{multline*}
It is, again, clear that this homeomorphism respects the face and degeneracy maps in the bar construction. This finishes the proof that 
$$ ((\underline{S}^0)^{\circ_{\Finiso} p+1} \circ_{\Ubold} S^{\ad})(m)
\cong \twist\left(((\underline{S}^0)^{\circ_{\Finiso} p+1} \circ_{\Ubold} \underline{S}^0_U)(m)\right). $$

The quotient $\Barr(\underline{S}^0, \underline{S}^0, \underline{S}^0_U)\to \Barr(\onetriv_{S^0}, \underline{S}^0, \underline{S}^0_U)$ is given by collapsing the summands with $k_p\neq 1$
(see Lemmas~\ref{lemma:S-bar} and \ref{lemma:Bar=L-level}), and thus by Lemma~\ref{lemma:generalized momsp commute colimits} it is preserved by $\twist$.
Thus the simplicial space $\Barr(\Id, \grmonadU_{\Comm}, S^{\ad})(m)$
is obtained by applying $\twist$ levelwise to
the simplicial space $\Barr(\Id, \grmonadU_\Comm, \underline{S}^0_U)(m)$. The
geometric realization of  $\Barr(\Id, \grmonadU_\Comm, \underline{S}^0_U)(m)$ is
$\Decompositions{m}$ by Corollary~\ref{cor:unitary}, so the geometric
realization of $\Barr(\Id, \grmonadU_\Comm, S^{\ad})(m)$ is $\TwistedDec{m}$.
\end{proof}

Finally, we obtain Theorem~\ref{theorem:main}~\eqref{eq: unitary S^1},
restated below.

\begin{theorem}\label{theorem: unitary-S1}
There is a levelwise simplicial equivalence
\[
\quotientspace{m}{
\Barr\left(\Sigma^{\infty},\monad{\LinIsomOper}, \Funitary(S^1)\right)
}
\simeq \Sigma^\infty (\TwistedDec{m})_{\hobased \U(m)}
\]
for $m\geq 1$.
\end{theorem}

\begin{proof}
By Proposition~\ref{proposition: subquotients action}, we can apply
Corollary~\ref{cor:strategy} with $Y = \EU_+ \sm S^{\ad}$ and $Y'=S^{\ad}$.
%Since the quotient $\EU_+ \sm S^{\ad} \to S^{\ad}$ is a weak equivalence of unitary sequences, 
This gives
\[
\quotientspace{m}{
\Barr\left(\Sigma^{\infty},\monad{\LinIsomOper}, \Funitary(S^1)\right)
} \simeq \Sigma^\infty \Barr(\Id, \grmonadU_\Comm, S^{\ad})(m)_{\hobased \U(m)}
\]
and Lemma~\ref{lemma: L-ad} finishes the proof.
\end{proof}

%%%%%%%%%%%%%%%%%%%%%%%%%%%%%%%%%%%%%%%%%%%%%%%
%%% NEW SECTION 10
%%%%%%%%%%%%%%%%%%%%%%%%%%%%%%%%%%%%%%%%%%%%%%%
\section{Bredon homology of the local twist of $\Decompositions{m}$}\label{sec:vanishing}

By Theorem~\ref{theorem: unitary-S1}, the $m^{th}$ subquotient of the simplicial model of the
stable rank filtration of $\linearization{\Funitary}(S^1)$ is levelwise equivalent to the simplicial
spectrum $\Sigma^\infty(\TwistedDec{m})_{\hobased\U(m)}$. The skeletal spectral sequence of this simplicial spectrum has an $E^2$-term that is isomorphic to the Bredon homology of
$\Decompositions{m}$ with coefficients in a certain coefficient system $\Mad_*$
(Definition~\ref{def: Mad}).
In this section we prove a vanishing result for this Bredon homology, in the style of~\cite{ADL3}.

The main result of~\cite{ADL3} is a vanishing result for the Bredon homology of $\Decompositions{m}$ with coefficients in a coMackey functor. It turns out that the coefficient system $\Mad_*$ does \emph{not} come from a coMackey functor. Rather, it is {\it the covariant part of a Mackey functor} (Remark~\ref{remark: Mackey}), so the
results of~\cite{ADL3} do not apply to it directly.

In this section we prove an analogue of~\cite[Theorem~6.7]{ADL3} for the coefficients
$\Mad_*$ localized at a prime $p$ (Theorem~\ref{theorem: vanishing}). As a consequence, 
%the $E^2$-terms of the skeletal
%spectral sequences for the twisted and the untwisted subquotients agree up to a shift
%(Corollary~\ref{corollary: shift}), 
the Bredon homology groups vanish, except in Bredon degree $k$ when $m=p^k$ (Theorem~\ref{theorem: vanishing} and Corollary~\ref{corollary: skeletal}). This result is crucial for the application in~\cite{AL_Whitehead}. 
The main tool is a twisted version of the Becker--Gottlieb
transfer, which we construct in Appendix~\ref{sec:transfer-appendix}.

Throughout this section $G$ denotes a compact Lie group. As in Section~\ref{sec:FU(S1)-main}, all
$G$-spaces are right $G$-spaces, and $\OrbCat{G}$ is the right orbit category. 

Fix a spectrum $Y$, and define a functor from pointed $G$-spaces to graded abelian groups by the formula
\begin{equation}\label{eq:generalized homology}
X\mapsto \pi_*\left((\Sigma^\infty_G\twist(X) \wedge Y)_{\hobased G}\right).
\end{equation}
This functor defines a generalized reduced homology theory on pointed $G$-CW complexes, since by Lemma~\ref{lemma: twist preserves hocolim} $\twist$ preserves homotopy colimits (at least of $G$-CW-complexes). Restricting this functor to the orbit category of $G$ defines a coefficient system for $G$. We denote this coefficient system by $\Mad_*$. Let us give a formal definition.
\begin{definition}\label{def: Mad}
Let $Y$ be a fixed non-equivariant spectrum. For $t\in\integers$ let $\Mad_t\colon\OrbCat{G}\to\Ab$ be the functor
\[
\Mad_t(H\backslash G)\definedas\pi_t\left(\left(\Sigma^\infty_G\twist\left(H\backslash G_+\right)\wedge Y\right)_{\hobased G}\right)
\cong\pi_t\left(Y \sm S^{\ad_H}_{\hobased H}\right).
\]
%where $\Theta$ is the functor of Lemma~\ref{lemma: twist}. A morphism $\alpha$ acts by the map
%induced by $\twist(\alpha_+)$.
\end{definition}

Since $\twist$ is a continuous functor (Remark~\ref{rem: continuous homotopy functor}), maps in the same path component of
$\map(K\backslash G,L\backslash G)^G$ induce homotopic maps. So $\Mad_t$ factors through the
homotopy category of $\OrbCat{G}$, and it is a homological coefficient system in the sense
of~\cite[Definition~3.1]{ADL3}. For a $G$-space $X$ we denote by $H^G_*(X;\Mad_t)$ the
Bredon homology of $X$ with coefficients in $\Mad_t$ in the sense
of~\cite[Definition~3.2]{ADL3}. For a pointed $G$-space $X$ we denote by
$\widetilde H^G_*(X;\Mad_t)$ the Bredon homology of the pair $(X,*)$. For $G$-CW complexes, Bredon
homology may equivalently be computed by cellular chains~\cite[Remark~3.4]{ADL3},
\cite{Willson}.

Let $H\subseteq G$ be a closed subgroup. The induction functor $\OrbCat{H}\to\OrbCat{G}$, $K\backslash H\mapsto K\backslash H\times_HG\cong K\backslash G$, restricts $\Mad_t$ to a coefficient system $\Mad_t|_H$ for $H$. By definition, $\Mad_t|_H(K\backslash H)=\pi_t((S^{\ad_K}\wedge Y)_{\hobased K})$, so we have the following.

\begin{lemma}\label{lemma: Mad restricts}
For every closed subgroup $H\subseteq G$, the restriction $\Mad_t|_H$ is the coefficient system $\Mad_t$ of the compact Lie group $H$. \qed
\end{lemma}

We will also use the \emph{Borel coefficient system} $\pi^b_t(Y)$ of~\cite{ADL3}, given by
$\pi^b_t(Y)(H\backslash G)=\pi_t((H\backslash G_+\wedge Y)_{\hobased G})\cong\pi_t(Y\wedge BH_+)$.
By~\cite[Proposition~8.5]{ADL3} it satisfies the transfer condition of~\cite{ADL3}
whenever $Y$ is $p$-local.

\begin{remark}[$\Mad_t$ is the covariant part of a Mackey functor]\label{remark: Mackey}
Recall that a \emph{Mackey functor} for $G$ is an additive functor
$\BurnsideCat{G}^{\op}\to\Ab$, i.e. a functor on the orbits $\Sigma^\infty_G H\backslash G_+$ that is
\emph{contravariant} in stable maps, while a \emph{coMackey functor} is an additive functor
$\BurnsideCat{G}\to\Ab$. A coMackey functor restricts along
$\Sigma^\infty_G\colon\ho\OrbCat{G}\to\BurnsideCat{G}$ to a covariant coefficient system. A Mackey functor also can be used to define a covariant coefficient system. This is accomplished through restriction along the \emph{transfer functor}, which we denote by
$\transferfunctor^\infty_G\colon\ho\OrbCat{G}\to\BurnsideCat{G}^{\op}$. The functor $\transferfunctor^\infty_G$ agrees on objects with the functor $\Sigma^\infty_G$, and it sends a $G$-map
$\alpha\colon H\backslash G\to K\backslash G$ to its Becker--Gottlieb transfer
$\tr(\alpha)\colon\Sigma^\infty_GK\backslash G_+\to\Sigma^\infty_GH\backslash G_+$; its functoriality follows
from that of the transfer for fibre bundles~\cite[Chapter~IV]{LMS}.

The coefficient system $\Mad_t$ is of the second kind. Indeed, consider the Mackey functor
\[
\Mcal_t\colon\Sigma^\infty_GH\backslash G_+\longmapsto
\pi_t\Big(\big(F(\Sigma^\infty_GH\backslash G_+,\,S^{\ad_G}\wedge Y)\big)_{\hobased G}\Big),
\]
where $F(\whatever,\whatever)$ is the internal function spectrum of spectra. By
Lemma~\ref{lemma: twisted duality} and Lemma~\ref{lemma: duality on morphisms} there are
natural equivalences
\[
\Sigma^\infty_G\twist(H\backslash G_+)\simeq S^{\ad_G}\wedge\dual(H\backslash G_+),
\]
under which $\Sigma^\infty_G\twist(\alpha)$ corresponds to $S^{\ad_G}\wedge\dual(\tr(\alpha))$. Hence
\[
\Mad_t\cong\Mcal_t\circ\transferfunctor^\infty_G .
\]
In~\cite{ADL3}, vanishing results are proved for Bredon \emph{homology} with coefficients in
coMackey functors, and for Bredon \emph{cohomology} with coefficients in Mackey functors. Here we
need to prove an analogous vanishing result for Bredon homology with coefficients in (the covariant part of) a Mackey functor.

For finite $G$, Spanier--Whitehead duality identifies $\BurnsideCat{G}$ with its opposite, so Mackey
and coMackey functors are equivalent notions, and in any case $S^{\ad_G}=S^0$. For compact Lie
groups of positive dimension there is no such identification. The methods 
of~\cite{ADL3} do not suffice to prove the vanishing result for Bredon homology with coefficients in a Mackey functor. We prove it in Theorem~\ref{theorem: vanishing}. The key new ingredient is an apparently new kind of twisted transfer, defined in Appendix~\ref{sec:transfer-appendix}.
\end{remark}

\subsubsection*{The equivariant Atiyah--Hirzebruch spectral sequence}\label{sec: E2 is Bredon}
Suppose $X$ is a pointed $G$-CW complex. The skeletal filtration on $X$ gives rise to the equivariant Atiyah--Hirzebruch spectral sequence for calculating the generalised homology theory defined in~\eqref{eq:generalized homology}. Its second page has the form
\[
E^2_{s,t}\cong\widetilde H^G_s\big(X;\Mad_t\big)
\]
and it converges to $\pi_{s+t}\left(\big(\Sigma^\infty_G\twist(X)\wedge Y\big)_{\hobased G}\right)$~\cite[Theorem 3.1]{Willson}.

Suppose $X_\bullet$ is a pointed semi-discrete simplicial $G$-space. Then the $E^2$ page of the Atiyah--Hirzebruch spectral sequence for $\realize{X_\bullet}$ can be computed by applying $\Mad_*$ to $X_\bullet$ levelwise and summand-wise, and then taking the homology of the resulting simplicial graded abelian group.
% by Remark~\ref{rem: point set level}. Then the skeletal spectral sequence of the
% simplicial spectrum $[s]\mapsto\big(\Sigma^\infty \twist(X_s)\wedge Y\big)_{\hobased G}$ has
% \[
% E^2_{s,t}\cong\widetilde H^G_s\big(\realize{X_\bullet};\Mad_t\big).
% \]
% The spectral sequence converges to
% $\pi_{s+t}\big(\Sigma^\infty\realize{\twist(X_\bullet)}\wedge Y\big)_{\hobased G}$.
% Similarly, the skeletal spectral sequence of $[s]\mapsto(\Sigma^\infty X_s\wedge Y)_{\hobased G}$ has
% $E^2_{s,t}\cong\widetilde H^G_s(\realize{X_\bullet};\pi^b_t(Y))$.

% \begin{proof}
% In each degree $X_s$ is a wedge of spaces $H\backslash G_+$. A face or degeneracy map sends each
% wedge summand either to the base point or, by a $G$-map, to a single wedge summand. In particular
% the degenerate part of $X_s$ is a sub-wedge. Since $\twist$ and $(\whatever)_{\hobased G}$ commute with
% wedges, the normalized $E^1$-term is
% \[
% E^1_{s,t}=\bigoplus\Mad_t(H\backslash G),
% \]
% the sum over the non-degenerate, non-base-point summands $H\backslash G_+$ of $X_s$. The
% differential $d^1$ is the alternating sum of the maps induced by the face maps. This is the
% normalized simplicial chain complex of $X_\bullet$ with coefficients in $\Mad_t$. It is also the
% reduced cellular Bredon chain complex of the $G$-CW complex $\realize{X_\bullet}$, whose $s$-cells
% are the non-degenerate summands of $X_s$ times $D^s$. Its homology is therefore
% $\widetilde H^G_*(\realize{X_\bullet};\Mad_t)$. The untwisted case is the same argument with $\Theta$
% replaced by the identity.
% \end{proof}

\begin{example}\label{example: Dec E2}
Let $G=\U(m)$ and $X_\bullet=\Decompositions{m}$. By Theorems~\ref{theorem:unitary}
and~\ref{theorem: unitary-S1}, the $E^2$-terms of the skeletal spectral sequences of the simplicial
spectra
\[
Y\wedge\quotientspace{m}{\Barr\left(\Sigma^{\infty},\monad{\LinIsomOper},\Funitary(S^0)\right)}
\quad\text{and}\quad
Y\wedge\quotientspace{m}{\Barr\left(\Sigma^{\infty},\monad{\LinIsomOper},\Funitary(S^1)\right)}
\]
are $\widetilde H^{\U(m)}_s(\realize{\Decompositions{m}};\pi^b_t(Y))$ and
$\widetilde H^{\U(m)}_s(\realize{\Decompositions{m}};\Mad_t)$ respectively.
\end{example}

Next, we recall some terminology from~\cite{ADL3}. Let $\Acal_G$ denote the collection of $p$-toral
subgroups of $G$. For a $G$-space $X$ there is a natural map $X_{\Acal_G}\to X$, where
$X_{\Acal_G}$ is the approximation of $X$ by $p$-toral orbits~\cite[Definition~2.10]{ADL3}. We recall the following definition from~\cite{ADL3}.
\begin{definition}[\cite{ADL3}, Definition 4.2]
A group $G$ has the \emph{$p$-toral approximation property} for a coefficient system $M$ if
$X_{\Acal_G}\to X$ induces an isomorphism on $H^G_*(\whatever;M)$ for every $G$-CW complex
$X$.
\end{definition}
In~\cite[Theorem 5.1]{ADL3} it is proved that every compact Lie group has the $p$-toral approximation property for a coefficient system that comes from a coMackey functor that satisfies a certain {\it transfer condition}. We need to generalize this result to the coefficient system $\Mad_t$ that comes from the covariant part of a Mackey functor, rather than from a coMackey functor. For this purpose we introduce a generalized transfer condition.
\begin{definition}\label{def:generalized transfer condition}
Let $P\subseteq G$ be a maximal $p$-toral subgroup. A coefficient system $M$ for $G$ satisfies the
\emph{generalized transfer condition} if, for every $G$-CW complex $X$, there are homomorphisms
$T_*\colon H^G_*(X;M)\to H^G_*(P\backslash G\times X;M)$, natural in $X$, such that $\mathrm{pr}_*\circ T_*$
is an isomorphism.
\end{definition}
In Corollary~\ref{corollary: twisted transfer condition} we prove that $\Mad_t$ satisfies the generalized transfer condition when $Y$ is $p$-local. 
The following theorem gives a straightforward generalization of two results in~\cite{ADL3}.
\begin{theorem}\label{theorem: p-toral approximation}
Suppose $G$ is a compact Lie group and $M$ is a coefficient system for $G$ with the property that for every closed $K\subset G$, $M|_K$ satisfies the generalized transfer condition for $K$. Then the following holds:
\begin{enumerate}
\item \label{Theorem 5.1} $G$ has the $p$-toral approximation property for $M$.
\item \label{Proposition 5.2} Assume additionally that $M$ takes values in $p$-local abelian groups. Let $f\colon X\to X'$ be a map of $G$-CW complexes. Suppose that for every $p$-toral subgroup
$H\subseteq G$ the spaces $X^H$ and $X'^H$ are homologically of finite type, and that $f^H$ induces
an isomorphism in mod $p$ homology. Then $f$ induces an isomorphism on $H^G_*(\whatever;M)$.
\end{enumerate}
\end{theorem}
\begin{proof}
Part~\eqref{Theorem 5.1} is a generalization of~\cite[Theorem~5.1]{ADL3}, and part~\eqref{Proposition 5.2} is a generalization of~\cite[Proposition~5.2]{ADL3}. The difference is that in~\cite{ADL3} the results are stated for coMackey functors. The proofs in~\cite{ADL3} use only the transfer condition and nothing else about coMackey functors. Thus the proofs in~\cite{ADL3} apply almost verbatim here.
\end{proof}

We now prove the main result of this section: a vanishing result for the Bredon homology of $\Decompositions{m}$ with coefficients in $\Mad_t$. It is an analogue of~\cite[Theorem~6.7]{ADL3}. Recall that
$\realize{\Decompositions{m}}\cong\realize{\PropDecPos_m}^\diamond$ (Lemma~\ref{lemma:suspension}). The space
$\realize{\PropDecPos_m}$ is the space denoted $L_m$ in~\cite{ADL3}.

Let $p$ be a prime and $k\ge1$. Let $\Gamma_k\subseteq\Upk$ be the projective elementary abelian
subgroup of~\cite[Section~6]{ADL3}, namely the extension of the centre $S^1\subseteq\Upk$ by
$(\field_p)^{2k}$ that acts irreducibly on $\complexes^{p^k}$. Let $N(\Gamma_k)$ be its normaliser,
so that $N(\Gamma_k)/\Gamma_k\cong\Sp_k(\field_p)$. Let $\Tits{k}$ be the Tits building of
$\Sp_k(\field_p)$, regarded as an $N(\Gamma_k)$-space via this quotient. Let
\[
\phi_k\colon\Tits{k}^\diamond\wedge_{N(\Gamma_k)}\Upk_+\longrightarrow
\realize{\Decompositions{p^k}}
\]
be the map of~\cite[(6.8)]{ADL3} (see also~\cite[Theorem~1]{Arone-Topology}),
written for right actions.

\begin{theorem}\label{theorem: vanishing}
Suppose that the spectrum $Y$ that goes into the definition of $\Mad_t$ is $p$-local.
\begin{enumerate}
\item \label{non prime power} If $m$ is not a power of $p$, then $\realize{\PropDecPos_m}\to *$ induces an isomorphism on
$H^{\U(m)}_*(\whatever;\Mad_t)$. Equivalently, $\widetilde H^{\U(m)}_*(\realize{\Decompositions{m}};\Mad_t)=0$.
\item \label{prime power} If $m=p^k$, then $\phi_k$ induces an isomorphism on $\widetilde H^{\Upk}_*(\whatever;\Mad_t)$.
\item \label{vanishing for prime power} If $m=p^k$ then $\widetilde H^{\U(m)}_i(\realize{\Decompositions{m}};\Mad_t)=0$ for all $i\ne k$.
\end{enumerate}
\end{theorem}
\begin{proof}
    Parts~\eqref{non prime power} and~\eqref{prime power} are a direct analogue of~\cite[Theorem 6.7]{ADL3}, and the proof given in [loc. cit.] carries over essentially word for word. One just needs to replace ``Proposition 5.2'' in [loc. cit.] with ``Theorem~\ref{theorem: p-toral approximation}\eqref{Proposition 5.2}''. Furthermore, one needs to note that $\Mad_t$ satisfies the hypothesis of Theorem~\ref{theorem: p-toral approximation}\eqref{Proposition 5.2}: it takes values in $p$-local groups because $Y$  is $p$-local, and it satisfies the generalized transfer condition by Corollary~\ref{corollary: twisted transfer condition}.

    Part~\eqref{vanishing for prime power} is analogous to~\cite[Proposition 9.6]{ADL3}. It follows from Part~\eqref{prime power} that it is enough to prove that 
    \[
    \widetilde H^{N(\Gamma_k)}_i\left(\Tits{k}^\diamond;\Mad_t|_{N(\Gamma_k)}\right)=0
    \]
    for all $i\ne k$. The group $N(\Gamma_k)$ is a central extension of a finite group by the circle group. Therefore the adjoint representation of $N(\Gamma_k)$ is $\reals^1$ with the trivial action. The same holds for every subgroup of $N(\Gamma_k)$ that contains the central circle. The central circle acts trivially on $\Tits{k}^\diamond$, thus for every isotropy group of $\Tits{k}^\diamond$ the adjoint representation is $\reals^1$ with the trivial action. It follows in turn (see~\cite[Lemma 3.5]{ADL3}) that the Bredon homology of $\Tits{k}^\diamond$ with coefficients in $\Mad_t|_{N(\Gamma_k)}$ is isomorphic to the Bredon homology with coefficients in the coMackey functor $\overline{\pi}^b_t(\Sigma Y)$, as defined in~\cite[Definition 8.2]{ADL3}. With this identification, the required statement literally
    follows from~\cite[Proposition 9.6]{ADL3}.
\end{proof}

\begin{corollary}\label{corollary: skeletal}
Let $\hh_*$ be a homology theory represented by a $p$-local spectrum $Y$. In the skeletal spectral
sequence of the simplicial spectrum
$Y\wedge\quotientspace{m}{\Barr(\Sigma^{\infty},\monad{\LinIsomOper},\Funitary(S^1))}$ we have
$E^2_{s,t}=0$ unless $m=p^s$. In particular:
\begin{itemize}
\item if $m$ is not a power of $p$, then $E^2=0$;
\item if $m=p^k$, then $E^2$ is concentrated in the column $s=k$. Hence the spectral sequence
collapses at $E^2$, and $\hh_{k+t}\realize{\quotientspace{m}{\Barr(\Sigma^{\infty},\monad{\LinIsomOper},
\Funitary(S^1))}}\cong E^2_{k,t}$.
\end{itemize}
\end{corollary}
\begin{proof}
By Example~\ref{example: Dec E2}, $E^2_{s,t}\cong\widetilde H^{\U(m)}_s(\realize{\Decompositions{m}};\Mad_t)$,
so the statements about $E^2$ follow from Theorem~\ref{theorem: vanishing}. %The simplicial space $\Decompositions{m}$ has finitely many non-degenerate orbits, so the spectral sequence converges.
\end{proof}

%\begin{remark}\label{remark: E2 shift}
%By Example~\ref{example: Dec E2}, Corollary~\ref{corollary: shift} says the following. For $p$-local $Y$, the $E^2$-term of the skeletal spectral sequence of
%\[
%Y\wedge\quotientspace{m}{\Barr(\Sigma^{\infty},\monad{\LinIsomOper},\Funitary(S^1))}
%\]
%is isomorphic to that of $Y\wedge\quotientspace{m}{\Barr(\Sigma^{\infty},\monad{\LinIsomOper},\Funitary(S^0))}$, shifted by one in the internal degree. This is an $E^2$-level counterpart of the equivalence~\eqref{eq: twist}. We do not claim that the isomorphism is induced by a map of spectral sequences.
%\end{remark}
\appendix \section{Monad morphisms and bar complexes} \label{sec:appendix}
\renewcommand{\Fbar}{\bar{F}}
\renewcommand{\Tbar}{\bar{T}}
\renewcommand{\dbar}{\bar{d}}

In this section we give a general framework for maps between monadic bar
constructions. The main application is Proposition~\ref{proposition: pass to quotients}.

\begin{definition}[\cite{Street}] \label{def:monad-morphism}
Let $(T, \eta, \mu)$ and $(\Tbar, \etabar, \mubar)$ be monads on categories $\Ccal$ and
$\bar{\Ccal}$, respectively. A \emph{monad morphism} (also called a monad functor) from $T$ to
$\Tbar$ consists of a functor $Q: \Ccal\to \bar{\Ccal}$ and a natural transformation $\phi:
\Tbar Q \Rightarrow Q T$ such that the following diagrams commute.
\begin{equation}\label{eq:monad-morphism} \xymatrix@R=10pt{
 & \Tbar Q\ar@{=>}[dd]^-\phi
\\Q\ar@{=>}[ru]^-{\etabar Q}\ar@{=>}[rd]_-{Q \eta}
\\ & Q T
}\hspace{50pt}
\xymatrix@R=10pt{
& \Tbar Q T \ar@{=>}[r]^-{\phi T} & Q TT\ar@{=>}[dd]^-{Q\mu}
\\\Tbar^2 Q\ar@{=>}[ru]^-{\Tbar\phi}\ar@{=>}[rd]_-{\mubar Q}
\\ & \Tbar Q\ar@{=>}[r]_-\phi & Q T.
} \end{equation}
\end{definition}

\begin{remark}
If $\phi$ is an objectwise isomorphism, then there is a natural transformation
$\psi\definedas \phi^{-1}:QT \Rightarrow \Tbar Q$ satisfying
\begin{equation}\label{eq:backwards-monad-morphism} \xymatrix@R=10pt{
 & \Tbar Q
\\Q\ar@{=>}[ru]^-{\etabar Q}\ar@{=>}[rd]_-{Q \eta}
\\ & Q T\ar@{=>}[uu]^-\psi
}\hspace{50pt}
\xymatrix@R=10pt{
& \Tbar QT\ar@{=>}[r]^-{\Tbar\psi} & \Tbar^2 Q\ar@{=>}[dd]^-{\mubar Q}
\\QTT\ar@{=>}[ru]^-{\psi T}\ar@{=>}[rd]_-{Q\mu}
\\ & QT\ar@{=>}[r]_-\psi & \Tbar Q.
} \end{equation}
\end{remark}

Zaganidis~\cite{zaganidis} shows that a monad morphism as above gives rise to a
morphism of bar complexes $\Barr(\Tbar, \Tbar, Q Z)\to \Barr(QT, T, Z)$ for a $T$-algebra $Z$.
In Section \ref{sec:grmonad}, we need a generalization of this setup where
$\Barr(T,T,Z)$ is replaced by $\Barr(F, T, Z)$ where $F$ is a right $T$-module,
as defined below.

\begin{definition}\label{def:right-module}
Let $(T,\eta,\mu)$ be a monad on a category $\Ccal$. A right $T$-module
consists of a functor $F:\Ccal\to \Dcal$ and a natural transformation $\lambda:
FT\Rightarrow F$ such that the following diagrams commute.
\begin{equation}\label{eq:monad-module} \xymatrix{
FTT\ar@{=>}[r]^-{F\mu}\ar@{=>}[d]_-{\lambda T} & FT\ar@{=>}[d]^-\lambda
\\FT\ar@{=>}[r]_-\lambda & F
}\hspace{50pt} \xymatrix{
F\ar@{=>}[r]^-{F\eta}\ar@{=}[rd] & FT\ar@{=>}[d]^-\lambda
\\ & F
}
\end{equation}
\end{definition}

\begin{proposition}\label{prop:category-theory}
Let $(T,\eta,\mu)$ and $(\Tbar,\etabar,\mubar)$ be monads on $\Ccal$ and $\bar{\Ccal}$,
respectively, and let $Q$ be a monad morphism from $T$ to $\Tbar$ such that
$\phi:\Tbar Q\Rightarrow QT$ is a natural isomorphism.
Let $F:\Ccal\to \Dcal$ be a right $T$-module, let $\Fbar:\bar{\Ccal}\to \bar{\Dcal}$ be a right
$\Tbar$-module, and let $Q':\Dcal \to \bar{\Dcal}$ be a functor with a natural
transformation $\nu:Q'F\Rightarrow \Fbar Q$ making the following diagram
commute.
\begin{equation}\label{eq:nu-diagram} \xymatrix{
Q'FT\ar@{=>}[r]^-{\nu T}\ar@{=>}[d]_-{Q'\lambda} & \Fbar
QT\ar@{=>}[r]^-{\Fbar\phi^{-1}} &
\Fbar\Tbar Q\ar@{=>}[ld]^-{\lambdabar Q}
\\Q'F\ar@{=>}[r]^-\nu & \Fbar Q
}\end{equation}
Then given a $T$-algebra $Z$, $QZ$ is a $\Tbar$-algebra and $\nu$ and $\phi^{-1}$ induce a morphism of bar complexes
$$ \Barr(Q'F,T,Z) \to \Barr(\Fbar,\Tbar,QZ). $$
\end{proposition}

\begin{proof}
We adapt the proof in~\cite[Proposition 4.2.2]{zaganidis}.
Define the $\Tbar$-algebra structure on $QZ$ by
$\Tbar QZ \too{\phi} QT Z \too{Q\alpha} QZ$ where $\alpha$ is the
$T$-action on $Z$.
Checking the $\Tbar$-algebra axioms is straightforward.
Throughout, let $\psi \definedas \phi^{-1}$.

The diagram below is an illustration of the different simplicial objects that
appear in the proof; degeneracies are omitted for visual clarity.
The precise way in which it commutes is discussed below, but
the idea is that the horizontal arrows, which come from $\psi$ and
$\nu$, give a map
from the simplicial object in the left column to the one on the right diagonal.
$$ \xymatrix{
Q'F T^3 Z \ar@<-0.9ex>[d]\ar@<-0.3ex>[d]\ar@<0.3ex>[d]\ar@<0.9ex>[d]\ar[r]^-{\nu}
 & \Fbar Q T^3 Z \ar@<-0.9ex>[d]\ar@<-0.3ex>[d]\ar@<0.3ex>[d]\ar@<0.9ex>[d]\ar[r]^-{\psi}_-{\cong}
 & \Fbar \Tbar Q T^2 Z \ar@<-0.7ex>[d]\ar[d]\ar@<0.7ex>[d]\ar[r]^-\psi_-\cong\ar@<-0.5ex>[ld]\ar@<0.5ex>[ld]
 & \Fbar \Tbar^2 Q T Z\ar@<-0.5ex>[d]\ar@<0.5ex>[d]\ar@<-0.7ex>[ld]\ar[ld]\ar@<0.7ex>[ld]\ar[r]^-\psi_-\cong
 & \Fbar\Tbar^3 QZ\ar@<-0.9ex>[ld]\ar@<-0.3ex>[ld]\ar@<0.3ex>[ld]\ar@<0.9ex>[ld]
\\ Q' F T^2 Z \ar@<-0.7ex>[d]\ar[d]\ar@<0.7ex>[d]\ar[r]^-{\nu}
 & \Fbar Q T^2 Z\ar@<-0.7ex>[d]\ar[d]\ar@<0.7ex>[d]\ar[r]^-\psi_-\cong
 & \Fbar \Tbar QT Z \ar@<-0.5ex>[d]\ar@<0.5ex>[d]\ar[r]^-\psi_-\cong\ar@<-0.5ex>[ld]\ar@<0.5ex>[ld]
 & \Fbar \Tbar^2 Q Z\ar@<-0.7ex>[ld]\ar[ld]\ar@<0.7ex>[ld]
\\ Q' F T Z\ar@<-0.5ex>[d]\ar@<0.5ex>[d]\ar[r]^-
\nu
 & \Fbar Q T Z \ar@<-0.5ex>[d]\ar@<0.5ex>[d]\ar[r]^-\psi_-\cong
 & \Fbar \Tbar Q Z\ar@<-0.5ex>[ld]\ar@<0.5ex>[ld]
\\ Q' F Z\ar[r]^-\nu
 & \Fbar Q Z & 
}$$
The simplicial objects on the intermediate diagonals are $\Barr(\Fbar,
\Tbar, QT^k Z)$ for each $k$, where the $\Tbar$-algebra structure on $QT^k Z$
comes from the $T$-algebra structure on $T^kZ$.
The simplicial objects which appear on the
intermediate columns are $\Barr(\Fbar \Tbar^j Q, T, Z)$, where the right
$T$-action comes from $\bar{T}QT \to \bar{T}^2 Q \too{\bar{\mu}} \bar{T}Q$ in
the case $j > 0$ and $\bar{F}QT \too{\psi} \bar{F}\bar{T}Q \too{\bar{\lambda}}
\bar{F}Q$ in the case $j=0$.
We fix a convention where $d_i$ denotes a face map in a vertical simplicial
object and $\dbar_i$ denotes a face map in a diagonal simplicial object.
Moreover, face maps are indexed from the right: $d_0: T^k Z \to T^{k-1}Z$
comes from the action $T Z \to Z$.

We have diagrams
$$ \xymatrix@C=10pt{
\Fbar \Tbar^j Q T^k Z\ar[r]^-{\psi}\ar[d]^-{d_i} & \Fbar \Tbar^{j+1}Q T^{k-1} Z\ar[d]^{d_i}
\\\Fbar \Tbar^j Q T^{k-1}Z\ar[r] & \Fbar \Tbar^{j+1}Q T^{k-2}Z
}\hspace{20pt}
\xymatrix@C=10pt{
\Fbar \Tbar^{j-1} Q T^k Z \ar[r]^-{\psi}\ar[d]_-{\dbar_{i-1}}
 & \Fbar \Tbar^{j}Q T^{k-1}Z\ar[d]_-{\dbar_i}
\\\Fbar \Tbar^{j-2}Q T^kZ\ar[r]
 & \Fbar \Tbar^{j-1} Q T^{k-1}Z
} $$
which commute for $0\leq i\leq k-2$ on the left and $2\leq i\leq j$ on the
right by naturality. The diagram on the right also commutes for $i=1$ because of the pentagon
in \eqref{eq:backwards-monad-morphism}.

%For $k\geq 2$, $j\geq 0$,
%there are also commutative diagrams
%$$ \xymatrix{
%\Fbar \Tbar^j Q T^k Z \ar[r]^-{\psi}\ar[d]_-{d_{k-1}}
% & \Fbar \Tbar^{j+1}Q T^{k-1}Z\ar[ld]^-{\dbar_0}
%\\\Fbar \Tbar^j Q T^{k-1}Z
%}$$
%by the definition of the left action of $\Tbar$ on $QT^{k-1}Z$.

For $0\leq i\leq n-1$, the required compatibility of $d_i$ with the appropriate
iterate of $\psi$ is given by the following diagram.
$$ \scalebox{0.9}{\xymatrix@C=20pt{
Q' F T^n Z\ar[r]^-\nu\ar[d]^-{d_i}
& \Fbar Q T^n Z \ar[d]^-{d_i}\ar[r]^-{\psi^{n-i-1}}
& \Fbar \Tbar^{n-i-1}Q T^{i+1}Z\ar[d]^-{d_i}\ar[r]^-{\psi}
& \Fbar \Tbar^{n-i}Q T^i Z\ar[ld]_-{\dbar_0}\ar[r]^-{\psi^i}
& \Fbar \Tbar^n Q Z\ar[ld]^-{\dbar_i}
\\Q' F T^{n-1}Z\ar[r]^-\nu
& \Fbar Q T^{n-1}Z\ar[r]^-{\psi^{n-i-1}}
& \Fbar \Tbar^{n-i-1}Q T^i Z\ar[r]^-{\psi^i}
& \Fbar \Tbar^{n-1}Q Z
}}$$
The first square commutes because of naturality, the triangle comes from the
definition of $\dbar_0$, and the other components appear above.

For the $i=n$ case, we need a different diagram:
$$ \xymatrix{
Q' F T^n Z\ar[d]^-{d_n}\ar[r]^-\nu
 & \Fbar Q T^n Z\ar[r]^-{\psi}
 & \Fbar \Tbar Q T^{n-1} Z\ar[r]^-{\psi^{n-1}}\ar[ld]_-{\dbar_1}
 & \Fbar \Tbar^n Q Z\ar[ld]_-{\dbar_n}
\\Q' F T^{n-1}Z\ar[r]^-\nu 
 & \Fbar Q T^{n-1}Z \ar[r]^-{\psi^{n-1}}
 & \Fbar \Tbar^{n-1}Q Z
}$$
The pentagon commutes because of \eqref{eq:nu-diagram}
and the parallelogram is as above.
This shows that there is a map on the simplicial levels of $\Barr(Q'F,
T, Z)\to \Barr(\Fbar, \Tbar, Q Z)$ which respects the face maps.

Finally, we check compatibility with the degeneracies.
$$ \scalebox{0.9}{\xymatrix@C=20pt{
Q' F T^n Z\ar[r]^-\nu
& \Fbar Q T^n Z \ar[r]^-{\psi^{n-i-1}}
& \Fbar \Tbar^{n-i-1}Q T^{i+1}Z\ar[r]^-{\psi}
& \Fbar \Tbar^{n-i}Q T^i Z\ar[r]^-{\psi^i}
& \Fbar \Tbar^n Q Z
\\Q' F T^{n-1}Z\ar[r]^-\nu\ar[u]^-{s_i}
& \Fbar Q T^{n-1}Z\ar[r]^-{\psi^{n-i-1}}\ar[u]^-{s_i}
& \Fbar \Tbar^{n-i-1}Q T^i Z\ar[r]^-{\psi^i}\ar[u]^-{s_i}\ar[ru]^-{\sbar_0}
& \Fbar \Tbar^{n-1}Q Z\ar[ru]_-{\sbar_i}
}}$$
The triangle commutes by \eqref{eq:backwards-monad-morphism}, and the other
squares commute by naturality.
\end{proof}

While our desired application has the setup of
Proposition~\ref{prop:category-theory},
we get for free a similar statement that aligns better with the definitions in
the literature.
\begin{corollary}
Let $Q$ be a monad morphism from $(T,\eta,\mu)$ to $(\Tbar,\etabar,\mubar)$, let
$F:\Ccal\to \Dcal$ and $\Fbar:\bar{\Ccal}\to \bar{\Dcal}$ be right modules over $T$ and $\Tbar$,
respectively, and let $Z\in \ob(\Ccal)$ be a $T$-algebra.
Furthermore, suppose $Q':\Dcal\to \bar{\Dcal}$ is a functor with a natural
transformation $\bar{\nu}:\Fbar Q\Rightarrow Q'F$ such that the following diagram
commutes.
$$ \xymatrix{
\Fbar\Tbar Q\ar@{=>}[d]_-{\lambdabar Q}\ar@{=>}[r]^-{\Fbar\phi}
& \Fbar QT\ar@{=>}[r]^{\bar{\nu}T}
& Q'FT\ar@{=>}[ld]^-{Q'\lambda}
\\\Fbar Q\ar@{=>}[r]^-{\bar{\nu}} & Q'F
}$$
Then $QZ$ is a $\Tbar$-algebra and there is a morphism of bar complexes
$$ \Barr(\Fbar, \Tbar, QZ) \to \Barr(Q'F, T, Z) . $$
\end{corollary}
\begin{proof}
Reverse the horizontal arrows in the simplicial diagram in the proof of
Proposition~\ref{prop:category-theory}.
\end{proof}

%%%%%%%%%%%%%%%%%%%%%%%%%%%%%%%%%%%%%%%%%%%%%%%
%%% NEW APPENDIX B
%%%%%%%%%%%%%%%%%%%%%%%%%%%%%%%%%%%%%%%%%%%%%%%
\section{A twisted Becker--Gottlieb transfer}\label{sec:transfer-appendix}

Let $G$ be a fixed compact Lie group. In this appendix we introduce the local twist functor $\twist$ from the category $\Topstar^G$ to itself. This functor plays an important role in Sections~\ref{sec:FU(S1)-main} and~\ref{sec:vanishing}. In this section we also construct the twisted transfer used in Section~\ref{sec:vanishing}. We then prove
that the coefficient systems $\Mad_t$ of Definition~\ref{def: Mad} satisfy the generalized transfer
condition of Definition~\ref{def:generalized transfer condition}
(Corollary~\ref{corollary: twisted transfer condition}). 

The ``twisted transfer map'' is a stable $G$-map $T_X\colon\Sigma^\infty_G\twist(X_+)\to \Sigma^\infty_G\twist((X\times Q\backslash G)_+)$, such that the following composition is multiplication by the equivariant Euler characteristic of $Q\backslash G$:
\[
\Sigma^\infty_G\twist(X_+)\xrightarrow{T_X} \Sigma^\infty_G\twist(X\times Q\backslash G_+)\xrightarrow{\mathrm{pr}}\Sigma^\infty_G\twist(X_+).
\]
The map $T_X$ induces a homomorphism $T_*$ on Bredon homology with coefficients in $\Mad_t$. Proving this takes some work, but then it follows quite readily that this Bredon homology satisfies a suitable version of the transfer condition.
%While showing the composition is the identity is simple once the machinery has been set up, it is nontrivial to show that $T_X$ induces a map on $E^2$-terms at all: the spectral sequence comes from applying a composition $h\circ \tau$ to a cellular filtration, whereas $T_X$ is already a map $\Sigma^\infty_G \tau(X_+)\to \Sigma^\infty_G \tau((X\times (Q\backslash G))_+)$ which does not come from a map $X_+\to (X\times (Q\backslash G))_+$.

In Section~\ref{sec:tau} we construct the local twist $\twist$ and show that it commutes with Bousfield--Kan homotopy colimits. In Section~\ref{sec:AH-filtration} we study a twisted cellular filtration which is used to obtain the  homomorphism $T_*$. In Section~\ref{sec:transfer} we construct $T_X$. In Section~\ref{sec:B-conclusion} we put these pieces together and prove Theorem~\ref{theorem: retraction} and Corollary~\ref{corollary: twisted transfer condition}.

Throughout the appendix,
$G$-spaces are right $G$-spaces. We remind the reader that $\ad_G$ denotes the adjoint representation of $G$. If $H\subset G$, we identify $\ad_H$ with a subspace of $\ad_G$. Once and for all, fix a $G$-invariant inner product on $\ad_G$.

We will use the following convention: the conjugation $x\mapsto g^{-1}xg$ induces a homomorphism $\whatever*g\colon\ad_G\to \ad_G$. Given a $\xi\in \ad_G$, we denote by $\xi*g$ the image of $\xi$ under this homomorphism. More generally, if $H, K\subset G$ and $g^{-1}Hg\subset K$, and $\xi\in \ad_H$, we may consider $\xi*g$ as an element of $\ad_K$. 
%We use the local twist of Definition~\ref{def: local twist}. For an unpointed compact $G$-space $X$ we have $\twist(X_+)=\momsp(X)^+$. We fix an inner product on $\ad_G$ that is invariant under the adjoint action.

%When we invoke results on genuine equivariant stable homotopy theory, for which we use~\cite{LMS}, we tacitly turn right actions into left actions via $g\cdot x\definedas xg^{-1}$.

\subsection{The local twist by adjoint representation} \label{sec:tau}
We begin by introducing a rather general version of the local twist construction. A special case of the construction is used in Sections~\ref{sec:FU(S1)-main} and~\ref{sec:vanishing}. The general version will be needed in this appendix.

In Lemma~\ref{lemma: local twist} we need a functor $\twist\colon
\Topstar^{G}\to \Topstar^{G}$ with the property that for every closed subgroup $Q\subset G$, 
$\twist(Q\backslash G_+) \cong S^{\ad_Q}\wedge_Q G_+$. The latter space is the Thom space of the vector bundle $\ad_Q\times_Q G\to Q\backslash G$. We denote the space $\ad_Q\times_Q G$ by $\momsp(Q\backslash G)$. This space has the following alternative description:
$$ \momsp(Q\backslash G) = \{ (\xi, Qg)\in \ad_G \x Q\backslash G \mid \xi \in
\ad_{g^{-1} Q g} \} \subseteq \ad_G \x Q\backslash G. $$
Note that for every $g\in G$, the group $g^{-1} Qg$ is the stabilizer of $Qg$. The definition of $\momsp$ generalises as follows. Let $X$ be a $G$-space. Then
\begin{equation} \label{eq:A(X)}
\momsp(X) \definedas \{ (\xi, x)\in \ad_G \x X \mid \xi \in
\ad_{G_x} \} \subseteq \ad_G \x X .
\end{equation} 
We will use the functor $\momsp$ to define the functor $\twist$. 
%The construction used in Sections~\ref{sec:FU(S1)-main} and \ref{sec:vanishing} is $\twist$ in Notation~\ref{rem:special case}, which can be viewed as a Thom space of $\momsp$.
In fact, we will need to define a more general version of $\momsp$ and $\twist$. 
The more general version will be used to define a
transfer map $S^V\wedge\twist(X_+)\to S^V\wedge\twist((X \times Q\backslash G)_+)$.
\begin{definition}\label{def:parametrized momsp}
   Let $\Dcal$ be a fixed compact $G$-space, and let $C\subseteq\ad_G\times \Dcal$ be a $G$-invariant closed subset. Given an $m\in \Dcal$ we denote by $C(m)$ the preimage of $m$ under the map $C\to \Dcal$. Let $X$ be an arbitrary $G$-space. We define
\[
\momsp^C(X)\definedas\{(\xi,x,m)\in\ad_G\times X\times\Dcal\mid\xi\in\ad_{G_x}\cap C(m)\}.
\]
Similarly, let \[\momsplus^C(X)\definedas\{(\xi,x,m)\in S^{\ad_G}\times X\times\Dcal\mid\xi\in\ad_{G_x}\cap C(m) \mbox{ or } \xi=\infty\}.\]
To put it another way, $\momsplus^C(X)=\momsp^C(X)\cup \{\infty\}\times X \times \Dcal$, topologised as a subspace of $S^{\ad_G}\times X \times \Dcal$.
Given a pointed $G$-space $(X, *)$, define
\[
\twist^C(X)\definedas \frac{\momsplus^C(X)}{\momsplus^C(*)\cup \{\infty\} \times X \times \Dcal}.
\]
We let $G$ act on the right on $\momsp^C(X)$ (and also on $\momsplus^C(X)$ and $\twist^C(X)$) by the formula
$(\xi, x, m)g=(\xi*g, xg, mg)$. This formula is well-defined: since $\xi\in \ad_{G_x}\cap C(m)$, $\xi*g\in(\ad_{G_x}\cap C(m))*g=\ad_{G_{xg}}\cap C(mg)$. 
\end{definition}
\begin{remark}\label{rem:compactification}
    Note that there is a homeomorphism
\[
\twist^C(X_+)\cong \frac{\momsplus^C(X)}{\{\infty\} \times X \times \Dcal}.
\]
\end{remark}

\begin{notation}\label{rem:special case}
    In the special case when $\Dcal=*$ and $C=\ad_G$ we write $\momsp(X)$ and $\twist(X)$ in place of $\momsp^C(X)$ and $\twist^C(X)$.
\end{notation}    
    In particular, $\momsp(X)$ is described explicitly in~\eqref{eq:A(X)}.
  %   can be identified with the following space
  % \[
  % \momsp(X)=\{(\xi, x)\in \ad_G\times X\mid \xi \in \ad_{G_x}\}.
  % \]  
    The space $\twist(X)$ will be called the \defining{local twist} of $X$ by the adjoint representation.
\begin{remark}
There is a projection map $\momsp(X)\to X$ that sends $(\xi, x)$ to $x$. The fiber of this map at $x$ is the vector space $\ad_{G_x}$. Thus one can think of $\momsp(X)$ as a generalized vector bundle over $X$, where the dimension of the fiber is not locally constant. In the same spirit, one can think of $\twist(X_+)$ as the Thom space of this generalized vector bundle, and of $\twist(X)$ as the quotient of the Thom space of $X$ by the Thom space of its basepoint. 
\end{remark}
The following lemma generalizes a well-known fact about the Thom space of a bundle over a compact space.
\begin{lemma}\label{lemma:compactification}
When $X$ is compact Hausdorff, there is a canonical homeomorphism $\twist^C(X_+)\cong \momsp^C(X)^+$. 
\end{lemma}
\begin{proof}
As we observe in Lemma~\ref{lemma:closed} below, when $X$ is compact, $\momsplus^C(X)$ is compact. Therefore $\twist^C(X_+)$, being a quotient of $\momsplus^C(X)$ by a closed subset, is compact Hausdorff. On the other hand, the complement of the basepoint of $\twist^C(X_+)$ is $\momsplus^C(X)\setminus \{\infty\}\times X\times \Dcal=\momsp^C(X)$. Thus $\twist^C(X_+)$ is a one-point compactification of $\momsp^C(X)$. 
\end{proof}
\begin{example}\label{example:product as twist}
    We will see in Lemma~\ref{lemma:closed} that $\momsp(\Dcal)$ is a closed subset of $\ad_G\times \Dcal$. Thus one can take $C=\momsp(\Dcal)$ in the definition of $\momsp^C$. It is easy to see that there is a natural homeomorphism
    \[
    \momsp(X\times \Dcal)\cong \momsp^{\momsp(\Dcal)}(X).
    \]
    Similarly $\twist(X\wedge \Dcal_+)\cong \twist^{\momsp(\Dcal)}(X)$, and, accordingly $\twist(X\times \Dcal_+)\cong \twist^{\momsp(\Dcal)}(X_+)$.
\end{example}
\begin{remark}\label{rem:functorial}
Suppose that $f\colon X\to X'$ is a $G$-map. For every $x\in X$, $G_x \subset G_{f(x)}$. Therefore, $f$ induces a $G$-map
$\momsp^C(X)\to \momsp^C(X')$, by the formula $(\xi,x,m)\mapsto(\xi,f(x),m)$. Similarly, a pointed $G$-map induces a map $\twist^C(X)\to \twist^C(X')$. Thus $\momsp^C(X)$ is an endofunctor of $G$-spaces and $\twist^C$ is an endofunctor of pointed $G$-spaces. 
\end{remark}
\begin{remark}\label{rem: continuous homotopy functor}
     By definition, $\momsp^C(X)$ is naturally a subspace (i.e., a subfunctor) of $\ad_G \times X \times \Dcal$. Clearly, the latter space is a continuous functor of $X$, and it follows easily that $\momsp^C$ is a continuous (i.e., enriched over spaces) functor from $G$-spaces to $G$-spaces. Similarly one can show that $\twist^C$ is a pointed continuous functor from the category of pointed $G$-spaces to itself. It follows that $\twist^C$ is a homotopy functor, in the sense that it preserves actual (not weak) $G$-homotopy equivalences. 
\end{remark}     

The following two lemmas record some basic facts about the topology of the spaces $\momsp^C(X)$ and $\twist^C(X)$, and the behavior of the functors $\momsp^C$ and $\twist^C$ with respect to unions. The main implication of these lemmas is that these functors preserve Bousfield--Kan homotopy colimits (see Proposition~\ref{prop: commutes with colimits}).

\begin{lemma}\label{lemma:closed}
When $X$ is Hausdorff, $\momsp^C(X)$ is a closed subset of $\ad_G\times X \times \Dcal$, and $\momsplus^C(X)$ is a closed subset of $S^{\ad_G}\times X \times \Dcal.$ For pointed $X$, $\twist^C(X)$ is a closed subset of $S^{\ad_G}\wedge X \wedge \Dcal_+$. If $X$ is compact (resp. and pointed), then so is $\momsplus^C(X)$ (resp. and $\twist^C(X)$).   
\end{lemma}
\begin{proof}
For every real number $t$ define the map
\[
\psi_t\colon\ad_G\times X \times \Dcal \to \ad_G \times X \times X \times \Dcal
\]
by the formula $\psi_t(\xi, x, m)=(\xi, x\exp(t\xi), x, m).$ Here $\exp\colon \ad_G\to G$ is the exponential map and $x\exp(t\xi)$ refers to the action of $G$ on $X$. By elementary Lie group theory, $\xi\in \ad_{G_x}$ if and only if $x\exp(t\xi)=x$ for all $t\in \reals$.

Next, we have a closed inclusion $X\times C\hookrightarrow \ad_G\times X\times X\times \Dcal$ that sends $(x, \xi, m)$ to $(\xi, x, x, m)$. It is easy to see that $\momsp^C(X)$ is precisely the intersection of the preimages of $X\times C$ under the maps $\{\psi_t\mid t\in \reals\}$, and therefore is closed.

Regarding $\momsplus^C(X)$, note that $S^{\ad_G}\times X \times \Dcal \setminus \momsplus^C(X) = \ad_G\times X \times \Dcal \setminus \momsp^C(X)$. Thus the complement of $\momsplus^C(X)$ is an open subset of an open subset of $S^{\ad_G}\times X \times \Dcal$, and therefore is open, and $\momsplus^C(X)$ is closed. 

%Suppose $X$ is pointed. The space $S^{\ad_G}\wedge X \wedge \Dcal_+$ is the quotient of $S^{\ad_G}\times X \times \Dcal$ by the closed subspace $(S^{\ad_G}\vee X)\times \Dcal$. Furthermore, $\twist^C(X)$ is the quotient of $\momsplus^C(X)$ by  $\momsplus^C(X)\cap ((S^{\ad_G}\vee X)\times \Dcal)$. It follows that $\twist^C(X)$ is a closed subset of $S^{\ad_G}\wedge X \wedge \Dcal_+$.

The statement about compactness of $\momsplus^C(X)$ now follows because it is a closed subset of the compact space $S^{\ad_G}\times X \times \Dcal$. The compactness of $\twist^C(X)$ follows because it is a quotient of $\momsplus^C(X)$.
\end{proof}

%Note that $\momsp^C(X)$ is the preimage of $C$ under the projection $\momsp(X)\times \Dcal\to\ad_G\times\Dcal$, $(\xi,x,m)\mapsto(\xi, m)$. In particular $\momsp^C(X)$ is a closed $G$-invariant subspace of $\momsp(X)\times \Dcal$. The following lemma is a direct generalization of Lemma~\ref{lemma:momsp commute colimits}. Its proof is a repeat, more or less verbatim, of the proof of Lemma~\ref{lemma:momsp commute colimits}, using the projection map $\momsp^C(X)\to X$.

\begin{lemma}\label{lemma:generalized momsp commute colimits}
  Assume all spaces are Hausdorff. Let $\Dcal$ and $C$ be fixed, as above. The functors $\momsp^C$ and $\momsplus^C$  preserve disjoint unions of $G$-spaces and the functor $\twist^C$ preserves wedge sums. All these functors also preserve closed inclusions, pushouts along a closed inclusion and filtered colimits where the maps are inclusions. 

  If $X$ is a $G$-space and $Y$ is a space with the trivial $G$-action then there is a natural homeomorphism $Y\times \momsp^C(X)\xrightarrow{\cong} \momsp^C(Y\times X)$. The same holds for $\momsplus^C$. If $X$ and $Y$ are pointed, then there is a homeomorphism $Y\wedge \twist^C(X)\xrightarrow{\cong} \twist^C(Y\wedge X)$.
\end{lemma}
\begin{proof}
We will prove the lemma for $\momsp$. The proof for $\momsplus^C$ is the same, and the result for $\twist^C$ follows easily by passing to quotients.

By definition, $\momsp^C(X)$ is a subspace of $\ad_G\times X\times \Dcal$. It follows that there is a natural map $\momsp^C(X)\to X$.
Suppose $X_0\hookrightarrow X$ is an inclusion of $G$-spaces. It follows from the definition of $\momsp$ that there is a (strict) pullback square
   \[\xymatrix{
	{\momsp^C(X_0)} \ar@{^{(}->}[r]\ar[d] &{\momsp^C(X)} \ar[d]\\
	{X_0} \ar@{^{(}->}[r] & X
}\]
It follows immediately that the functor $\momsp^C$ preserves disjoint unions and closed inclusions. It is easy to see from the definition that $\momsp^C$ preserves continuous bijections between spaces with a continuous $G$-action. I.e., $\momsp^C$ takes a continuous bijection to a continuous bijection. It also follows that $\momsp^C$ preserves filtered colimits where maps are inclusions. This is because the pullback functor preserves colimits of this type (see \cite[IX.1 Proposition 1.1]{LMS}).

Next we want to show that $\momsp^C$ preserves pushouts along a closed inclusion. This requires a little more care, because the diagram above may not be a pullback if the map $X_0\to X$ is not an inclusion. More precisely, it is not a pullback if the map $X_0\to X$ is not injective on some $G$-orbit. 

Let $X$ be a Hausdorff $G$-space, let $X_0\subseteq X$ be a closed $G$-invariant subspace, and let $f\colon X_0\to Y$ be a $G$-map. Let
$
Y\cup_{X_0}X
$
denote the pushout of the diagram
$
Y \leftarrow X_0 \hookrightarrow X
$.
Let $\pi\colon Y\sqcup X\to Y\cup_{X_0}X$ be the quotient map. Consider the canonical map
\[
\Phi\colon \momsp^C(Y)\cup_{\momsp^C(X_0)}\momsp^C(X)\longrightarrow\momsp^C(Y\cup_{X_0}X).
\]
Here, again, the notation $\cup$ in the domain denotes pushout. Our goal is to show that $\Phi$ is a homeomorphism.

We begin by verifying that $\Phi$ is a continuous bijection. Since $X_0$ is closed, $\pi$ restricts to a closed embedding $Y\hookrightarrow Y\cup_{X_0}X$ and an open embedding $X\smallsetminus X_0\hookrightarrow Y\cup_{X_0}X$, with disjoint images that cover $Y\cup_{X_0}X$. In fact, $\pi$ induces a continuous bijection $Y\sqcup (X\setminus X_0) \to Y\cup_{X_0}X$. From the fact that $\momsp^C$ preserves inclusions, disjoint unions and continuous bijections, it follows that  $\Phi$ is a continuous bijection. To prove that $\Phi$ is a homeomorphism it is enough to prove that the following canonical map is a quotient map:
\[
\rho\colon\momsp^C(Y)\sqcup\momsp^C(X)\to\momsp^C(Y\cup_{X_0}X).
\]
Let $\bar{\pi}$ denote the map $\ad_G\times \pi \times \Dcal$. I.e., $\bar\pi$ is the evident map
\[
\bar{\pi}\colon \ad_G\times (Y\sqcup X)  \times \Dcal \to \ad_G\times (Y\cup_{X_0} X)  \times \Dcal.
\] 
Note that $\bar \pi$ is a quotient map (we work in the category of CGWH spaces, where a product of quotient maps is a quotient map, and it would also hold in the ``naive'' category of spaces, because $\ad_G\times \Dcal$ is locally compact Hausdorff). 

Also, let $\bar f$ denote the map $\ad_G\times f\times \Dcal$. Explicitly, $\bar f$ is the following map
\[
\bar f\colon \ad_G\times X_0  \times \Dcal \to \ad_G\times Y  \times \Dcal
\]

Note that for $x\in X_0$ the stabilizer of its image in $Y\cup_{X_0} X$ is $G_{f(x)}$. It may be strictly larger than $G_x$. Let
\[
E\definedas \{(\xi,x,m)\in\ad_G\times X_0\times\Dcal\mid\xi\in\ad_{G_{f(x)}}\cap C(m)\}
={\bar f}^{-1}\big(\momsp^C(Y)\big).
\]
The subset $E$ is closed in $\ad_G\times X_0\times\Dcal$, hence in $\ad_G\times X\times\Dcal$, and it contains $\momsp^C(X_0)$.

By the description of stabilizers above, a point of $\ad_G\times(Y\sqcup X)\times\Dcal$ is mapped into $\momsp^C(Y\cup_{X_0}X)$ by $\bar{\pi}$ if and only if it lies in $\momsp^C(Y)$, in $\momsp^C(X)$, or in $E$. Moreover, on $E$ the map $\bar{\pi}|_E$ factors through ${\bar f}|_E \colon E\to\momsp^C(Y)$, because $\pi(b)=\pi(f(b))$.

Now  we prove that $\rho$ is a quotient map. Let $F\subseteq\momsp^C(Y\cup_{X_0}X)$ be a subset such that $\rho^{-1}(F)$ is closed. Then
\[
(\bar{\pi})^{-1}(F)=\rho^{-1}(F)\ \cup\ {\bar f}^{-1}\big(\rho^{-1}(F)\cap\momsp^C(Y)\big)\cap E.
\]
We check that both terms on the right are closed in $\ad_G\times(Y\sqcup X)\times\Dcal$:
\begin{itemize}
\item The first term is closed, because $\momsp^C(Y)\sqcup\momsp^C(X)$ is closed in $\ad_G\times(Y\sqcup X)\times\Dcal$ by Lemma~\ref{lemma:closed}.
\item The second term is closed, by continuity of $\bar f$ and closedness of $E$ and of $\ad_G\times X_0\times\Dcal$.
\end{itemize}

The map $\bar{\pi}$ is a quotient map, hence $F$ is closed in $\ad_G\times (Y\cup_{X_0}X)\times\Dcal$, and therefore in $\momsp^C(Y\cup_{X_0}X)$. So $\rho$ is a quotient map. We have shown that $\momsp^C$ preserves pushouts along a closed inclusion.

Finally, suppose $Y$ is a space with the trivial $G$-action. Then it is easy to see that there is a pullback square
   \[\xymatrix{
	{\momsp^C(Y\times X)} \ar[r]\ar[d] &{\momsp^C(X)} \ar[d]\\
	Y\times X \ar[r] & X
}\]
This is so because for every point $(y, x)\in Y\times X$ the stabilizer of $(y, x)$ is the same as the stabilizer of $x$. It follows that $\momsp^C(Y\times X)\cong Y\times \momsp^C(X)$.

To prove the analogous statements for $\twist^C$, begin by observing that all the statements above apply if $\momsp^C$ is replaced with $\momsplus^C$. The required statements about $\twist^C$ follow easily from the definition of $\twist^C$ as the quotient $\frac{\momsplus^C(X)}{\momsplus^C(*) \cup \{\infty\}\!\times \! X \times \! \Dcal}$. The details of this are left to the reader.
\end{proof}
The following is another result about commutation of $\twist$ with colimits. It is used in the proof of Lemma~\ref{lemma: L-ad}.
\begin{lemma} \label{lemma: twist commutes with orbits}
Suppose $X$ is a pointed Hausdorff space with a right action of a compact Lie group $G$. Suppose $K$ is a finite group acting on $X$ on the left by $G$-equivariant homeomorphisms. Then the natural map $\twist(X)\to \twist( _K\backslash X)$ induces a homeomorphism $_K\backslash \twist(X)\xrightarrow{\cong}\twist( _K\backslash X)$.    
\end{lemma}
\begin{proof}
 The map  $X\to {_K}\backslash X$ is a quotient map by action of a finite group. Therefore, it is a closed map. It has finite pre-images, therefore it is a universally closed map (see \cite[\href{https://stacks.math.columbia.edu/tag/005R}{Tag 005R}]{stacks-project}). It follows that the map $S^{\ad_G}\times X \to S^{\ad_G}\times {_K\backslash X}$ is closed, and therefore the map $S^{\ad_G}\wedge X \to S^{\ad_G}\wedge {_K\backslash X}$ is a closed $G$-equivariant map. 

 By Lemma~\ref{lemma:closed}, $\twist(X)$ is a closed subspace of $S^{\ad_G}\wedge X$. Therefore, the composition $\twist(X)\to S^{\ad_G}\wedge {_K\backslash X}$ is a closed map. The image of this composition lies in $\twist({_K\backslash X})$. It follows that the map $\twist(X) \to \twist({_K\backslash X})$ is closed. Thus to prove that the induced map $_K\backslash\twist(X)\to  \twist({_K\backslash X})$ is a homeomorphism it is enough to prove that it is a bijection.

 As a set, $\twist(X)$ is the wedge sum of all spheres $S^{\ad_{G_x}}$, where $x$ ranges over the non-basepoint points of $X$. Similarly, $\twist({_K\backslash X})$ is the wedge sum of $S^{\ad_{G_{Kx}}}$, where $Kx$ ranges over the non-basepoint $K$-orbits of $X$. An elementary calculation shows that for every $x$ the group $G_x$ has finite index in $G_{Kx}$ (for this step it is important that $K$ is finite). It follows that the map $S^{\ad_{G_x}}\to S^{\ad_{G_{Kx}}}$ is always a homeomorphism. For every non-basepoint $K$-orbit $Kx$ in $X$, $K$ acts on the wedge sum $\bigvee_{k\in K/K_x} S^{\ad_{G_{kx}}}\subset \twist(X)$ by permuting the spheres. The orbit space of this action is homeomorphic to $S^{\ad_{G_{Kx}}}\subset \twist({_K\backslash X})$. It follows that the map $\twist(X)\to \twist({_K\backslash X})$ is a surjective map whose preimages are exactly the $K$-orbits. Thus it induces a bijection $_K\backslash\twist(X)\to \twist({_K\backslash X})$.
\end{proof}
An important consequence of Lemma~\ref{lemma:generalized momsp commute colimits} is that $\twist^C$ commutes with homotopy colimits of pointed Hausdorff $G$-spaces. In fact, if one takes ``homotopy colimit'' to mean ``Bousfield--Kan homotopy colimit'' then one can make a strong point set level statement. It seems worthwhile to state a general result to this effect. The proof of the following proposition proceeds by analysing the skeletal filtration of the simplicial model for the Bousfield--Kan homotopy colimit. The details are straightforward, and are left to the reader. 
\begin{proposition}\label{prop: commutes with colimits}
Suppose $F\colon\Top^G\to \Top^G$ is a topological functor that preserves 
\begin{enumerate}
    \item tensoring over $\Top$
\item coproducts 
\item pushouts along a closed inclusion
\item filtered colimits where all maps are closed inclusions. 
\end{enumerate}
Let $I$ be a small category, $\chi\colon I \to \Top^G$ a functor. Let $\hocolim^{\mathrm{BK}}$ denote Bousfield--Kan homotopy colimit. Then the following natural map is a homeomorphism
\[
\hocolim^{\mathrm BK} F\circ\chi \to F(\hocolim^{\mathrm BK} \chi).
\]  
The same holds if $\Top^G$ is replaced with $\Topstar^G$, and $\hocolim$ means pointed homotopy colimit.
\end{proposition}
The following lemma is an immediate consequence of Lemma~\ref{lemma:generalized momsp commute colimits} and Proposition~\ref{prop: commutes with colimits}
\begin{lemma}\label{lemma: twist preserves hocolim}
 The functor $\twist^C$ preserves pointed homotopy colimits of Hausdorff $G$-spaces. More  precisely, for any diagram $\chi$ of pointed Hausdorff $G$-spaces, the natural map
 $\hocolim \twist^C\circ \chi\to \twist^C(\hocolim \chi)$ is in fact a homeomorphism if by $\hocolim$ one means pointed Bousfield--Kan homotopy colimit.
\end{lemma}

Furthermore, we may conclude that the functor $\twist^C$ is left Kan extended from the orbit category. Let us spell out what this means.
Let $\OrbCat{G}_*$ be the pointed orbit category of $G$. Thus $\OrbCat{G}_*$ is the full subcategory of $\Topstar^G$ spanned by the basepoint and objects of the form $H\backslash G_+$. Let $L\twist^C\colon \Topstar^G \to \Topstar^G$ be the functor obtained by restricting $\twist^C$ to a functor $\OrbCat{G}_*\to\Topstar^G$, and then taking its derived, topologically enriched left Kan extension along the inclusion $\OrbCat{G}_*\hookrightarrow\Topstar^G$. Note that there is a natural transformation $L\twist^C\to \twist^C$. 
\begin{proposition}\label{prop:tau_ad}
The natural map
$L\twist^C(X)\to \twist^C(X)$ is an equivalence whenever $X$ has a $G$-CW structure.
\end{proposition}
%In view of the proposition, for an arbitrary pointed $G$-space $X$ we also write $\twist(X)$ for $L_\Theta(X)$, and call it the local twist of $X$. For the spaces of interest to us, the two constructions agree up to natural equivalence.
\begin{proof}
Since $\OrbCat{G}_*$ is a full subcategory of $\Topstar^G$, it follows that the natural map $L\twist \to \twist$ is an equivalence when evaluated on objects of $\OrbCat{G}_*$.

Next, we claim that both functors commute with homotopy colimits of diagrams of $G$-CW complexes. Indeed, both functors commute with Bousfield--Kan homotopy colimits in general. In case of $\twist$, by Lemma~\ref{lemma: twist preserves hocolim}. In the case of $L\twist$, it follows from the fact that the functor $\map_*(H\backslash G_+, \whatever)^G$ preserves Bousfield--Kan homotopy colimits~\cite{Cary}. It follows that the derived, topologically enriched left Kan extension of any functor from $\OrbCat{G}_*$ is a homotopy colimit preserving functor. In particular, $L\twist$ preserves Bousfield--Kan homotopy colimits.

Thus, $L\twist \to \twist$ is a natural transformation between continuous functors that respect Bousfield--Kan homotopy colimits, and also respect enrichment over $\Topstar$. It follows that this map induces an equivalence $L\twist^C(X) \to \twist^C(X)$ whenever $X$ is a $G$-CW complex.
\end{proof}
Proposition~\ref{prop:tau_ad} essentially says that the functor $\tau$ is determined by its restriction to $\OrbCat{G}_*$. So our next task is to describe this restriction.
\begin{lemma}\label{lem:restriction to orbits}
Let $\Dcal$ be a compact Hausdorff $G$-space, and $C\subset \ad_G\times \Dcal$ a closed $G$-invariant subspace.
 For a closed subgroup $K\subseteq G$ let $C_K\definedas C\cap(\ad_K\times \Dcal)$. Then $C_K$ is a closed
$K$-invariant subspace of $C$. There is a $G$-homeomorphism
\[
C_K^+\wedge_K G_+\xrightarrow{\cong} \twist^C(K\backslash G_+) %,\qquad[(\xi,m),g]\mapsto(\xi*g,Kg,mg)
.
\]  
In particular, for $\Dcal=*$ and $C=\ad_G$ we have a homeomorphism
\[
S^{\ad_K}\wedge_K G_+\cong \twist(K\backslash G_+).
\]
\end{lemma}
\begin{proof}
%Let $\overline{C} \definedas C\cup (\{\infty\} \times \Dcal)$, considered as a subspace of $S^{\ad_G}\times \Dcal$. Note that $\overline{C}$ is a closed subset of 
%$S^{\ad_G}\times \Dcal$. Indeed, $S^{\ad_G}\times \Dcal \ \setminus \  \overline{C}=\ad_G\times \Dcal \ \setminus \ C$, which is an open subset of $\ad_G\times \Dcal$, which in turn is open in $S^{\ad_G}\times \Dcal$. It follows that $\overline C$ is compact. Let $\overline{C}_K\definedas \overline{C} \cap (S^{\ad_K} \times \Dcal)$.
  
  We will prove a homeomorphism
  \begin{equation}\label{eq:homeo}
C_K\times_K G \xrightarrow{\cong} \momsp^C(K\backslash G). \end{equation}
The desired homeomorphism is obtained upon passing to one-point compactifications and using Lemma~\ref{lemma:compactification}.

A point of $C_K\times_K G$ is represented by a pair $((\xi, m), g)$ where $m\in \Dcal$, $\xi\in C(m)\cap \ad_K$ and $g\in G$. The representatives are subject to the relation $((\xi*k, mk), k^{-1}g)\sim ((\xi, m), g)$ for every $k\in K$. We denote the image of $((\xi, m), g)$ in $C_K\times_K G$ by $[(\xi, m), g]$. Recall that a point of $\momsp^C(K\backslash G)$ is a triple $(\xi, Kg, m)\in \ad_G\times K\backslash G \times \Dcal$ where $\xi\in C(m)\cap\ad_{g^{-1}Kg}$.
The homeomorphism~\eqref{eq:homeo} is given by the formula $[(\xi,m),g]\mapsto (\xi * g, Kg, mg).$ The map is well-defined because it sends $((\xi*k,mk), k^{-1}g)$ to $(\xi*g, Kk^{-1}g, mg)=(\xi*g, Kg, mg)$. Clearly $\xi*g\in C(mg)\cap \ad_{g^{-1}Kg}$, so the map really lands in $\momsp^C(K\backslash G)$. Finally, the map is a homeomorphism: its inverse is given by the formula $(\xi, Kg, m)\mapsto [(\xi * g^{-1}, mg^{-1}), g]$. It is easy to check that this map is also well-defined, i.e., is independent of the choice of representative of the coset $Kg$. It is clear that the two maps define inverse homeomorphisms.

%The homeomorphism that we just defined restricts to a homeomorphism $(\{\infty\}\times \Dcal)\times_K G \xrightarrow{\cong} \{\infty\} \times K\backslash G \times \Dcal.$ This is the standard homeomorphism defined whenever $\Dcal$ is a space with an action of $G$. It follows that we have obtained a homeomorphism
%\[
%\frac{\overline{C}_K\times_K G}{(\{\infty\}\times \Dcal)\times_K G}\xrightarrow{\cong}\frac{\momsplus(K\backslash G)}{\{\infty\} \times K\backslash G \times \Dcal}.
%\]
%This is equivalent  to the desired homeomorphism
%\[
%C_K^+ \wedge_K G_+ \xrightarrow{\cong} \twist^C(K\backslash G_+).
%\]
\end{proof}

Suppose $X$ is a $G$-CW complex. Lemmas~\ref{lemma:generalized momsp commute colimits} and~\ref{lem:restriction to orbits} imply the following result.
\begin{lemma}\label{lemma: twisted subspaces}
%For a compact $G$-space $X$ put
%\[
%\momsp^C(X)\definedas\{(\xi,x,m)\in\ad_G\times X\times\Dcal\mid(\xi\in\ad_{G_x},\ ( \xi,m)\in C\}.
%\]
%This is the preimage of $C$ under the projection $\momsp(X)\times \Dcal\to\ad_G\times\Dcal$,
%$(\xi,x,m)\mapsto(\xi, m)$. In particular it is a closed $G$-invariant subspace of
%$\momsp(X)\times \Dcal$. 
%Let $f\colon X\to X'$ be a $G$-map.
%induces a proper $G$-map
%$\momsp^C(X)\to \momsp^C(X')$, $(m,x,\xi)\mapsto(m,f(x),\xi)$.
Let $X$ be a $G$-space with a $G$-CW structure $
\emptyset=X_{-1}\subseteq X_0\subseteq\cdots\subseteq X_n\subseteq \cdots X$. Suppose that $X_s$ is obtained from $X_{s-1}$ by attaching cells $K_c\backslash G\times D^s$ along $G$-maps $\varphi_c\colon K_c\backslash G \times S^{s-1}\to X_{s-1}$, where $c$ runs over the $s$-cells. Then $\twist^C((X_s)_+)$ is homeomorphic to the pushout of
\[
\twist^C((X_{s-1})_+)\longleftarrow\bigvee_c(C_{K_c}^+\wedge_{K_c} G_+)\wedge S^{s-1}_+\longrightarrow
\bigvee_c(C_{K_c}^+\wedge_{K_c} G_+)\wedge D^s_+.
\]
The right-hand map is the inclusion, thus the pushout is also a homotopy pushout. Consequently the map 
$\twist^C((X_{s-1})_+)\to\twist^C((X_s)_+)$ is a $G$-cofibration with cofibre
$\bigvee_c(C_{K_c}^+\wedge_{K_c}G_+)\wedge S^s$. Furthermore, $\twist^C(X_+)$ is both homeomorphic to the strict colimit and homotopy equivalent to the homotopy colimit of $\twist^C((X_s)_+)$.
% (Naturality) For closed invariant subsets $C\subseteq C'$, the inclusions $\momsp^C(X)\subseteq \momsp^{C'}(X)$ are compatible with the identifications in (1) and with the pushout diagrams in (2).
\end{lemma}
\begin{remark}\label{remark:special}
Let us note when $\Dcal=*$ and $C=\ad_G$ we have $\twist^C=\twist$ and $C_K^+=S^{\ad_K}$, and we obtain that $\twist((X_s)_+)$ is the pushout of
\[
\twist((X_{s-1})_+)\longleftarrow\bigvee_c S^{\ad_{K_c}}\wedge_{K_c} G_+\wedge S^{s-1}_+\longrightarrow
\bigvee_c S^{\ad_{K_c}}\wedge_{K_c} G_+\wedge D^s_+ .
\] 
This case is what we need most of the time. But we will use the case
$\Dcal=Q\backslash G$ in the proof of Proposition~\ref{prop: tube}.
\end{remark}

\subsection{Twisted cell structures and generalized Atiyah--Hirzebruch spectral sequence}\label{sec:AH-filtration}
In this section we will show that the collection of $G$-spectra $\Sigma^\infty_G \twist(K\backslash G_+)$ can serve as building blocks for an alternative cellular theory on $G$-spectra. ``Alternative'' means: alternative to the standard cellular theory whose building blocks are spectra of the form $\Sigma^\infty_G K\backslash G_+$.
These alternative cells are the building blocks that appear in the associated graded of the Atiyah--Hirzebruch spectral sequence discussed in Sections~\ref{sec:vanishing} and \ref{sec:B-conclusion}.
The main result in this section is Proposition~\ref{prop: twisted cellular}, which is used in the main result of the appendix (Theorem~\ref{theorem: retraction}) to show that the twisted transfer map constructed in the next section induces a well-defined map on Atiyah--Hirzebruch $E^2$-terms.

For a ($G$-equivariant) spectrum $X$, let $\dual(X)$ denote the ($G$-equivariant) Spanier-Whitehead dual of $X$. If $X$ is a $G$-space, $\dual(X)=\dual(\Sigma^\infty_G X)$. The following easy lemma is key to the alternative cellular theory:
\begin{lemma}\label{lemma: twisted duality}
For a closed subgroup $K\subseteq G$ there is an equivalence of $G$-spectra
$\Sigma^\infty_G\twist(K\backslash G_+)\simeq S^{\ad_G}\wedge\dual(K\backslash G_+)$. Consequently, for
closed $K,L\subseteq G$ and integers $s<t$,
\[
\left[\Sigma^\infty_G\twist(K\backslash G_+)\wedge S^s,\ \Sigma^\infty_G\twist(L\backslash G_+)\wedge S^t\right]^G=0.
\]
\end{lemma}
\begin{proof}
The Wirthmüller isomorphism~\cite{Wirthmuller}, \cite[II.6]{LMS} gives
\[
\Sigma^\infty_G S^{\ad_K}\wedge_KG_+\simeq F_K\big(G_+,\Sigma^\infty_G S^{\ad_G/\ad_K}\wedge S^{\ad_K}\big),
\]
and $S^{\ad_G/\ad_K}\wedge S^{\ad_K}\cong S^{\ad_G}$ as $K$-representation spheres. Untwisting
gives $F(K\backslash G_+,\Sigma^\infty_G S^{\ad_G})=S^{\ad_G}\wedge \dual(K\backslash G_+)$.

For the second claim, cancel the invertible $S^{\ad_G}$ and dualise. The group becomes
$[\Sigma^\infty_G L\backslash G_+\wedge S^s,\Sigma^\infty_G K\backslash G_+\wedge S^t]^G\cong\pi^L_{s-t}(\Sigma^\infty_LK\backslash G_+)$,
which vanishes for $s<t$ because suspension spectra are connective.
\end{proof}
Before we proceed with the ``alternative cellular theory'', let us make a little digression. Lemma~\ref{lemma: twisted duality} describes the effect of $\Sigma^\infty_G\twist$ on objects of the form $K\backslash G$. The next lemma describes the effect of same functor on morphisms between such objects.
\begin{lemma}\label{lemma: duality on morphisms}
Let $\alpha\colon H\backslash G\to K\backslash G$ be a $G$-map. Under the equivalences of
Lemma~\ref{lemma: twisted duality}, the map $\Sigma^\infty_G\twist(\alpha_+)\colon \Sigma^\infty_G\twist(H\backslash G_+)\to \Sigma^\infty_G\twist(K\backslash G_+)$ corresponds to
$S^{\ad_G}\wedge\dual(\tr(\alpha))$, where
\[
\tr(\alpha)\colon\Sigma^\infty_GK\backslash G_+\to\Sigma^\infty_GH\backslash G_+
\]
is the Becker--Gottlieb transfer of the bundle $\alpha$.
\end{lemma}
Lemma~\ref{lemma: duality on morphisms} is used only in Remark~\ref{remark: Mackey}. Therefore we will only give a\dots
\begin{proof}[Sketch of proof]
Choose $g_\alpha$ with $\alpha(He)=Kg_\alpha$, so that $g_\alpha Hg_\alpha^{-1}\subseteq K$, and let $H$
act on $S^{\ad_K}$ through $h\mapsto g_\alpha hg_\alpha^{-1}$. A direct calculation with the homeomorphism of Lemma~\eqref{lem:restriction to orbits} shows that $\twist(\alpha_+)$
factors as
\[
S^{\ad_H}\wedge_HG_+\xrightarrow{f_1}S^{\ad_K}\wedge_HG_+\xrightarrow{f_2}S^{\ad_K}\wedge_KG_+,
\]
where $f_1[x\wedge g]=[x*g_\alpha^{-1}\wedge g]$ and $f_2[y\wedge g]=[y\wedge g_\alpha g]$.

Pass to Spanier--Whitehead duals, using the Wirthmüller isomorphism as in the proof of Lemma~\ref{lemma: twisted duality}.
\begin{itemize}
\item The dual of $f_2$ is the Pontryagin--Thom collapse map of the bundle $\alpha$, whose fibre is
$(g_\alpha Hg_\alpha^{-1})\backslash K$, smashed with $S^{-\ad_G}$.
\item The dual of $f_1$ is induced by the inclusion $\ad_H*g_\alpha^{-1}\subseteq\ad_K$, that is, by
the zero section of the vertical tangent bundle of $\alpha$, again smashed with $S^{-\ad_G}$.
\end{itemize}
The composite of the Pontryagin--Thom collapse with the zero section of the vertical tangent bundle
is the Becker--Gottlieb transfer~\cite{Becker-Gottlieb_bundles}. Hence
$\dual(\Sigma^\infty_G\twist(\alpha_+))\simeq S^{-\ad_G}\wedge\tr(\alpha)$, and dualising again gives the
claim.
\end{proof}
Now let us proceed with the ``alternative cellular theory'' that we promised.
\begin{definition}\label{def:twisted cell filtration}
We call a sequence $0=A_{-1}\to A_0\to\cdots\to A_n \to \cdots$ of $G$-spectra a \emph{twisted cell
filtration} of the spectrum $A\definedas \colim A_n$ if each cofibre $A_s/A_{s-1}$ is a wedge of spectra of the form
$\Sigma^\infty_G\twist(K\backslash G_+)\wedge S^s$. We say that a twisted cell filtration is a {\it finite} one if it stabilizes at a finite $n$, and the number of wedge summands at each subquotient is finite.

By Lemma~\ref{lemma: twisted subspaces} and Remark~\ref{remark:special},
$\Sigma^\infty_G\twist(X_+)$ has a (finite) twisted cell filtration for every (finite) $G$-CW complex $X$.
\end{definition}
Let $h_*$ be a generalized homology theory defined on $G$-spectra, and $A_\bullet$ is a twisted cell filtration of $A$ (in fact, $A_\bullet$ can be any filtered spectrum). Then there is a spectral sequence associated with this filtration, converging to $h_*(A)$. It is sometimes called the weight spectral sequence, and it is a generalization of the Atiyah--Hirzebruch spectral sequence.
\begin{proposition}[Twisted cellular approximation]\label{prop: twisted cellular}
Let $A$ and $B$ be $G$-spectra equipped with finite twisted cell filtrations $A_\bullet$ and $B_\bullet$ respectively.
\begin{enumerate}
\item \label{cellular} Every map $F\colon A\to B$ is homotopic to a map of filtered spectra $A_\bullet\to B_\bullet$.
\item \label{E2 invariant} Starting with the second page, the spectral sequence of $h_*(A)$ is independent of the cellular filtration. The map induced on the $E^2$-terms of the spectral sequences of $h_*(A_\bullet)$ and
$h_*(B_\bullet)$ depends only on the homotopy class of $F$, and is functorial.
\end{enumerate}
\end{proposition}
\begin{proof}
The proof of part~\eqref{cellular} is completely analogous to the standard proof of the classical cellular approximation theorem for CW spectra. The
key ingredient is the vanishing statement of Lemma~\ref{lemma: twisted duality}. This shows that the
mapping spectra between twisted cells are $(-1)$-connected, which is the role played by connectivity
of suspension spectra in the classical argument.

The proof of part~\eqref{E2 invariant} is analogous to the proof that the Atiyah--Hirzebruch spectral sequence is independent of the cellular structure, starting from second page.

Alternatively, one can use the theory of weight structures~\cite{Bondarko} (but note that Bondarko uses cohomological grading conventions, while we prefer homological ones. For a presentation of the theory with homological conventions see~\cite{Fontes} or~\cite{Sosnilo}). 

Let $\Acal$ be the full subcategory of $G$-spectra spanned by the objects $\Sigma^\infty_G \twist(K\backslash G_+)$. Lemma~\ref{lemma: twisted duality} implies that $\Acal$ is {\it negative} in the sense defined in~\cite[Notation, page 2145]{Sosnilo}. It also follows that the thick subcategory of $G$-spectra generated by $\Acal$ is the same as the thick subcategory generated by the usual set of generators $\{\Sigma^\infty_G \ K\backslash G_+\}$, which is the category of finite $G$-spectra. It follows the Karoubi completion of $\Acal$ is the heart of a weight structure on the category of finite $G$-spectra (see~\cite[Remark 1.14]{Sosnilo},~\cite[Theorem 4.3.2]{Bondarko}).
In the language of weight structures, Part~\eqref{cellular} is a special case of~\cite[Lemma 1.5.1]{Bondarko} and part~\eqref{E2 invariant} is a special case of~\cite[Theorem 2.3.2]{Bondarko}
\end{proof}
\begin{remark}\label{rem:AH}
We are particularly interested in the following setup, which connects the generalised Atiyah--Hirzebruch spectral sequence to a more classical one. Fix a spectrum $Y$. For a $G$-spectrum $A$ we write $h(A)\definedas(A\wedge Y)_{\hobased G}$ and $h_*(A)\definedas \pi_*(h(A))$. Consider the functor $h\Sigma^\infty_G\twist$ from pointed $G$-spaces to spectra. All three functors $h$, $\Sigma^\infty_G$ and $\twist$ preserve homotopy colimits. Therefore, the functor $X\mapsto h_*\Sigma^\infty_G(\twist(X_+))$ is a generalized homology theory on $G$-spaces. The restriction of this homology theory to $\OrbCat{G}$ defines the coefficient system $\Mad_*$ of Definition~\ref{def: Mad}. Let $X$ be a $G$-CW complex. Then one has an equivariant Atiyah--Hirzebruch spectral sequence associated with the homology theory $h_*\Sigma^\infty_G\twist$. The $E^1$ term of the spectral sequence is the cellular Bredon chain complex of $X$ with coefficients in $\Mad_t$. Hence the $E^2$ term has the form
$E^2_{s,t}\cong H^G_s(X;\Mad_t)$. The spectral sequence has the form
\begin{equation*}\label{eq: equivariant AH}
E^2_{s, t} \cong H_s^G(X; \Mad_t)\Longrightarrow h_{s+t}\Sigma^\infty_G\twist(X_+).
\end{equation*}

On the other hand, applying the functor $h_*\Sigma^\infty_G\twist$ to the cellular filtration of $X_+$ is the same as first applying $\Sigma^\infty_G \twist$ to $X_+$ and then applying $h_*$ to the resulting filtration of $\Sigma^\infty_G \twist(X_+)$. But the filtration on $\Sigma^\infty_G\twist(X_+)$ is a twisted cell filtration in the sense of Definition~\ref{def:twisted cell filtration}. Suppose for simplicity that $X$ is a finite complex. Then the twisted cell filtration on $\Sigma^\infty_G\twist(X_+)$ is also finite. And we may identify the Atiyah--Hirzebruch spectral sequence for calculating the value of the homology theory $h_*\Sigma^\infty_G\twist$ on the space $X_+$ with the weight spectral sequence for calculating the value of the homology theory $h_*$ on the spectrum $\Sigma^\infty_G\twist(X_+)$, associated with the twisted cell filtration. And we may conclude that the $E^2$ term of the weight spectral sequence for calculating $h_*\Sigma^\infty_G\twist(X_+)$ satisfies $E^2_{s,t}\cong H^G_s(X; \Mad_t)$.
\end{remark}

\subsection{Construction of the transfer}\label{sec:transfer}
%Let us suppose that $\Dcal$ is a smooth $G$-manifold equipped with a
%$G$-invariant Riemannian metric. (We will soon set $\Dcal = Q\backslash G$.)
Let $Q$ be a closed subgroup of $G$.
The goal is to define a transfer map $\Sigma^\infty_G \twist(X_+)\to \Sigma^\infty_G
\twist(X\times Q\backslash G_+)$. A naive attempt is to smash $\twist(X_+)$ with the classical
Becker--Gottlieb transfer $\Sigma^\infty_GS^0 \to \Sigma^\infty_G \ (Q\backslash G)_+$.
But the codomain of the naive transfer is $\Sigma^\infty_G \ \twist(X_+)\sm (Q\backslash G)_+$. This is not sufficient for our purposes. One reason is that we need the codomain to depend only on the $Q$-equivariant homotopy type of $X$. 

There is a natural inclusion $\twist (X\times Q\backslash G_+)\hookrightarrow\twist(X_+)\sm Q\backslash G_+ $. We will show that the usual transfer $\Sigma^\infty_G \twist(X_+)\to \Sigma^\infty_G\twist(X_+)\sm Q\backslash G_+$ lifts to a map $T_X\colon \Sigma^\infty_G \twist(X_+)\to \Sigma^\infty_G\twist(X \times Q\backslash G_+)$. This is our twisted transfer.

%Thus by Example~\ref{example:product as twist}, the desired codomain is $\twist^{\momsp(Q\backslash G)}(X_+)$, whose pre-compactified version $\momsp^{\momsp(Q\backslash G)}(X)$ consists of $(\xi,x,m)$ such that $\xi\in \ad_{G_x}\cap \ad_{G_m}$, whereas $\momsp(X)\times G\backslash Q$ consists of triples $(\xi,x,m)\in \ad_G\x X\x Q\backslash G$ such that $\xi\in \ad_{G_x}$. 

We will now %~\ref{lemma: vector field identification} we 
reformulate the 
condition $\xi\in \ad_{G_m}$ in the definition of $\momsp^C(X)$ in terms of the fundamental vector field, and then we will use this reformulation to define an intermediate space between the naive and desired codomains.

\begin{lemma}\label{lemma: vector field identification}
Suppose $\Dcal$ is a smooth closed $G$-manifold equipped with a $G$-invariant metric. 
Let $v_\xi$ be the fundamental vector field on $\Dcal$, defined by the equation 
$v_\xi(m)=\frac{d}{ds}\big|_{s=0}m\exp(s\xi)$. Then $v_\xi(m)=0$ if and only if $\xi\in\ad_{G_m}$. 
In particular, there is an identification
\[
\momsp(\Dcal)=\{(\xi, m)\in \ad_G \times \Dcal \mid v_{\xi}(m)=0\}.
\]
\end{lemma}
Let us specialise even further: Fix a closed subgroup $Q\subseteq G$ and let $\Dcal= Q\backslash G$. The most important case is when $Q$ is a maximal $p$-toral subgroup of $\U(n)$.  %For $\xi\in\ad_G$ let $v_\xi$ be the fundamental vector field on $Q\backslash G$. It is defined by the equation $v_\xi(m)=\frac{d}{ds}\big|_{s=0}m\exp(s\xi)$. Then $v_\xi(m)$ is real analytic in $(m,\xi)$ and linear in $\xi$. The right translation $R_g$ by $g\in G$ satisfies $(R_g)_*v_\xi=v_{\xi*g}$.
By Example~\ref{example:product as twist} and Lemma~\ref{lemma: vector field identification}, we have identifications
\[
\momsp^{\momsp(Q\backslash G)}(X)=\momsp(X\times (Q\backslash G))= 
\{(\xi,x,m)\mid(\xi, x)\in\momsp(X),\ v_\xi(m)=0\}.
\]

%\begin{lemma}\label{lemma: zero set} 
%$v_\xi(m)=0$ if and only if $\xi\in\ad_{G_m}$. Consequently, for every compact $G$-space $X$,
%\[
%\momsp(X\times (Q\backslash G))=\{(\xi,x,m)\mid(\xi, x)\in\momsp(X),\ v_\xi(m)=0\}.
%\]
%\end{lemma}
%\begin{proof}
%By definition $(\xi, x, m)\in \momsp(X\times (Q\backslash G))$ if $\xi\in \ad_{G_{(x, m)}}$. Now the stabilizer of $(x, m)$ is the intersection of stabilizers $G_{x}\cap G_{m}$. It follows that $(\xi, x, m)\in \momsp(X\times (Q\backslash G))$ iff $(\xi, x)\in \momsp(X)$ and $\xi\in \ad_{G_m}$. The flow of $v_\xi$ is $s\mapsto m\exp(s\xi)$, so $v_\xi(m)=0$ if and only if $\exp(\reals\xi)\subseteq G_m$,,i.e.\ $\xi\in\ad_{G_m}$. 
%\end{proof}
We will now define a ``thickening'' of $\momsp(Q\backslash G)$, which in turn will be used to define a thickening of $\momsp^{\momsp(Q\backslash G)}(X)$.
We give $Q\backslash G$ the normal homogeneous metric induced by the $G$-invariant inner product on $\ad_G$; the metric is both  real analytic and $G$-invariant.
\begin{definition}\label{def:A1}
   Define $\momsp_1(Q\backslash G)=\{(\xi, m)\in \ad_G\times Q\backslash G\mid |v_{\xi}(m)|\le 1\}$. 
\end{definition}

Observe that $\momsp(Q\backslash G)\subset \momsp_1(Q\backslash G)$. Therefore we have closed inclusions
\[
\momsp^{\momsp(Q\backslash G)}(X)\subset \momsp^{\momsp_1(Q\backslash G)}(X)\subset \momsp(X)\times Q\backslash G
\]
where $\momsp^{\momsp_1(Q\backslash G)}(X)=\{ (\xi,x,m)\mid (\xi,x)\in \momsp(X), |v_\xi(m)|\leq 1 \}$.
Let us assume that $X$ is compact Hausdorff. By Lemma~\ref{lemma:compactification},
$\twist^{\momsp(Q\backslash G)}(X_+)$ can be identified with the one-point compactification of $\momsp^{\momsp(Q\backslash G)}(X)$, and there is a similar identification with $\momsp_1(Q\backslash G)$ instead of $\momsp(Q\backslash G)$. The closed inclusions above induce inclusions of one-point compactifications:
\[
\twist^{\momsp(Q\backslash G)}(X_+)\subset \twist^{\momsp_1(Q\backslash G)}(X_+)\subset \twist(X_+)\wedge Q\backslash G_+.
\] 
Upon taking smash product with $S^V$ we obtain the inclusion \[S^V\wedge\twist^{\momsp_1(Q\backslash G)}(X_+)\subset S^V\wedge \twist(X_+) \wedge Q\backslash G_+.\]

The next goal is to construct a map $\Gamma_X: \Sigma^\infty_G \twist(X_+)\to \Sigma^\infty_G \tau^{\momsp_1(Q\backslash G)}(X_+)$ which is the main part of the construction of the twisted transfer.
We begin by recalling the definition of the equivariant Becker--Gottlieb transfer.
Suppose $\Dcal$ is a compact smooth $G$-manifold. Choose a smooth $G$-equivariant embedding of $\Dcal$ into a representation $V$~\cite{Palais} with normal bundle $\nu$.
Choose a $G$-invariant inner product on $V$.
For $m\in \Dcal$ we regard $T_m(\Dcal)$ as a subspace of $V$, and we let $\nu_m\subseteq V$ be its orthogonal complement. We denote an element of $\nu\oplus T(\Dcal)$ as $(m, n, u)$ where $m\in \Dcal$, $n\in \nu_m$ and $u\in T_m(\Dcal)$.
By the equivariant tubular neighbourhood theorem (after rescaling the fibres), there is a smooth $G$-equivariant open embedding $t\colon\nu\to V$ with $t(m,0)=m$.
The equivariant Becker--Gottlieb (Pontryagin--Thom) transfer is the stable map induced by the composition
\[
\tr_\Dcal\colon S^V\xrightarrow{\ c\ }t(\nu)^+\xrightarrow{\ z\ }(\nu\oplus
T\Dcal)^+\underset{\cong}{\xrightarrow{e'}} S^V\wedge\Dcal_+,
\]
where $c$ is the collapse onto a tubular neighbourhood, $z$ is $t^{-1}$ composed with the zero section of
$T\Dcal$, and $e'(m,n,u)=(n+u,m)$~\cite{Becker-Gottlieb_bundles}, \cite[Chapter~IV]{LMS}.

Let $\Dcal = Q\backslash G$. We need a version of the above construction that is parametrized by $\twist(X_+)$ with image in $S^V \sm \tau^{\momsp_1(Q\backslash G)}(X_+)$. We 
replace the collapse map $S^V \sm \tau(X_+)\to \nu^+\sm \tau(X_+)$ with a deeper collapse $S^V\sm \twist(X_+)\to \Omega^+$ where
$$ \Omega\definedas\{(t(m,n),\xi,x)\in t(\nu)\times\momsp(X)\mid |v_\xi(m)|<1\}. $$
It is clear that $\Omega$ is an open subset of $V\times \momsp(X)$ and therefore the collapse map is well-defined. Then to define a map $\Omega^+ \to S^V \sm \twist^{\momsp_1(Q\backslash G)}(X_+)$
it suffices to
define a proper map $\Omega \to V\times \momsp^{\momsp_1(Q\backslash G)}(X)$
analogous to $e'\circ z$ above. The naive choice $(t(m,n),\xi,x) \mapsto (n,\xi,x,m)$ 
is not proper: it need not send a path in $\Omega$ approaching $|v_\xi(m)|=1$ to a path approaching infinity.

Let $h_0$ be the radial diffeomorphism $h_0(u)= u/(1-|u|)$ from the open unit ball of the tangent space
$T_m Q\backslash G$ onto the tangent space $T_m Q\backslash G$. Note that $|h_0(u)|\le r$ if and only if $|u|\le r/(1+r)$, and that $h_0$ commutes with linear isometries.

%For example, if $G=\U(n)$ and $Q=N(T)$, then $Q\backslash G$ is the space of unordered decompositions of $\complexes^n$ into $n$ orthogonal lines. The zero set of $v_\xi$ consists of those decompositions whose lines lie in eigenspaces of $\xi$.

\begin{definition}\label{construction: Gamma}
For a compact Hausdorff $G$-space $X$ define
$$ \Gamma_X: S^V\sm \twist(X_+)\too{c}\Omega^+ \too{e} S^V \sm \twist^{\momsp_1(Q\backslash G)}(X_+) $$
where $c$ is the collapse and $e$ is defined as
\[
e(t(m,n),\xi,x)=\Big(n+h_0(v_\xi(m)),\ \xi,\ x,\ m\Big),
\]
for $(t(m,n),\xi,x)\in \Omega$.
\end{definition}

The embedding $Q\backslash G \subseteq V$ need not be length-preserving, so in order to check continuity in Lemma~\ref{lemma: Gamma} we need to be able to compare the metrics.
We measure the length of tangent vectors $u\in T_m(Q\backslash G)$ with the normal homogeneous metric on $Q\backslash G$ defined above. We measure normal vectors $n\in\nu_m$ with the norm of $V$. Since $Q\backslash G$ is compact, there is a constant $\kappa\ge1$ such that
\begin{equation}\label{eq: e bounded}
|n|\le \kappa\,|n+u|_V \ \text{ and } \ |u|\le \kappa\,|n+u|_V \text{ for all } m\in Q\backslash G,\ n\in\nu_m,\ u\in T_m.
\end{equation}

\begin{lemma}\label{lemma: Gamma}
For a compact Hausdorff $G$-space $X$,
$\Gamma_X$ is a well-defined, continuous, based $G$-map which is natural for $G$-maps $X\to X'$.
%and
%for $\xi=0$ it restricts to the ordinary transfer 
%\[
%X_+ \wedge \tr_{Q\backslash G}\colon S^V \wedge X_+ \to S^V \wedge X_+ \wedge Q\backslash G_+
%\]
\end{lemma}
\begin{proof}
The subspace $\Omega \subseteq V\times \momsp(X)$ is $G$-invariant and is open since $t(\nu)$ is open in $V$, so the corresponding collapse $S^V \sm \tau(X_+)\to \Omega^+$ is continuous and $G$-equivariant.
Since $|v_\xi(m)|<1$ on $\Omega$, $e$ takes values in $V\times\momsp^{\momsp_1(Q\backslash G)}(X)$.
Moreover $e$ is continuous and $G$-equivariant as a map out of $\Omega$ because it is a composite
of $G$-equivariant continuous maps ($t^{-1}$, the vector field $v$, $h_0$, and addition in
$V$).

%\emph{Step 2: a criterion for continuity.} Let $W$ and $P$ be locally compact Hausdorff spaces, let $\Omega\subseteq W$ be open, and let $F\colon W^+\to P^+$ be a function that is continuous on $\Omega$ and sends $W^+\smallsetminus\Omega$ to the base point. Then $F$ is continuous provided that $F^{-1}(C)$ is compact for every compact subset $C\subseteq P$. Indeed, preimages of open subsets of $P$ are open subsets of $\Omega$. Moreover, every neighbourhood of the base point of $P^+$ contains one of the form $P^+\smallsetminus C$ with $C$ compact, and its preimage $W^+\smallsetminus F^{-1}(C)$ is open, because $F^{-1}(C)$ is compact and hence closed in the Hausdorff space $W^+$.

To finish the proof that $e$ is continuous on its full domain it
is enough to prove that for every compact subset $C\subseteq V\times\momsp^{\momsp_1(Q\backslash G)}(X)$, $e^{-1}(C)$ is compact. Choose $R>0$ such that $|w|_V\le R$ and $|\xi|\le R$ for all $(w,\xi,x,m)\in C$. Suppose $(y,\xi,x)\in\Omega$, $y=t(m,n)$, and $e(y,\xi,x)\in C$. Then $|n+h_0(v_\xi(m))|_V\le R$, so by~\eqref{eq: e bounded} we have $|n|\le \kappa R$ and $|h_0(v_\xi(m))|\le \kappa R$. The latter means $|v_\xi(m)|\le \kappa R/(1+\kappa R)$. Also $|\xi|\le R$. Hence $e^{-1}(C)$ is contained in
\[
K\definedas\{(t(m,n),\xi,x)\in V\times\momsp(X)\mid |n|\le \kappa R,\ |\xi|\le R,\ |v_\xi(m)|\le \kappa R/(1+\kappa R)\}.
\]
The set $K$ is compact. It is a closed subset of $t(D_{\kappa R}\nu)\times\{|\xi|\le R\}\times X$, where $D_{\kappa R}\nu$ denotes the disc bundle of radius $\kappa R$, which is compact because $Q\backslash G$ is. Moreover $K\subseteq\Omega$, because $\kappa R/(1+\kappa R)<1$. Since $e$ is continuous on $K$, the set $e^{-1}(C)=(e|_K)^{-1}(C)$ is closed in $K$, hence compact. We have proved that $e$ is continuous, and hence so is $\Gamma_X$. It is based by construction. Since the maps $c$, $t$, and $e$ are $G$-equivariant, it follows that $\Gamma_X$ is $G$-equivariant. %Hence $\Gamma_X(yg,\xi*g,xg)=\Gamma_X(y,\xi,x)g$.

Naturality of $\Gamma_X$ is also straightforward. Indeed, a $G$-map $f\colon X\to X'$ induces the map $(\xi,x,m)\mapsto(\xi,f(x),m)$ on $\momsp$. Directly from the formula, $\Gamma_{X'}$ composed with the map induced by $f$ on $S^V\wedge\twist(X_+)$ equals $\Gamma_X$ followed by the map induced by $f$ on $S^V\wedge\twist^{\momsp_1(Q\backslash G)}(X_+)$.
\end{proof}

%Finally, let us consider the case $\xi=0$. There $v_0=0$ and $h_0(0)=0$, so $\Gamma_X(t(m,n),0,x)=(n,0,x,m)$. This is the collapse $c$ followed by the zero section of $T(Q\backslash G)$, i.e.\ $X_+\wedge \tr_{Q\backslash G}$.
\begin{remark} \label{rem: one parameter}
    In Theorem~\ref{theorem: twisted transfer} we will use the following one-parameter version of $\Gamma_X$. For $s\in[0,1]$ let $\Gamma^s_X$ be defined in the same way, with $v_\xi$ replaced by $s\,v_\xi$, regarded as a map into $S^V\wedge\twist(X_+)\wedge Q\backslash G_+=(V\times\momsp(X)\times Q\backslash G)^+$. The argument above, applied to $W=[0,1]\times V\times\momsp(X)$ and with $K$ replaced by
\[
\{(s,t(m,n),\xi,x)\mid |n|\le \kappa R,\ |\xi|\le R,\ s|v_\xi(m)|\le \kappa R/(1+\kappa R)\},
\]
shows that $(s,z)\mapsto\Gamma^s_X(z)$ is continuous on $[0,1]_+\wedge S^V\wedge\twist(X_+)$. This continuity in $s$ is used below in the proof of Theorem~\ref{theorem: twisted transfer}(2).
\end{remark}

Next we want to show that $\momsp^{\momsp_1(Q\backslash G)}(X)$ and
$\momsp^{\momsp(Q\backslash G)}(X)$ are equivalent. We will use the following
classical result. For $c\in \reals$ write $\{ f\leq c \} \definedas f^{-1}((-\infty,c])$.

\begin{lemma}[\Lojasiewicz, Duistermaat]\label{lemma: Lojasiewicz}
Let $A$ be a compact real-analytic manifold with a Riemannian metric, on which a compact Lie group
$\Lambda$ acts isometrically. Let $f\ge0$ be a $\Lambda$-invariant real-analytic function with zero set
$P$, and let $\varphi_t$ be the flow of $-\nabla f$. Then there is $c_0>0$ with the following
properties.
\begin{itemize}
\item For every $a\in\{f\le c_0\}$, the limit $\varphi_\infty(a)=\lim_{t\to\infty}\varphi_t(a)$ exists
and lies in $P$.
\item The map $R\colon\{f\le c_0\}\times[0,1]\to\{f\le c_0\}$ given by
$R(a,s)=\varphi_{s/(1-s)}(a)$ for $s<1$ and $R(a,1)=\varphi_\infty(a)$ is continuous and
$\Lambda$-equivariant.
\item Writing $R_s(\whatever)$ for $R(\whatever, s)$, we have $R_0=\id$, $f\circ R_s\le f$ for all $s$, $R_s|_P=\id$, and $R_1$ takes values in $P$.
\end{itemize}
\end{lemma}

\begin{proof}%[Alternate proof, v2]
Observe that every point $x\in P$ is a critical point of $f$ with $f(x)=0$.
We use \cite[Theorem A.3]{woodward} (see also~\cite[Section 2]{Lerman}), which (under hypotheses stated below) says that
the negative gradient extends to a deformation retraction $W_0 \x [0,1]\to P$
where 
$$ W_0 = \{ a\in A \mid \lim_{t\to \infty}\varphi_t(a)\text{ exists and }
f(\lim_{t\to \infty}\varphi_t(a)) = 0  \}. $$
We must check the hypotheses, show that $\{ f\leq c_0 \} \subseteq W_0$ for
suitable $c_0$, and check the remaining items in the last bullet point.

\emph{Hypotheses:} To satisfy the hypothesis it suffices to find $\alpha\in (0,1)$,
$C> 0$, and an open set $U\supseteq P$ such that
\begin{equation}\label{eq:Lojasiewicz}\|\nabla f(y)\|\geq Cf(y)^{\alpha}\end{equation}
for all $y\in U$.
This holds pointwise
by the \Lojasiewicz{} gradient inequality~\cite{Lojasiewicz-1963}, in the form
of~\cite[Theorem~A.1 and the remark following it]{woodward}: for all $x\in P$ there are a neighbourhood $U_x$ of $x$ and constants $C_x>0$,
$\alpha_x\in [{1\over 2},1)$ that satisfy \eqref{eq:Lojasiewicz}. For the uniform version,
cover the compact
set $P$ by finitely many such $U_i$, and put $\alpha=\max\alpha_i$, $C=\min C_i$ and
$U=\bigcup U_i\cap\{f<1\}$. Then $\|\nabla f\|\geq Cf^\alpha$ on $U$.

\emph{Sublevel set contained in $W_0$:} First we find $c_0 >0$ such that $\{ f\leq
c_0\} \subseteq U$ where $U$ is defined above. The set $A\smallsetminus U$ is
compact and $f>0$ on it. Choose $0<c_0<\min(1,\min_{A\smallsetminus U}f)$; then
$\{f\le c_0\}\subseteq U$. The flow exists for all $t\ge0$ because $A$ is
compact, and $f$ is non-increasing along it. So $\{f\le c_0\}$ is invariant
under $\varphi_t$ for $t\ge0$. To show $\{ f\leq c_0 \}\subseteq W_0$, let $a\in
\{ f\le c_0 \}$. Then $\lim f(\varphi_t(a))$ exists because it is non-increasing
and bounded below by 0, and equals zero because otherwise \eqref{eq:Lojasiewicz}
would give a positive lower bound on $\|\nabla f\|^2$, forcing $\lim_t
f(\varphi_t(a))=-\infty$.
Then \cite[Theorem A.3(a)]{woodward} says that $\lim_{t\to
\infty}\varphi_t(a)$ exists, and continuity of $f$ implies $f(\lim_{t\to
\infty}\varphi_t(a))=0$. Thus $a\in W_0$.

Thus by \cite[Theorem A.3]{woodward} the negative gradient flow extends
uniquely to a map $\tilde{R}:\{ f\leq c_0 \} \x [0,\infty]\to \{ f\leq c_0 \}$ which is a
deformation retract onto $P$.
Define $R$ by reindexing $\tilde{R}$. 
Since $f$ is nonincreasing along the flow and at $s=1$ by continuity, $f\circ
R_s\leq f$ and this is a strong deformation retract; this implies
the properties $R_0 = \id$, $R_s|_P = \id$,
and $\mathrm{Im}(R_1)\subseteq P$.
Since $f$ and the metric are $\Lambda$-invariant, $\nabla f$ is $\Lambda$-equivariant, and so are
$\varphi_t$, $\varphi_\infty$ and $R$.
\end{proof}

\begin{proposition}\label{prop: tube}
For every $G$-CW complex $X$, the natural map
\[
j_X\colon \twist^{\momsp(Q\backslash G)}(X_+)\to \twist^{\momsp_1(Q\backslash G)}(X_+)
\]
induced by inclusion $\momsp(Q\backslash G) \subseteq \momsp_1(Q\backslash G)$ is an equivalence.
%For a closed subgroup $K\subseteq G$ put
%\begin{gather*}
%Q_K\definedas\{(m,\xi)\in Q\backslash G\times\ad_K\mid v_\xi(m)=0\},\\
%Q^1_K\definedas\{(m,\xi)\in Q\backslash G\times\ad_K\mid|v_\xi(m)|\le1\}.
%\end{gather*}
%The inclusion $j_K\colon Q_K^+\to(Q^1_K)^+$ of one-point compactifications is an
%$N_G(K)$-homotopy equivalence. Consequently, for every finite $G$-CW complex $X$ the inclusion
%$j_X\colon \momsp^{\momsp(Q\backslash G)}(X)^+\to(\momsp^{\momsp_1(Q\backslash G)}(X))^+$ is a $G$-homotopy equivalence.
\end{proposition}

\begin{proof}
By Proposition~\ref{prop:tau_ad}, both functors are derived left Kan extensions from the pointed orbit category $\OrbCat{G}_*$. It follows that it is enough to prove the proposition when $X=K\backslash G$, where $K$ is an arbitrary closed subgroup of $G$.

By Lemma~\ref{lem:restriction to orbits} there is a natural homeomorphism  
$
\twist^{\momsp(Q\backslash G)}(K\backslash G_+)\cong Q_K^+ \wedge_K G_+
$
where $Q_K=\{(\xi, m)\in \ad_K\times Q\backslash G\mid v_\xi(m)=0\}$. Likewise
$
\twist^{\momsp_1(Q\backslash G)}(K\backslash G_+)\cong  (Q^1_K)^+ \wedge_K G_+
$, where $Q^1_K=\{(\xi, m)\in \ad_K\times Q\backslash G\mid |v_\xi(m)|\le 1\}$. Therefore, it is enough to show that the induced map $j:Q_K^+ \to (Q^1_K)^+$ is a $K$-equivariant equivalence for every $K$.
If $\ad_K=0$ both sides equal $Q\backslash G_+$, so assume not.
We will construct maps $\rho^s: Q_K^1 \to Q_K^1$ for $s\in [0,1]$ such that
$\mathrm{Im}(\rho^1) \subseteq Q_K$, and show that $\rho^1$ is a homotopy
inverse to inclusion.
%that there is an $N_G(K)$-equivariant equivalence.

Apply Lemma~\ref{lemma: Lojasiewicz} to
$\Lambda=N_G(K)$, $A=S(\ad_K)\times Q\backslash G$ (where $S(\ad_K)$ is the unit sphere of $\ad_K$) and
$f(\eta, m)=|v_\eta(m)|^2$; this gives a constant $c_0 > 0$ and a continuous
family of $N_G(K)$-equivariant maps $R_s: \{ f\leq c_0 \} \to \{ f\leq c_0 \}$
such that $R_0 = \id$, $f\circ R_s \leq f$, $R_s|_P = \id$, and
$\mathrm{Im}(R_1)\subseteq P$ where $P=f^{-1}(0)$.

Write the points of $\ad_K\times Q\backslash G$ as $(r\eta, m)$ with $r\ge0$ and $\eta\in S(\ad_K)$. Since $v$ is
linear in $\xi$, $(r\eta, m)\in Q_K$ if and only if $r=0$ or $(\eta, m)\in P$. Similarly,
$(r\eta, m)\in Q^1_K$ if and only if $r=0$ or $f(\eta,m)\le r^{-2}$ and so
for $(r\eta, m)\in Q_K^1$ with $r\neq 0$, $R_s(\eta, m)$ is defined if $r^{-2}\leq c_0$.

Fix $r_0$ with $r_0^{-2}\le c_0$. For $r\ge r_0$ and $s\in[0,1]$ write
$(\eta_s, m_s)=R_s(\eta, m)$. Define $\rho^s\colon Q^1_K\to Q^1_K$ as follows
\[
\rho^s(r\eta, m)=
\begin{cases}
(0, m), & r\le r_0,\\[2pt]
\big(0, m_{2s(r/r_0-1)}\big), & r_0\le r\le\tfrac32r_0,\\[2pt]
\big((4r-6r_0)\,\eta_s, m_s\big), & \tfrac32r_0\le r\le2r_0,\\[2pt]
\big(r\eta_s, m_s\big), & r\ge2r_0.
\end{cases}
\]
The pieces agree on overlaps. The maps $\rho^s$ are $N_G(K)$-equivariant, and proper because they
preserve $r$ for $r\ge2r_0$; so they extend to one-point compactifications. They land in $Q^1_K$,
because $f(\eta_s, m_s)\le f(\eta, m)\le r^{-2}$ and $4r-6r_0\le r$ on $[\tfrac32r_0,2r_0]$.

Since $(\eta_1, m_1)\in P$, the map $\rho^1$ takes values in $Q_K$. Write $\rho$
for $\rho^1$ with codomain restricted to $Q_K$.
In order to show that $\rho$ is a homotopy inverse to inclusion, we will first
show that $\rho^0 \simeq \id_{Q^1_K}$. Since $R_0 = \id$, observe that we can
write $\rho^0(r\eta,m)=(\phi(r)\eta,m)$ for a
function $\phi$ with $0\le\phi(r)\le r$ and $\phi(r)=r$ for $r\ge2r_0$. 
Define $\phi_t=(1-t)\phi+t\,\id$.
Then there is a linear homotopy $H_t(r\eta,m)=(\phi_t(r)\eta,m)$
from $\rho^0:Q_K^1\to Q_K^1$ to $\id_{Q_K^1}$ that preserves $Q_K$. It is the
identity for $r\ge2r_0$, so it extends to one-point compactifications. It is
$K$-equivariant because it only rescales $\xi$.

Let $j:Q_K^+\to (Q_K^1)^+$ denote the inclusion.
Then $j\circ \rho = \rho^1 \simeq \rho^0$ via the family $\rho^s$ and
$\rho^0\simeq \id$ from $H$ above. In the other direction, $\rho \circ j = \rho^1|_{Q_K}
= \rho^0|_{Q_K}$ since $R_s|_P = \id$ for all $s$, and $\rho^0|_{Q_K} \simeq
\id$ via $H$ above.
\end{proof}

This allows us to make the main definition in this section.
\begin{definition}\label{def: twisted transfer}
For a finite $G$-CW complex $X$, the \emph{twisted transfer} is the following equivariant stable map (remember that $\twist(X\times Q\backslash G_+)=\twist^{\momsp(Q\backslash G)}(X_+)$).
\[
T_X\definedas\Sigma^{-V}\big((S^V\wedge j_X)^{-1}\circ\Gamma_X\big)\colon
\Sigma^\infty_G\twist(X_+)\longrightarrow\Sigma^\infty_G \twist(X\times Q\backslash G_+).
\]
\end{definition}

\subsection{The generalized transfer condition}\label{sec:B-conclusion}
In this section we study the effect of $T_X$ from Definition~\ref{def: twisted transfer} on the Atiyah--Hirzebruch spectral sequence from Section~\ref{sec:vanishing}, which depends on a
fixed spectrum $Y$. Recall $h(A)=(A\wedge Y)_{\hobased G}$, and the Atiyah--Hirzebruch spectral sequence associated to the homology theory $X\mapsto h_* \Sigma^\infty_G \tau(X_+)$ has the form
$$ E^2_{s,t} \cong H^G_s(X;\Mad_t) \Rightarrow \pi_{s+t}((\Sigma^\infty_G \tau(X_+)\sm Y)_{\hobased G}) $$
where $\Mad$ is the coefficient system $\Mad_t(H\backslash G) \cong \pi_t((\tau(H\backslash G_+)\sm Y)_{\hobased G})$.

In this section we show that the twisted transfer map $T_X$ from Definition~\ref{def: twisted transfer} induces a map on Atiyah--Hirzebruch $E^2$-terms and study the properties of the induced map, culminating in the main results Theorem~\ref{theorem: retraction} and Corollary~\ref{corollary: twisted transfer condition}. First we need a definition.

\begin{definition}\label{def:euler}
Given a compact smooth $G$-manifold $\Dcal$,
define
$[\Dcal]\in\pi^G_0(S)$ to be the composite of $\tr_\Dcal:\Sigma^\infty_G S^0\to \Sigma^\infty_G\Dcal_+$ with the collapse
$\varepsilon\colon\Dcal_+\to S^0$. Its underlying degree is the Euler characteristic
$\chi(\Dcal)$~\cite{Becker-Gottlieb_bundles}.
\end{definition}

Let us also recall the following standard fact about maximal $p$-toral subgroups:
\begin{lemma}\label{lemma: chi prime to p}
If $P\subseteq G$ is a maximal $p$-toral subgroup, then $\chi(P\backslash G)$ is prime to $p$.
\end{lemma}
\begin{proof}
The identity component $T=P_0$ is a maximal torus, and $P/T$ is a Sylow $p$-subgroup of
$W=N_G(T)/T$ (see e.g.~\cite{JMO}). Since $G=G_0N_G(T)$ and $\chi(T\backslash G_0)=|W_{G_0}(T)|$
\cite{Hopf-Samelson}, we get $\chi(T\backslash G)=|W|$. The map $T\backslash G\to P\backslash G$ is
a finite covering with fibre $P/T$, so $\chi(P\backslash G)=|W|/|P/T|$, which is prime to $p$.
\end{proof}

In the next theorem we state the main properties of $T_X$ that will be needed in Theorem~\ref{theorem: retraction}.
The closed inclusions $\momsp^{\momsp(Q\backslash G)}(X)\subseteq \momsp^{\momsp_1(Q\backslash G)}(X)\subseteq Q\backslash G\times\momsp(X)$ induce maps
\[
\twist^{\momsp(Q\backslash G)}(X_+)\xrightarrow{j_X} \twist^{\momsp_1(Q\backslash G)}(X_+)\xrightarrow{\iota^1_X} \twist(X_+)\sm  Q\backslash G_+,
\]
natural in $X$, with $\iota^1_X\circ j_X=\iota_X$. The map 
$\varepsilon\colon Q\backslash G_+\to S^0$ induces a map $\twist(\mathrm{pr})=(\id\sm \varepsilon)\circ\iota_X\colon \twist^{\momsp(Q\backslash G)}(X_+)\to \twist(X_+)$.

\begin{theorem}\label{theorem: twisted transfer}
The twisted transfer map $T_X$ from Definition~\ref{def: twisted transfer} has the following properties.
\begin{enumerate}
\item $T_X$ is natural in $X$ for $G$-maps.
\item $\Sigma^\infty_G\iota_X\circ T_X\simeq\tr_{Q\backslash G}\wedge\id$. In words, the twisted transfer lifts the classical
transfer.
\item $\twist(\mathrm{pr})\circ T_X\simeq[Q\backslash G]\cdot\id$.
\item If $\chi(Q\backslash G)$ is invertible on $\pi_*Y$, then
$h([Q\backslash G]\cdot\id_{\twist(K\backslash G_+)})$ is an equivalence for all closed subgroups $K\subseteq G$.
\end{enumerate}
\end{theorem}

\begin{proof}
(1) follows from Lemma~\ref{lemma: Gamma} and the naturality of $j$.

(2) The one-parameter version $\Gamma^s_X$ of $\Gamma_X$ defined in Remark~\ref{rem: one parameter} gives the desired homotopy.

(3) follows from (2) and $\varepsilon\circ\tr_{Q\backslash G}=[Q\backslash G]$.

(4) We have $h(\twist(K\backslash G_+)\wedge[Q\backslash G])\simeq(S^{\ad_K}\wedge[Q\backslash G]|_K\wedge Y)_{\hobased K}$.
The underlying non-equivariant map of $S^{\ad_K}\wedge[Q\backslash G]|_K\wedge Y$ is multiplication by the
underlying degree $\chi(Q\backslash G)$ of $[Q\backslash G]$, which is an equivalence by assumption. Homotopy orbits
preserve underlying equivalences.
\end{proof}

\begin{theorem}\label{theorem: retraction}
Let $Q\subseteq G$ be a closed subgroup such that $\chi(Q\backslash G)$ is invertible on $\pi_*Y$, and
let $X$ be a $G$-CW complex. There are homomorphisms
\begin{gather*}
T_*\colon H^G_s(X;\Mad_t)\to H^G_s(X \times Q\backslash G;\Mad_t)\cong H^Q_s(X\!\downarrow^G_Q;\Mad_t|_Q),\\
\mathrm{pr}_*\colon H^G_s(X\times Q\backslash G;\Mad_t)\to H^G_s(X;\Mad_t),
\end{gather*}
natural in $X$, such that $\mathrm{pr}_*\circ T_*$ is an isomorphism. Here $\mathrm{pr}_*$ is induced by the
projection.
\end{theorem}

\begin{proof}
Let us assume for the proof that $X$ is finite. For arbitrary $X$ pass to colimits over finite subcomplexes. 

It is well-known that $X\times Q\backslash G$ has the $G$-homotopy type of a
finite $G$-CW complex. One way to establish this is to first note that by~\cite{Illman_Restriction}, the restriction of $X$ to $Q$ has the $Q$-homotopy type of a finite $Q$-CW complex, and then conclude that $X\times Q\backslash G\cong X\times_Q G$ has the homotopy type of a finite $G$-CW complex.

%Each $Q\backslash G\times K\backslash G$ is a compact smooth $G$-manifold, so $X'$ can be chosen such that the projection to $X$ is cellular.
Choose $G$-homotopy equivalences in both directions $X\times Q\backslash G \simeq X'$ where $X'$ is a $G$-CW complex. Since $\twist$ is a homotopy functor, we obtain homotopy equivalences $\twist((X\times Q\backslash G)_+)\simeq \twist(X'_+)$.
Use the twisted cell filtration (Lemma~\ref{lemma: twisted subspaces}) of
\[
\Sigma^\infty_G\twist(X_+)\quad\text{and}\quad
\Sigma^\infty_G\twist(X'_+)\simeq\Sigma^\infty_G \twist\left((X\times Q\backslash X)_+\right).
\]
By (the last line of) Remark~\ref{rem:AH}, the $E_2$ terms of the spectral sequences for calculating $h_*(\Sigma^\infty_G \twist(X_+))$ and $h_*(\Sigma^\infty_G \twist(X\times Q\backslash G_+))$ from their twisted cell filtrations are canonically isomorphic to $H^G_s(X;\Mad_t)$ and $H^G_s(X\times Q\backslash G;\Mad_t)$ respectively.

By Proposition~\ref{prop: twisted cellular}(1), $T_X$ is homotopic to a filtered map. Define $T_*$ to be the induced map on $E^2$-terms. Similarly, the projection is homotopic to a filtered map
and induces $\mathrm{pr}_*$ on $E^2$ terms. By Proposition~\ref{prop: twisted cellular}(2) and
Theorem~\ref{theorem: twisted transfer}(3), $\mathrm{pr}_*\circ T_*$ is the map induced on $E^2$ by
$[Q\backslash G]\cdot\id$. By Theorem~\ref{theorem: twisted transfer}(4) that map is already an
isomorphism on $E^1$, hence also on $E^2$.

%The identification with $Q$-equivariant Bredon homology is the usual induction-restriction isomorphism~\cite[Lemma~4.6]{ADL3}.
%Naturality follows from Theorem~\ref{theorem: twisted transfer}(1) and Proposition~\ref{prop: twisted
%\%cellular}(2). For arbitrary $X$ pass to the colimit over finite subcomplexes.
\end{proof}

\begin{corollary}\label{corollary: twisted transfer condition}
Suppose that $Y$ is $p$-local. Then for every compact Lie group $G$ the coefficient
system $\Mad_t$ satisfies the generalized transfer condition for $p$
(Definition~\ref{def:generalized transfer condition}). In particular, for every closed subgroup
$K\subseteq G$, the system $\Mad_t|_K$ satisfies it with respect to a maximal $p$-toral subgroup
of $K$.
\end{corollary}
\begin{proof}
For $G$-CW complexes, this is Theorem~\ref{theorem: retraction} together with Lemma~\ref{lemma: chi
prime to p}. For general $G$-spaces, use CW approximation and the weak invariance of Bredon
homology. The second statement follows from Lemma~\ref{lemma: Mad restricts}.
\end{proof}

\begin{remark}
Taking $X=*$ in Theorem~\ref{theorem: retraction}, the spectral sequence collapses so the theorem implies that assuming $\chi(Q\backslash G)$ is invertible in $\pi_*(Y)$,  $\pi_*((S^{\ad_G}\wedge Y)_{\hobased G})$ is
a retract of $\pi_*((S^{\ad_Q}\wedge Y)_{\hobased Q})$. This is a twisted form of the
Becker--Gottlieb splitting of $\Sigma^\infty BG_+$ off $\Sigma^\infty BQ_+$~\cite{Becker-Gottlieb_bundles}.
\end{remark}

\bibliographystyle{alpha}
\bibliography{FQ-bibliography.bib}

\end{document}

%% file: FQ-macro-file.tex
\usepackage{amscd}
\usepackage{amssymb}
\usepackage{amsmath}
\usepackage{graphicx}
\usepackage{hyperref}
\usepackage{marginnote}
\usepackage{mathtools}
\usepackage{relsize}
\usepackage{scalefnt}
\usepackage{soul}
\usepackage[dvipsnames,svgnames]{xcolor}
\usepackage{mathabx}
\usepackage{bbm}
\usepackage{etoolbox} % for the sake of an optional argument in \momsp
\usepackage{tikz}
\usetikzlibrary{arrows.meta}
\usetikzlibrary{matrix}
\usepackage[top = 1.5in, bottom = 1.5in, left = 1.5in, right=1.5in, marginparwidth=1.3in]{geometry}
\usepackage[all]{xypic}

\numberwithin{equation}{section}

\theoremstyle{plain} %% This is the default, anyway
\newtheorem{theorem}[equation]{Theorem}
\newtheorem{lemma}[equation]{Lemma}

\newtheorem{proposition}[equation]{Proposition}
\newtheorem{corollary}[equation]{Corollary}

\theoremstyle{definition}
\newtheorem{definition}[equation]{Definition}
       \newcommand{\defining}[1]{{\emph{#1}}}
       \newcommand{\definedas}{:=}

\newtheorem{notation}[equation]{Notation}
\newtheorem{examples}[equation]{Examples}
\newtheorem{example}[equation]{Example}

\newtheorem{remark}[equation]{Remark}
\newtheorem*{remark*}{Remark}

\newtheorem*{remarks*}{Remarks}
\renewcommand{\bar}{\widebar} % Kathryn and I (Eva) both prefer wide bars, I think?

\newcommand{\pdash}{$p$\kern1.3pt-}
\newcommand{\twodash}{$2$\kern1.3pt-}

\def\doCal#1{%
\ifx#1\doAllCalEnd\def\doAllCal{\relax}\else%
 \expandafter\edef\csname#1cal\endcsname{{\noexpand\mathcal #1}}\fi}
\def\doAllCal#1{\doCal#1\doAllCal}
\doAllCal ABCDEFGHIJHKLMNOPQRSTUVWXYZ\doAllCalEnd

\def\doBar#1{%
\ifx#1\doAllBarEnd\def\doAllBar{\relax}\else%
 \expandafter\edef\csname#1bar\endcsname{{\noexpand\overline{#1}}}\fi}
\def\doAllBar#1{\doBar#1\doAllBar}
\doAllBar ABCDEFGHIJHLMNOPQRSTUVWXYZabcdefghijhlmnopqrstuvwxyz\doAllBarEnd
\def\doWiggle#1{%
\ifx#1\doAllWiggleEnd\def\doAllWiggle{\relax}\else%
 \expandafter\edef\csname#1wiggle\endcsname{{\noexpand\tilde{#1}}}\fi}
\def\doAllWiggle#1{\doWiggle#1\doAllWiggle}
\doAllWiggle ABCDEFGHIJHLMNOPQRSTUVWXYZabcdefghijklmnopqrstuvwxyz\doAllWiggleEnd
\def\doBold#1{%
\ifx#1\doAllBoldEnd\def\doAllBold{\relax}\else%
 \expandafter\edef\csname#1bold\endcsname{{\noexpand\bf #1}}\fi}
\def\doAllBold#1{\doBold#1\doAllBold}
\doAllBold ABCDEFGHIJHKLMNOPQRSTUVWXYZabcdefghijklmnopqrstuvwxyz\doAllBoldEnd

\makeatletter
\newcommand{\switchmargin}{
\if@reversemargin
\normalmarginpar
\else
\reversemarginpar
\fi
}
\makeatother

\newcommand{\highlighteva}[1]{\ifmmode{\text{\sethlcolor{Lavender}\hl{$#1$}}}\else{\sethlcolor{Lavender}\hl{#1}}\fi}

\definecolor{llgray}{RGB}{230,230,230}
\newcommand{\highlight}[1]{\ifmmode{\text{\sethlcolor{llgray}\hl{$#1$}}}\else{\sethlcolor{llgray}\hl{#1}}\fi}
\makeatletter
\newcommand{\switchmarginpar}{
\if@reversemargin
\normalmarginpar
\else
\reversemarginpar
\fi
}
\makeatother

\DeclareMathOperator{\ad}{ad}
\DeclareMathOperator{\Barr}{Bar}
\DeclareMathOperator{\BU}{BU}

\DeclareMathOperator*{\colim}{colim}
\DeclareMathOperator{\EU}{EU}

\DeclareMathOperator{\Fun}{Fun}

\DeclareMathOperator{\Gr}{Gr}
\DeclareMathOperator{\gr}{gr}

\newcommand{\hocolim}{\operatorname{hocolim}}
\DeclareMathOperator{\Hom}{Hom}

\DeclareMathOperator{\id}{id}
\newcommand{\Id}{\mathrm{Id}}
\DeclareMathOperator{\map}{map}
\DeclareMathOperator{\Nerve}{{\mathcal N}}
\DeclareMathOperator{\NerveDiamond}{{\Nerve^\diamond}\!\!}

\DeclareMathOperator{\op}{{op}}
\DeclareMathOperator{\Sp}{Sp}

\DeclareMathOperator{\U}{U}

\DeclareMathOperator{\tr}{tr}
\DeclareMathOperator{\transferfunctor}{\text{\reflectbox{$\Sigma$}}}

\newcommand\restrict[2]{{% we make the whole thing an ordinary symbol
  \left.\kern-\nulldelimiterspace % automatically resize the bar with \right
  #1 % the function
  \vphantom{\big|} % pretend it's a little taller at normal size
  \right|_{#2} % this is the delimiter
  }}

\newcommand{\unset}[1]{{\bf{#1}}}
\newcommand{\one}{{\underline{\unset{1}}}}

\newcommand{\reals}{{\mathbb{R}}}
\newcommand{\integers}{{\mathbb{Z}}}
\newcommand{\naturals}{{\mathbb{N}}}

\newcommand{\complexes}{{\mathbb{C}}}
\newcommand{\field}{{\mathbb{F}}}
\newcommand{\Upk}{U\kern-2.5pt\left(p^{k}\right)}
\newcommand{\Uof}[1]{U\kern-2pt\left(#1\right)}

\newcommand{\Funitary}{\Fcal_{U}}

\newcommand{\hobased}{{\tilde{h}}}

\newcommand{\whatever}{\text{\,--\,}}

\newcommand{\realize}[1]{\left|#1 \right|}
\newcommand{\linearization}[1]{D{#1}}
\newcommand{\filter}[1]{\filtername_{#1}}
\newcommand{\filtername}{\Rcal}

\newcommand{\filmod}[2]{
{\Qcal_{#1} 
}}

\newcommand{\catname}[1]{{\normalfont\textbf{#1}}}  
\newcommand{\Top}{\catname{Top}}
\newcommand{\Topstar}{\Top_{*}}
\newcommand{\Topfilt}{\Top^{\mathrm{filt}}}
\newcommand{\Topgr}{\Top_*^{\mathrm{gr}}}

\newcommand{\Ab}{\catname{Ab}}
\newcommand{\Finstar}{\catname{Fin}_*}

\newcommand{\Fininj}{{\mathbf \Lambda}}
\newcommand{\Finiso}{{\mathbf \Sigma}}

\newcommand{\quotientspace}[2]{\Qcal_{#1}{#2}}
\newcommand{\Qplus}{\Qcal_+}

\newcommand{\monad}[1]{\Ccal_{#1}}
\newcommand{\grmonad}{\Ccal^{\gr}}
\newcommand{\grmonadG}{\Ccal^{\mathbf{G},\gr}}
\newcommand{\grmonadS}{\Ccal^{\Finiso,\gr}}
\newcommand{\grmonadU}{\Ccal^{\mathbf{U},\gr}}
\newcommand{\Comm}{{\operatorname{Comm}}}
\newcommand{\LinIsom}{{\mathrm L}}
\newcommand{\LinIsomOper}{\Lbold}

\newcommand{\onetriv}{\mathbbm{1}}

\newcommand{\OrbCat}[1]{{{\Ocal}_{#1}}}

\newcommand{\PropPartPos}{{\mathbf P}}
\newcommand{\PartPos}{{\widetilde \PropPartPos}}
\newcommand{\PropDecPos}{{\mathbf L}}
\newcommand{\DecPos}{{\widetilde \PropDecPos}}
\newcommand{\DecPosOrd}{{\mathbf L}^{\text{ord}}}

\newcommand{\Partitions}[1]{\Sigma \Pcal_{#1}^\diamond}
\newcommand{\Decompositions}[1]{{\Lcal_{#1}^\diamond}}
\newcommand{\TwistedDec}[1]{\twist(\Decompositions{#1})}%^{\tau_{\ad_{#1}}}}

\usepackage{hyperref}
\hypersetup{colorlinks=true,linkcolor=violet,citecolor=purple} % I don't care about colors; I just think the defaults are ugly --Eva

\newcommand{\sm}{\wedge}
\newcommand{\x}{\times}
\renewcommand{\atop}[1]{{\let\scriptstyle\textstyle\let\scriptscriptstyle\scriptstyle\substack{#1}}}
\newcommand{\attop}[1]{{\let\textstyle\scriptstyle\let\scriptstyle\scriptscriptstyle\substack{#1}}}

\newcommand{\hh}{\mathrm{h}} % a generalized homology theory

\newcommand{\BurnsideCat}[1]{\ho\Sigma^\infty \OrbCat{#1}}
\newcommand{\dualburnside}[1]{\ho\!\dual(\Sigma^\infty_G \OrbCat{G})^{\ad_G}}

\DeclareMathOperator{\dual}{D}
\newcommand{\djunions}{\bigsqcup}
\newcommand{\too}[1]{\xrightarrow{#1}}%{\overset{#1}\to}
\newcommand{\btoo}[1]{\xleftarrow{#1}}
\newcommand{\onto}{\twoheadrightarrow}

\renewcommand{\O}{\mathcal{O}}

\newcommand{\orbG}{\operatorname{orb}_{\mathbf{G}}}
\newcommand{\ho}{\mathrm{h}}
\newcommand{\circar}{\mathbin{\vec{\circ}}}

\newcommand{\circN}{\circ_{\naturals}}
\newcommand{\circS}{\circ_{\Finiso}}
\newcommand{\circU}{\circ_{\Ubold}}
\newcommand{\circL}{\circar_{\Fininj}}
\newcommand{\circarN}{\circar_{\naturals}}

\newcommand{\Ch}{\operatorname{Ch}}

\newcommand{\ob}{\mathrm{ob}}

\newcommand{\etabar}{\bar{\eta}}
\newcommand{\mubar}{\bar{\mu}}
\newcommand{\lambdabar}{\bar{\lambda}}

\newcommand{\Mad}{M^{\ad}}
\newcommand{\momsp}{\mathbb{A}}
\newcommand{\momsplus}{\overline{\momsp}}
\newcommand{\twist}{\tau}
\newcommand{\Tits}[1]{T\big(\Sp_{#1}(\field_p)\big)}
\newcommand{\Lojasiewicz}{\L{}ojasiewicz}

%% file: FQ-bibliography.bib
@unpublished{AL_Whitehead,
  author = {Arone, Gregory and Lesh, Kathryn},
  title = {A small projective resolution of the connective ${K}$-theory spectrum},
  howpublished = {Preprint},
  note = {In preparation}
}

@article {Arone-Barnea-Schlank,
    AUTHOR = {Arone, Gregory and Barnea, Ilan and Schlank, Tomer M.},
     TITLE = {Suspension spectra of matrix algebras, the rank filtration,
              and rational noncommutative {CW}-spectra},
   JOURNAL = {Math. Ann.},
  FJOURNAL = {Mathematische Annalen},
    VOLUME = {386},
      YEAR = {2023},
    NUMBER = {1-2},
     PAGES = {35--84},
      ISSN = {0025-5831,1432-1807},
   MRCLASS = {18N60 (19E99 46L80)},
  MRNUMBER = {4585144},
       DOI = {10.1007/s00208-022-02390-z},
       URL = {https://doi.org/10.1007/s00208-022-02390-z},
}

@article {Arone-Topology,
    AUTHOR = {Arone, Greg},
     TITLE = {The {W}eiss derivatives of {$B{\rm O}(-)$} and {$B{\rm
              U}(-)$}},
   JOURNAL = {Topology},
  FJOURNAL = {Topology. An International Journal of Mathematics},
    VOLUME = {41},
      YEAR = {2002},
    NUMBER = {3},
     PAGES = {451--481},
      ISSN = {0040-9383},
     CODEN = {TPLGAF},
   MRCLASS = {55P65},
  MRNUMBER = {1910037},
MRREVIEWER = {Richard John Steiner},
       DOI = {10.1016/S0040-9383(01)00008-8},
       URL = {http://dx.doi.org/10.1016/S0040-9383(01)00008-8},
}

@article {Arone-Dwyer,
    AUTHOR = {Arone, G. Z. and Dwyer, W. G.},
     TITLE = {Partition complexes, {T}its buildings and symmetric products},
   JOURNAL = {Proc. London Math. Soc. (3)},
  FJOURNAL = {Proceedings of the London Mathematical Society. Third Series},
    VOLUME = {82},
      YEAR = {2001},
    NUMBER = {1},
     PAGES = {229--256},
      ISSN = {0024-6115},
     CODEN = {PLMTAL},
   MRCLASS = {55N25 (20E42 55P25 55S15)},
  MRNUMBER = {1794263 (2002d:55003)},
MRREVIEWER = {Donald W. Kahn},
       DOI = {10.1112/S0024611500012715},
       URL = {http://dx.doi.org/10.1112/S0024611500012715},
}

@article {ADL2,
    AUTHOR = {Arone, G. Z. and Dwyer, W. G. and Lesh, K.},
     TITLE = {Bredon homology of partition complexes},
   JOURNAL = {Doc. Math.},
  FJOURNAL = {Documenta Mathematica},
    VOLUME = {21},
      YEAR = {2016},
     PAGES = {1227--1268},
      ISSN = {1431-0635},
   MRCLASS = {55N91 (55R40)},
  MRNUMBER = {3578208},
MRREVIEWER = {Daisuke Kishimoto},
}

@article {AL-bar,
    AUTHOR = {Arone, Gregory and Lesh, Kathryn},
     TITLE = {The rank filtration via a filtered bar construction},
   JOURNAL = {Algebr. Geom. Topol.},
  FJOURNAL = {Algebraic \& Geometric Topology},
    VOLUME = {22},
      YEAR = {2022},
    NUMBER = {1},
     PAGES = {251--306},
      ISSN = {1472-2747},
   MRCLASS = {55P47 (55N15 55P42)},
  MRNUMBER = {4413821},
       DOI = {10.2140/agt.2022.22.251},
       URL = {https://doi.org/10.2140/agt.2022.22.251},
}

@article {ADL3,
    AUTHOR = {Arone, Gregory and Dwyer, W. G. and Lesh, Kathryn},
     TITLE = {{$p$}-toral approximations compute {B}redon homology},
   JOURNAL = {Int. Math. Res. Not. IMRN},
  FJOURNAL = {International Mathematics Research Notices. IMRN},
      YEAR = {2021},
    NUMBER = {5},
     PAGES = {3822--3865},
      ISSN = {1073-7928},
   MRCLASS = {55P91 (18D20 18N40 22F05 55N91)},
  MRNUMBER = {4227586},
MRREVIEWER = {Zafer Mahmud},
       DOI = {10.1093/imrn/rnaa088},
       URL = {https://doi.org/10.1093/imrn/rnaa088},
}

@article {Arone-Lesh-Crelle,
    AUTHOR = {Arone, Gregory Z. and Lesh, Kathryn},
     TITLE = {Filtered spectra arising from permutative categories},
   JOURNAL = {J. Reine Angew. Math.},
  FJOURNAL = {Journal f\"ur die Reine und Angewandte Mathematik. [Crelle's
              Journal]},
    VOLUME = {604},
      YEAR = {2007},
     PAGES = {73--136},
      ISSN = {0075-4102},
     CODEN = {JRMAA8},
   MRCLASS = {55P42 (18D10 55N15 55P47)},
  MRNUMBER = {2320314 (2008c:55013)},
MRREVIEWER = {Julia Bergner},
       DOI = {10.1515/CRELLE.2007.020},
       URL = {http://dx.doi.org/10.1515/CRELLE.2007.020},
}

@article {Arone-Lesh-Fundamenta,
    AUTHOR = {Arone, Gregory Z. and Lesh, Kathryn},
     TITLE = {Augmented {$\Gamma$}-spaces, the stable rank filtration, and a
              {$bu$} analogue of the {W}hitehead conjecture},
   JOURNAL = {Fund. Math.},
  FJOURNAL = {Fundamenta Mathematicae},
    VOLUME = {207},
      YEAR = {2010},
    NUMBER = {1},
     PAGES = {29--70},
      ISSN = {0016-2736},
   MRCLASS = {55P48 (19L41 55P65 55P91 55R45)},
  MRNUMBER = {2576278},
MRREVIEWER = {J{\'e}r{\^o}me Scherer},
       DOI = {10.4064/fm207-1-3},
       URL = {http://dx.doi.org/10.4064/fm207-1-3},
}

@article {Becker-Gottlieb_bundles,
    AUTHOR = {Becker, J. C. and Gottlieb, D. H.},
     TITLE = {The transfer map and fiber bundles},
   JOURNAL = {Topology},
  FJOURNAL = {Topology. An International Journal of Mathematics},
    VOLUME = {14},
      YEAR = {1975},
     PAGES = {1--12},
      ISSN = {0040-9383},
   MRCLASS = {55E50 (55F10)},
  MRNUMBER = {377873},
MRREVIEWER = {J.\ P.\ May},
       DOI = {10.1016/0040-9383(75)90029-4},
       URL = {https://doi-org.ezp.sub.su.se/10.1016/0040-9383(75)90029-4},
}

@article {Banff2,
    AUTHOR = {Bergner, Julia E. and Joachimi, Ruth and Lesh, Kathryn and
              Stojanoska, Vesna and Wickelgren, Kirsten},
     TITLE = {Classification of problematic subgroups of {$U(n)$}},
   JOURNAL = {Trans. Amer. Math. Soc.},
  FJOURNAL = {Transactions of the American Mathematical Society},
    VOLUME = {371},
      YEAR = {2019},
    NUMBER = {10},
     PAGES = {6739--6777},
      ISSN = {0002-9947},
   MRCLASS = {55N91 (20D15 22E40 32M99 55P65 55R45)},
  MRNUMBER = {3939560},
       DOI = {10.1090/tran/7442},
       URL = {https://doi.org/10.1090/tran/7442},
}

@article{Bondarko, 
    title={Weight structures vs. t-structures; weight filtrations, spectral sequences, and complexes (for motives and in general)}, 
    volume={6}, 
    DOI={10.1017/is010012005jkt083}, 
    number={3}, 
    journal={Journal of K-theory}, 
    author={Bondarko, M.V.}, 
    year={2010}, 
    pages={387–504}}

@online{Cary,
  author = {Malkiewich, Cary},
  title = {FIXED POINTS AND COLIMITS},
  year = 2014,
  howpublished = {https://people-math.mathmig.binghamton.edu/malkiewich/},
  url = {https://people-math.mathmig.binghamton.edu/malkiewich/},
  urldate = {2026-11-17}
}

@article {Ching-bar,
    AUTHOR = {Ching, Michael},
     TITLE = {Bar constructions for topological operads and the {G}oodwillie
              derivatives of the identity},
   JOURNAL = {Geom. Topol.},
  FJOURNAL = {Geometry and Topology},
    VOLUME = {9},
      YEAR = {2005},
     PAGES = {833--933},
      ISSN = {1465-3060},
   MRCLASS = {55P48 (18D50 55P43)},
  MRNUMBER = {2140994},
MRREVIEWER = {Beno\^{\i}t Fresse},
       DOI = {10.2140/gt.2005.9.833},
       URL = {https://doi.org/10.2140/gt.2005.9.833},
}

@misc{Fontes,
      title={Weight structures and the algebraic {K}-theory of stable $\infty$-categories}, 
      author={Ernest E. Fontes},
      year={2019},
      eprint={1812.09751},
      archivePrefix={arXiv},
      primaryClass={math.KT},
      howpublished = {https://arxiv.org/abs/1812.09751}, 
      url={https://arxiv.org/abs/1812.09751}, 
}

@incollection {Frankel,
    AUTHOR = {Frankel, Theodore},
     TITLE = {Critical submanifolds of the classical groups and {S}tiefel
              manifolds},
 BOOKTITLE = {Differential and {C}ombinatorial {T}opology ({A} {S}ymposium
              in {H}onor of {M}arston {M}orse)},
     PAGES = {37--53},
 PUBLISHER = {Princeton Univ. Press, Princeton, N.J.},
      YEAR = {1965},
   MRCLASS = {57.45 (22.60)},
  MRNUMBER = {0196766},
MRREVIEWER = {W. B. Houston, Jr.},
}

@book {Fresse17,
    AUTHOR = {Fresse, Benoit},
     TITLE = {Homotopy of operads and {G}rothendieck-{T}eichm\"uller groups.
              {P}art 1},
    SERIES = {Mathematical Surveys and Monographs},
    VOLUME = {217},
      NOTE = {The algebraic theory and its topological background},
 PUBLISHER = {American Mathematical Society, Providence, RI},
      YEAR = {2017},
     PAGES = {xlvi+532},
      ISBN = {978-1-4704-3481-6},
   MRCLASS = {55P48 (17B55 18D50 20F38 20F40 55P10 55P62 57T05)},
  MRNUMBER = {3643404},
MRREVIEWER = {Bruno\ Vallette},
       DOI = {10.1090/surv/217.1},
       URL = {https://doi.org/10.1090/surv/217.1},
}

@article {Goodwillie-Calculus-II,
    AUTHOR = {Goodwillie, Thomas G.},
     TITLE = {Calculus. {II}. {A}nalytic functors},
   JOURNAL = {$K$-Theory},
  FJOURNAL = {$K$-Theory. An Interdisciplinary Journal for the Development,
              Application, and Influence of $K$-Theory in the Mathematical
              Sciences},
    VOLUME = {5},
      YEAR = {1991/92},
    NUMBER = {4},
     PAGES = {295--332},
      ISSN = {0920-3036},
   MRCLASS = {55P65 (18G55 19D10 55Q30)},
  MRNUMBER = {1162445},
MRREVIEWER = {Roland Schw\"{a}nzl},
       DOI = {10.1007/BF00535644},
       URL = {https://doi.org/10.1007/BF00535644},
}

@article {Harris,
    AUTHOR = {Harris, Bruno},
     TITLE = {Bott periodicity via simplicial spaces},
   JOURNAL = {J. Algebra},
  FJOURNAL = {Journal of Algebra},
    VOLUME = {62},
      YEAR = {1980},
    NUMBER = {2},
     PAGES = {450--454},
      ISSN = {0021-8693},
   MRCLASS = {55R45},
  MRNUMBER = {563240},
MRREVIEWER = {Harold Hastings},
       DOI = {10.1016/0021-8693(80)90194-5},
       URL = {https://doi-org.ezp.sub.su.se/10.1016/0021-8693(80)90194-5},
}

@article{Hopf-Samelson,
  author  = {Hopf, Heinz and Samelson, Hans},
  title   = {Ein {S}atz {\"u}ber die {W}irkungsr{\"a}ume geschlossener {L}iescher {G}ruppen},
  journal = {Comment. Math. Helv.},
  volume  = {13},
  year    = {1941},
  pages   = {240--251}
}

@article {Illman_Restriction,
    AUTHOR = {Illman, S\"oren},
     TITLE = {Restricting the transformation group in equivariant {CW}
              complexes},
   JOURNAL = {Osaka J. Math.},
  FJOURNAL = {Osaka Journal of Mathematics},
    VOLUME = {27},
      YEAR = {1990},
    NUMBER = {1},
     PAGES = {191--206},
      ISSN = {0030-6126},
   MRCLASS = {55P91 (54B17)},
  MRNUMBER = {1049832},
MRREVIEWER = {Steven\ R.\ Costenoble},
       URL = {http://projecteuclid.org/euclid.ojm/1200782103},
}

@article {JMO,
    AUTHOR = {Jackowski, Stefan and McClure, James and Oliver, Bob},
     TITLE = {Homotopy classification of self-maps of {$BG$} via
              {$G$}-actions {I},{II}},
   JOURNAL = {Ann. of Math. (2)},
  FJOURNAL = {Annals of Mathematics. Second Series},
    VOLUME = {135},
      YEAR = {1992},
    NUMBER = {1},
     PAGES = {183--270},
      ISSN = {0003-486X},
     CODEN = {ANMAAH},
   MRCLASS = {55R35 (55N91 57T10)},
  MRNUMBER = {1147962 (93e:55019a)},
MRREVIEWER = {J. P. May},
       DOI = {10.2307/2946568},
       URL = {http://dx.doi.org/10.2307/2946568},
}

@article{Lerman,
  author  = {Lerman, Eugene},
  title   = {Gradient flow of the norm squared of a moment map},
  journal = {Enseign. Math. (2)},
  volume  = {51},
  year    = {2005},
  pages   = {117--127}
}

@book {LMS,
    AUTHOR = {Lewis, Jr., L. G. and May, J. P. and Steinberger, M. and
              McClure, J. E.},
     TITLE = {Equivariant stable homotopy theory},
    SERIES = {Lecture Notes in Mathematics},
    VOLUME = {1213},
      NOTE = {With contributions by J. E. McClure},
 PUBLISHER = {Springer-Verlag, Berlin},
      YEAR = {1986},
     PAGES = {x+538},
      ISBN = {3-540-16820-6},
   MRCLASS = {55-02 (55Nxx 55Pxx 57S99)},
  MRNUMBER = {866482},
MRREVIEWER = {T.\ tom Dieck},
       DOI = {10.1007/BFb0075778},
       URL = {https://doi-org.ezp.sub.su.se/10.1007/BFb0075778},
}

@incollection{Lojasiewicz-1963,
  author    = {{\L}ojasiewicz, Stanis{\l}aw},
  title     = {Une propri{\'e}t{\'e} topologique des sous-ensembles analytiques r{\'e}els},
  booktitle = {Les {\'E}quations aux {D}{\'e}riv{\'e}es {P}artielles ({P}aris, 1962)},
  publisher = {{\'E}ditions du Centre National de la Recherche Scientifique, Paris},
  year      = {1963},
  pages     = {87--89}
}

@article{Palais,
  author  = {Palais, Richard S.},
  title   = {Imbedding of compact, differentiable transformation groups in orthogonal representations},
  journal = {J. Math. Mech.},
  volume  = {6},
  year    = {1957},
  pages   = {673--678}
}

@book {Loregian-book,
    AUTHOR = {Loregian, Fosco},
     TITLE = {({C}o)end calculus},
    SERIES = {London Mathematical Society Lecture Note Series},
    VOLUME = {468},
 PUBLISHER = {Cambridge University Press, Cambridge},
      YEAR = {2021},
     PAGES = {xxi+308},
      ISBN = {978-1-108-74612-0},
   MRCLASS = {18-02 (18A40 18D60 18D70 18M60)},
  MRNUMBER = {4274071},
MRREVIEWER = {Nicola\ Gambino},
       DOI = {10.1017/9781108778657},
       URL = {https://doi.org/10.1017/9781108778657},
}

@article {Lydakis-Gamma,
    AUTHOR = {Lydakis, Manos},
     TITLE = {Smash products and {$\Gamma$}-spaces},
   JOURNAL = {Math. Proc. Cambridge Philos. Soc.},
  FJOURNAL = {Mathematical Proceedings of the Cambridge Philosophical
              Society},
    VOLUME = {126},
      YEAR = {1999},
    NUMBER = {2},
     PAGES = {311--328},
      ISSN = {0305-0041},
   MRCLASS = {55U35 (18D10 55P48)},
  MRNUMBER = {1670245},
       DOI = {10.1017/S0305004198003260},
       URL = {https://doi-org.ezp.sub.su.se/10.1017/S0305004198003260},
}

@article {May-Zhang-Zou-operads,
    AUTHOR = {May, J. P. and Zhang, Ruoqi and Zou, Foling},
     TITLE = {Unital operads, monoids, monads, and bar constructions},
   JOURNAL = {Adv. Math.},
  FJOURNAL = {Advances in Mathematics},
    VOLUME = {461},
      YEAR = {2025},
     PAGES = {Paper No. 110065, 55},
      ISSN = {0001-8708,1090-2082},
   MRCLASS = {18M60 (18M05 55P48)},
  MRNUMBER = {4837126},
MRREVIEWER = {Sarah\ Whitehouse},
       DOI = {10.1016/j.aim.2024.110065},
       URL = {https://doi.org/10.1016/j.aim.2024.110065},
}

@article {Miller-splitting,
    AUTHOR = {Miller, Haynes},
     TITLE = {Stable splittings of {S}tiefel manifolds},
   JOURNAL = {Topology},
  FJOURNAL = {Topology. An International Journal of Mathematics},
    VOLUME = {24},
      YEAR = {1985},
    NUMBER = {4},
     PAGES = {411--419},
      ISSN = {0040-9383},
   MRCLASS = {55P42},
  MRNUMBER = {816522},
MRREVIEWER = {V. P. Snaith},
       DOI = {10.1016/0040-9383(85)90012-6},
       URL = {https://doi-org.ezp.sub.su.se/10.1016/0040-9383(85)90012-6},
}

@book {May-Geometry,
    AUTHOR = {May, J. P.},
     TITLE = {The geometry of iterated loop spaces},
      NOTE = {Lectures Notes in Mathematics, Vol. 271},
 PUBLISHER = {Springer-Verlag, Berlin-New York},
      YEAR = {1972},
     PAGES = {viii+175},
   MRCLASS = {55D35},
  MRNUMBER = {0420610},
MRREVIEWER = {J. Stasheff},
}

@article {Rognes-Topology,
    AUTHOR = {Rognes, John},
     TITLE = {A spectrum level rank filtration in algebraic {$K$}-theory},
   JOURNAL = {Topology},
  FJOURNAL = {Topology. An International Journal of Mathematics},
    VOLUME = {31},
      YEAR = {1992},
    NUMBER = {4},
     PAGES = {813--845},
      ISSN = {0040-9383},
     CODEN = {TPLGAF},
   MRCLASS = {19D99 (18F25 55P42)},
  MRNUMBER = {1191383 (94d:19007)},
MRREVIEWER = {Roland Schw{\"a}nzl},
       DOI = {10.1016/0040-9383(92)90012-7},
       URL = {http://dx.doi.org/10.1016/0040-9383(92)90012-7},
}

@article{Schwede-Stiefel,
 Author = {Schwede, Stefan},
 Title = {Global stable splittings of {Stiefel} manifolds},
 FJournal = {Documenta Mathematica},
 Journal = {Doc. Math.},
 ISSN = {1431-0635},
 Volume = {27},
 Pages = {789--845},
 Year = {2022},
 Language = {English},
 DOI = {10.25537/dm.2022v27.789-845},
 zbMATH = {7538269}
}

@article {Segal-Categories,
    AUTHOR = {Segal, Graeme},
     TITLE = {Categories and cohomology theories},
   JOURNAL = {Topology},
  FJOURNAL = {Topology. An International Journal of Mathematics},
    VOLUME = {13},
      YEAR = {1974},
     PAGES = {293--312},
      ISSN = {0040-9383},
   MRCLASS = {55B20},
  MRNUMBER = {0353298},
MRREVIEWER = {J. P. May},
       DOI = {10.1016/0040-9383(74)90022-6},
       URL = {https://doi-org.ezp.sub.su.se/10.1016/0040-9383(74)90022-6},
}

@article {Sosnilo,
    AUTHOR = {Sosnilo, Vladimir},
     TITLE = {Theorem of the heart in negative {K}-theory for weight
              structures},
   JOURNAL = {Doc. Math.},
  FJOURNAL = {Documenta Mathematica},
    VOLUME = {24},
      YEAR = {2019},
     PAGES = {2137--2158},
      ISSN = {1431-0635,1431-0643},
   MRCLASS = {18E05 (14F42 18G80 19D35 19E99)},
  MRNUMBER = {4033821},
MRREVIEWER = {Jens\ Hornbostel},
}

@misc{stacks-project,
    shorthand    = {Stacks},
    author       = {The {Stacks Project Authors}},
    title        = {\textit{Stacks Project}},
    howpublished = {\url{https://stacks.math.columbia.edu}},
    year         = {2018},
  }

@article {Street,
    AUTHOR = {Street, Ross},
     TITLE = {The formal theory of monads},
   JOURNAL = {J. Pure Appl. Algebra},
  FJOURNAL = {Journal of Pure and Applied Algebra},
    VOLUME = {2},
      YEAR = {1972},
    NUMBER = {2},
     PAGES = {149--168},
      ISSN = {0022-4049},
   MRCLASS = {18C15},
  MRNUMBER = {299653},
MRREVIEWER = {F. E. J. Linton},
       DOI = {10.1016/0022-4049(72)90019-9},
       URL = {https://doi.org/10.1016/0022-4049(72)90019-9},
}

@article {Willson,
    AUTHOR = {Willson, Stephen J.},
     TITLE = {Equivariant homology theories on {$G$}-complexes},
   JOURNAL = {Trans. Amer. Math. Soc.},
  FJOURNAL = {Transactions of the American Mathematical Society},
    VOLUME = {212},
      YEAR = {1975},
     PAGES = {155--171},
      ISSN = {0002-9947},
   MRCLASS = {55B25},
  MRNUMBER = {0377859},
MRREVIEWER = {Richard R. Patterson},
       DOI = {10.2307/1998619},
       URL = {https://doi.org/10.2307/1998619},
}

@article{Wirthmuller,
  author  = {Wirthm{\"u}ller, Klaus},
  title   = {Equivariant homology and duality},
  journal = {Manuscripta Math.},
  volume  = {11},
  year    = {1974},
  pages   = {373--390}
}

@article {woodward,
    AUTHOR = {Woodward, Chris T.},
     TITLE = {Localization for the norm-square of the moment map and the
              two-dimensional {Y}ang-{M}ills integral},
   JOURNAL = {J. Symplectic Geom.},
  FJOURNAL = {The Journal of Symplectic Geometry},
    VOLUME = {3},
      YEAR = {2005},
    NUMBER = {1},
     PAGES = {17--54},
      ISSN = {1527-5256,1540-2347},
   MRCLASS = {53D20 (58D30)},
  MRNUMBER = {2198772},
MRREVIEWER = {Giovanni\ Giachetta},
       DOI = {10.4310/jsg.2005.v3.n1.a2},
       URL = {https://doi.org/10.4310/jsg.2005.v3.n1.a2},
}

@article {zaganidis,
    AUTHOR = {Zaganidis, Dimitri},
     TITLE = {Classifiers for monad morphisms and adjunction morphisms},
   JOURNAL = {Theory Appl. Categ.},
  FJOURNAL = {Theory and Applications of Categories},
    VOLUME = {32},
      YEAR = {2017},
     PAGES = {Paper No. 31, 1050--1097},
   MRCLASS = {18C15 (18D05 18G30)},
  MRNUMBER = {3690115},
MRREVIEWER = {Fran\c{c}ois M\'{e}tayer},
}

@article {woolfson,
    AUTHOR = {Woolfson, Richard},
     TITLE = {Hyper-{$\Gamma $}-spaces and hyperspectra},
   JOURNAL = {Quart. J. Math. Oxford Ser. (2)},
  FJOURNAL = {The Quarterly Journal of Mathematics. Oxford. Second Series},
    VOLUME = {30},
      YEAR = {1979},
    NUMBER = {118},
     PAGES = {229--255},
      ISSN = {0033-5606},
   MRCLASS = {55P47},
  MRNUMBER = {534835},
MRREVIEWER = {J. P. May},
       DOI = {10.1093/qmath/30.2.229},
       URL = {https://doi.org/10.1093/qmath/30.2.229},
}
